\documentclass[11pt,a4paper,leqno]{amsart}
\usepackage[width=157.75mm,height=243mm,centering,headsep=16pt]{geometry}
\usepackage{amsmath,amssymb,mathrsfs,mathtools,bm}
\usepackage{graphicx,booktabs,multirow,needspace,tikz}
\usepackage{microtype,cite,xurl,aliascnt}
\usepackage[hidelinks,bookmarksnumbered,bookmarksdepth=2]{hyperref}
\usepackage[capitalize,nameinlink,noabbrev]{cleveref}

\newtheorem{theorem}{Theorem}[section]
\newaliascnt{lemma}{theorem}
\newtheorem{lemma}[lemma]{Lemma}
\aliascntresetthe{lemma}
\newaliascnt{proposition}{theorem}
\newtheorem{proposition}[proposition]{Proposition}
\aliascntresetthe{proposition}
\newaliascnt{corollary}{theorem}
\newtheorem{corollary}[corollary]{Corollary}
\aliascntresetthe{corollary}
\numberwithin{equation}{section}

\makeatletter
\renewcommand{\l@section}{\@tocline{1}{1pt}{0pt}{2em}{\bfseries}}
\renewcommand{\l@subsection}{\@tocline{2}{0pt}{2em}{2.7em}{}}
\makeatother
\allowdisplaybreaks[2]

\usetikzlibrary{arrows.meta,positioning}
\newcommand{\R}{\mathbb R}
\newcommand{\C}{\mathbb C}
\newcommand{\Z}{\mathbb Z}
\newcommand{\N}{\mathbb N}
\newcommand{\Sp}{\mathbb S}
\newcommand{\ii}{\mathrm i}
\newcommand{\dd}{\,\mathrm d}

\newcommand{\re}{\operatorname{Re}}
\newcommand{\im}{\operatorname{Im}}
\newcommand{\dist}{\operatorname{dist}}
\newcommand{\supp}{\operatorname{supp}}
\newcommand{\keepheading}[1]{\AddToHook{env/#1/before}{\par\needspace{3\baselineskip}}}
\keepheading{theorem}\keepheading{lemma}\keepheading{proposition}
\keepheading{corollary}

\title[Nonuniqueness in inverse scattering: I. Schiffer's problem]{Nonuniqueness in inverse scattering\\
  from a~single~plane~wave: I. Schiffer's problem}
\author[C. Wu]{Chengyu Wu}
\address[Chengyu Wu]{School of Mathematical Sciences, Beihang University,
  Beijing 100191, China, and
  School of Mathematics and Statistics,
  Xi'an Jiaotong University, Xi'an 710049, Shaanxi, China}
\email{\href{mailto:wucy99@stu.xjtu.edu.cn}{wucy99@stu.xjtu.edu.cn}}
\author[J. Yang]{Jiaqing Yang}
\address[Jiaqing Yang, corresponding author]{School of Mathematics and
  Statistics, Xi'an Jiaotong University, Xi'an 710049, Shaanxi, China}
\email{\href{mailto:jiaq.yang@mail.xjtu.edu.cn}{jiaq.yang@mail.xjtu.edu.cn}}
\thanks{Supported by the National Natural Science Foundation of China (Grant No.~12571460).}
\hypersetup{
  pdftitle={Nonuniqueness in inverse scattering from a single plane wave: I. Schiffer's problem},
  pdfauthor={Chengyu Wu and Jiaqing Yang}
}

\begin{document}
\raggedbottom
\begin{abstract}
Schiffer's problem asks whether the far-field pattern of a single
plane wave determines a sound-soft obstacle. For $d=2,3$ and any
prescribed plane wave, we construct two obstacles $M\cup K$ and
$M\cup O$ with real analytic boundaries. The domains $K$ and $O$ are
strictly convex, with $\overline K\subset O$. Although the wave
distinguishes them in isolation, adjoining the same reflector $M$
arbitrarily far from both makes their far-field patterns coincide.
To construct the pair, we let $M$ grow with the separation.
A normal displacement of vanishing amplitude can then change the field
near $O$ by an amount of order one. By shaping $M$ and deforming both
boundaries of the shell $O\setminus\overline K$, we make the total
field for $M\cup K$ vanish on $\partial O$ at finite separation.
Moreover, for each positive integer $N$, a single reflector yields
$2^N$ distinct obstacles with $N+1$ components each and a common
far-field~pattern.
\end{abstract}
\maketitle

{\small\setlength{\baselineskip}{10.5pt}\tableofcontents}
\newpage

\section{Introduction}\label{sec:intro}

\subsection{The inverse problem and the main results}\label{sec:two-components}
Does the far-field pattern of a single incident plane wave
uniquely determine a sound-soft obstacle? This is Schiffer's
problem, one of the most fundamental questions in inverse scattering.
Around 1960 Schiffer proved uniqueness at a fixed frequency by
allowing the direction of incidence to vary \cite{cksurvey}.
With just one incident direction, the problem is already
formally determined \cite{su}. For $d=2,3$, the far-field
pattern on $\Sp^{d-1}$ and a local graph of the unknown
boundary both depend on $d-1$ real variables.
There is also a natural way to look for the boundary.
By Rellich's lemma the far-field pattern determines the total
field outside any ball containing the obstacle. Since the total
field vanishes on the boundary, one might expect to recover the
obstacle by continuing the field inwards and locating its zeros.

However, we show that a single plane wave need not determine
a sound-soft obstacle with two components, even when one of
them is known. For any prescribed plane wave
we construct $D_1=M\cup K$ and $D_2=M\cup O$, where $K$ and $O$
are strictly convex, $\overline K\subset O$ and
$\overline M\cap\overline O=\varnothing$.
In isolation, $K$ and $O$ give different far-field patterns for
this wave. Adjoining the same reflector $M$ to each makes the
patterns coincide, even when $M$ lies arbitrarily far away.
Indeed, the total field for $D_1$ vanishes on both $\partial K$
and $\partial O$, so replacing $K$ by $O$ leaves the field
outside $D_2$ unchanged.

We allow obstacles with several components, as in Rondi
\cite{rondi}. More precisely, we identify an obstacle with its
interior $D\subset\R^d$, a finite union of bounded $C^2$ domains
with pairwise disjoint closures and connected exterior
$\Omega_D=\R^d\setminus\overline D$.
For a wavenumber $k>0$ and an incident direction
$\hat{\mathbf d}\in\Sp^{d-1}$, write
\[
 p_{\hat{\mathbf d}}(\mathbf x)=e^{\ii k\hat{\mathbf d}\cdot\mathbf x}.
\]
For this incident plane wave the total field
$U_D=p_{\hat{\mathbf d}}+u_D^s$ satisfies
\begin{equation}\label{eq:direct}
 (\Delta+k^2)U_D=0\quad\text{in }\Omega_D,\qquad
 U_D=0\quad\text{on }\partial D.
\end{equation}
Write $\varrho=|\mathbf x|$ and $\hat{\mathbf x}=\mathbf x/\varrho$.
The scattered field $u_D^s$ satisfies the radiation condition
and has the far-field expansion
\begin{equation}\label{eq:far}
\begin{aligned}
 \varrho^{(d-1)/2}(\partial_\varrho-\ii k)u_D^s(\mathbf x)&=o(1),\\
 u_D^s(\mathbf x)&=\varrho^{-(d-1)/2}e^{\ii k\varrho}
    \bigl(u_D^\infty(\hat{\mathbf x})+O(\varrho^{-1})\bigr)
\end{aligned}
\end{equation}
as $\varrho\to\infty$, uniformly in $\hat{\mathbf x}\in\Sp^{d-1}$.
Here $u_D^\infty$ is the far-field pattern for the given $k$ and
$\hat{\mathbf d}$. For the well-posedness of the exterior problem, the
far-field expansion and Rellich's lemma, see \cite{ck}.

By Rellich's lemma and unique continuation, two
far-field patterns agree if and only if the corresponding total fields
agree in the unbounded component of the common exterior.
In particular, for $D_1\subset D_2$,
\[
 u_{D_1}^\infty=u_{D_2}^\infty
 \quad\Longleftrightarrow\quad U_{D_1}=U_{D_2}\quad\text{in }\Omega_{D_2}.
\]
Our first result gives such a pair for every incident plane wave.
We write $K\Subset O$ if $\overline K$ is a compact subset of $O$.

\needspace{10\baselineskip}
\begin{theorem}\label{cand:two-components}
Let $d\in\{2,3\}$, $k>0$ and $\hat{\mathbf d}\in\Sp^{d-1}$.
There exist bounded domains $M,K,O\subset\R^d$ with real analytic
boundaries such that
\[
 K\Subset O,\qquad \overline M\cap\overline O=\varnothing,
\]
and the sound-soft obstacles
\[
 D_1=M\cup K\subsetneq D_2=M\cup O
\]
have connected exteriors and satisfy
\begin{equation}\label{eq:main-equality}
 u_{D_1}^\infty=u_{D_2}^\infty\qquad\text{on }\Sp^{d-1}.
\end{equation}
\end{theorem}

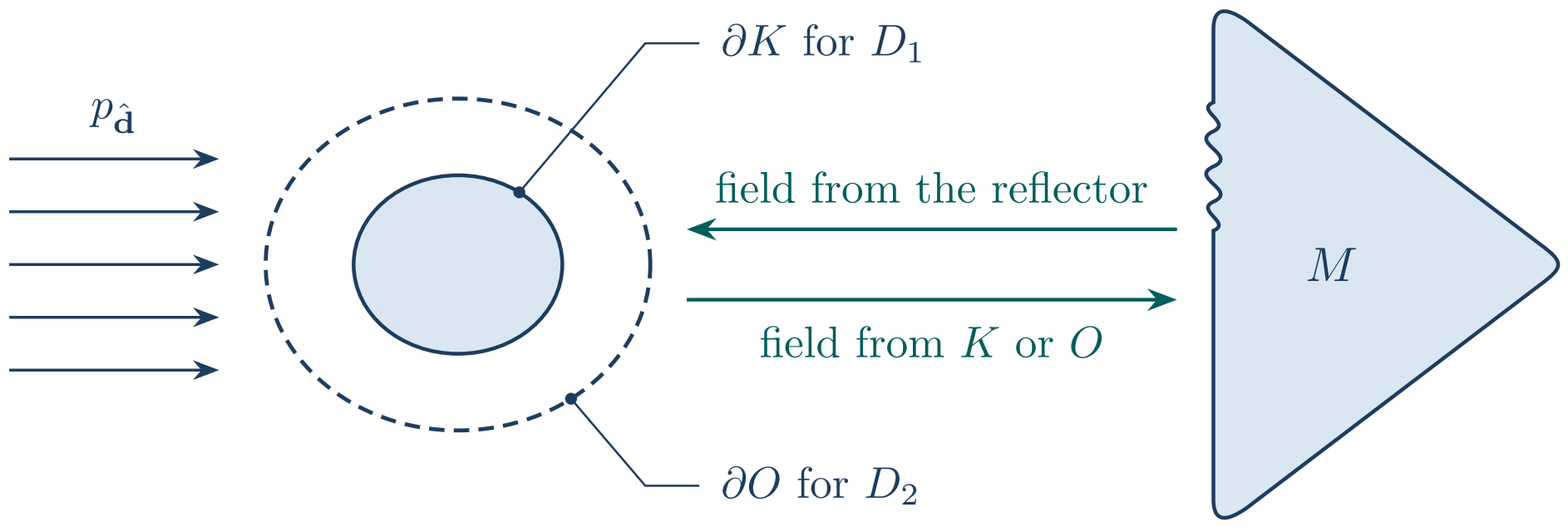
\begin{figure}[!htb]
\centering
\begin{tikzpicture}[x=1cm,y=1cm,>=Stealth,font=\small]
\definecolor{edge}{RGB}{30,61,94}
\definecolor{wave}{RGB}{0,94,91}
\definecolor{soft}{RGB}{218,231,243}
\foreach \y in {-.84,-.42,0,.42,.84}
  \draw[edge,->,line width=.65pt] (-3.57,\y)--(-1.90,\y);
\node[edge] at (-2.735,1.18) {$p_{\hat{\mathbf d}}$};
\draw[edge,dash pattern=on 3.5pt off 2.1pt,line width=.9pt]
  (0,0) ellipse (1.53 and 1.32);
\draw[edge,fill=soft,line width=.85pt] (0,0) ellipse (.83 and .71);
\coordinate (out) at ({1.53*cos(54)},{-1.32*sin(54)});
\coordinate (in) at ({.83*cos(54)},{.71*sin(54)});
\foreach \pt in {in,out} \fill[edge] (\pt) circle (1.35pt);
\draw[edge,line width=.48pt] (in)--(1.49,1.76)--(1.92,1.76)
  node[right=1pt] {$\partial K$ for $D_1$};
\draw[edge,line width=.48pt] (out)--(1.49,-1.76)--(1.92,-1.76)
  node[right=1pt] {$\partial O$ for $D_2$};
\draw[wave,->,line width=.82pt] (5.72,.28)--(1.82,.28)
  node[midway,above=2pt] {field from the reflector};
\draw[wave,->,line width=.82pt] (1.82,-.28)--(5.72,-.28)
  node[midway,below=2pt] {field from $K$ or $O$};
\begin{scope}[shift={(6.01,0)}]
\draw[edge,fill=soft,line width=.85pt]
 (0,-1.87)--(0,.27)
 .. controls (.15,.33) and (-.15,.43) .. (0,.50)
 .. controls (.20,.59) and (-.20,.69) .. (0,.78)
 .. controls (.20,.87) and (-.20,.97) .. (0,1.06)
 .. controls (.15,1.13) and (-.15,1.23) .. (0,1.29)
 --(0,1.87) .. controls (0,2.05) and (.10,2.05) .. (.26,1.94)
 --(2.60,.16) .. controls (2.79,.02) and (2.79,-.02) .. (2.60,-.16)
 --(.26,-1.94) .. controls (.10,-2.05) and (0,-2.05) .. cycle;
\node[edge,font=\normalsize] at (.94,0) {$M$};
\end{scope}
\end{tikzpicture}
\caption{The common reflector $M$ and the two choices of the other
component, $K$ (solid) and $O$ (dashed).}
\label{fig:configuration}
\end{figure}

The next result describes the geometry of the components
(\cref{fig:configuration}) and how they scatter the wave in isolation.

\begin{corollary}\label{cor:analytic-components}
For every $D_*>0$ the domains in \cref{cand:two-components}
can be chosen so that
\[
 \dist(\overline O,\overline M)>D_*,
\]
with $K,O$ strictly convex and $M$ strictly star-shaped.
For $d=3$ the domains can share an axis of revolution
parallel to $\hat{\mathbf d}$. In either dimension the far-field patterns for the
same incident wave satisfy
\begin{equation}\label{eq:active-components}
 u_K^\infty\ne u_O^\infty,\qquad u_{D_1}^\infty\notin\{u_M^\infty,u_K^\infty,u_O^\infty\}.
\end{equation}
\end{corollary}

Thus even if the position and shape of $M$ are known, the
measurement need not determine the volume of the other component.
The separation can be arbitrarily large, but the diameter of $M$
grows with it in our construction.

\needspace{6\baselineskip}
A single reflector can illuminate several nested pairs at once.
We can then choose either member of each pair independently.

\begin{corollary}\label{cor:many-components}
Fix $d\in\{2,3\}$, $k>0$, $\hat{\mathbf d}\in\Sp^{d-1}$ and a
positive integer $N$. There exist a strictly star-shaped domain
$M$ and $N$ pairs of strictly convex domains $K_j\Subset O_j$,
$1\le j\le N$, with the following properties. All the domains are
bounded with real analytic boundaries, and $M,O_1,\ldots,O_N$
have pairwise disjoint closures. For each $J\subseteq\{1,\ldots,N\}$ set
\[
 D_J=M\cup\bigcup_{j=1}^N E_j,\qquad
 E_j=\begin{cases} O_j,& j\in J,\\ K_j,& j\notin J.\end{cases}
\]
The $2^N$ obstacles $D_J$ are distinct and have the same far-field
pattern for $p_{\hat{\mathbf d}}$. Each has $N+1$ simply connected
components. For $d=3$ all the domains
can be chosen invariant under rotations about a common axis
parallel to $\hat{\mathbf d}$.
\end{corollary}

Thus, for a fixed incident wave, the number of obstacles producing
a common far-field pattern can grow exponentially with the number
of components, although the pattern may depend on $N$. Among these
obstacles, successive replacements of $K_j$ by $O_j$ give a strictly
increasing chain of $N+1$ obstacles with distinct volumes.
We prove all three results in Section~\ref{sec:main-proofs}, taking $N=1$
for the first two.

These examples raise two questions. Does uniqueness hold among
connected $C^2$ obstacles? Colton and Kress \cite{cksurvey}
ask Schiffer's question for a bounded domain with connected
$C^2$ boundary in $\R^3$. We return to this case in
Section~\ref{sec:questions}. If we allow several components,
how many incident directions suffice at a fixed wavenumber?
Schiffer's original argument explains why the number of directions
matters.

\subsection{Schiffer's argument and the single-wave problem}\label{sec:literature}
Schiffer's proof of uniqueness for all incident directions at a
fixed frequency appeared in the book of Lax and Phillips \cite{lp}.
If two distinct obstacles gave
the same data, the total fields would agree in the unbounded
component of the common exterior. On a bounded open region between the obstacles,
the total fields for one of them would then be Dirichlet
eigenfunctions with eigenvalue $k^2$. Distinct
incident directions give linearly independent eigenfunctions.
Since the eigenspace has finite dimension, any infinite set of
directions suffices for uniqueness \cite{ck}.

For $d=3$, Colton and Sleeman \cite{cs} considered a connected
sound-soft obstacle contained in a known ball. Using the Dirichlet
spectrum of the ball, they obtained an upper bound on the number
of incident plane waves needed for uniqueness. In particular,
one plane wave suffices if the radius $R$ of the ball satisfies
$kR<\pi$ \cite{ck}.
Rondi \cite{rondi03} obtained finite measurement results for
nonsmooth scatterers, including surfaces.

If uniqueness fails for one wave, the real and imaginary parts
of the total field already give two independent real Dirichlet
eigenfunctions on the intervening region. Gintides
\cite{gintides} used this observation to replace the first
Dirichlet eigenvalue of the containing ball by the second in
the uniqueness criterion. The containing region can even be
unbounded. Using positive supersolutions of the Helmholtz equation,
Ikehata \cite{ikehata} proved
uniqueness, for example, in an infinite cylinder whose cross
section has first Dirichlet eigenvalue at least $k^2$.

For local uniqueness it suffices to bound the volume of the region
in which the obstacles may differ. Stefanov and Uhlmann
\cite{su} proved that a single wave distinguishes
any two distinct obstacles satisfying
\[
 D_-\subset D_j\subset D_+\quad (j=1,2),\qquad
 |D_+\setminus D_-|<|B_1|k^{-d},
\]
where $D_-,D_+$ are fixed comparison obstacles and $B_1$ is the
unit ball in $\R^d$. For $d=3$, Sincich and Sini
\cite{ss} obtained local logarithmic stability under uniform
geometric bounds and a volume restriction based on the
Faber--Krahn inequality.
For the obstacles in \cref{cor:analytic-components},
$|D_2\setminus D_1|=|O|-|K|$, regardless of the size of $M$.
The estimate \eqref{eq:shell-volume} bounds this volume from
below in terms of $k$ and $d$ alone.

A restriction on shape can also give uniqueness. For $d=3$,
one far-field pattern determines a ball among balls \cite{ck}.
For a disk or ball with known center and suitable bounds on its
radius, even the forward amplitude determines the radius \cite{lz07}.

Flat boundary pieces lead to uniqueness without a size bound
for polyhedral obstacles. Cheng and Yamamoto \cite{cy} proved
uniqueness from one wave for sound-soft polygons under a
nontrapping condition. Alessandrini and Rondi \cite{ar,arc}
removed this condition and treated general sound-soft polyhedral
scatterers, even with several components. Their reflection
argument excludes any relatively open piece of a hyperplane
from the exterior nodal set. Liu and Zou \cite{lz} gave a
simpler proof, and Rondi \cite{rondi08} obtained stability
estimates for $d=3$ under quantitative geometric
assumptions. Honda, Nakamura and Sini \cite{hns} proved
uniqueness for sound-soft obstacles whose boundary is nowhere
locally real analytic. In our examples the exterior nodal set
contains a closed real analytic hypersurface.

The order in which one chooses the wave and the obstacles
matters. For two fixed distinct sound-soft obstacles, Liu
\cite{liu} proved that almost every choice of wavenumber in a
bounded positive interval and incident direction on the unit
sphere distinguishes the pair. In \cref{cand:two-components},
however, we prescribe the wave first and construct the pair
for that wave.

In 1984 Ramm \cite{ramm84} considered the single-wave problem
for obstacles in $\R^3$ that need not be connected.
\Cref{cand:two-components} shows that two components already
suffice for nonuniqueness.
For obstacles with connected boundaries, Ramm
\cite{ramm16,ramm18,ramm24} later studied the problem using
Green functions and layer potentials.

The construction relies on continuing a field across an outer
surface and imposing a condition on an inner surface. The form
of this condition depends on the scattering problem. In Part~II
\cite{WYmedium} we adapt this approach to homogeneous penetrable
media in $d=2,3$. The transmission conditions on the outer surface
prescribe Cauchy data for the interior field, which must extend
through the inner surface as a regular solution.
For each positive
transmission coefficient and all sufficiently large refractive
indices, this gives two strictly convex domains, one compactly
contained in the other, with the same material parameters and
the same far-field pattern for a prescribed plane wave.

\subsection{From a Dirichlet eigenfunction to a scattering solution}\label{sec:ideas}
For $D_1=M\cup K$ and $D_2=M\cup O$ with the geometry of
\cref{cor:analytic-components}, equality of the far-field patterns forces
$U_{D_1}$ to vanish on both boundaries of the shell
$A=O\setminus\overline K$. The real and imaginary parts of $U_{D_1}$ are
linearly independent in $A$ (Section~\ref{sec:assembly}).
Thus $k^2$ must be a multiple Dirichlet eigenvalue of $A$.
The exterior field imposes a further condition. With $\nu$
pointing out of $O$, we need an eigenfunction $\varphi$ such that
\begin{equation}\label{eq:shell-cauchy}
  -\Delta\varphi=k^2\varphi\quad\text{in }A,\qquad
  \varphi|_{\partial A}=0,\qquad
  \partial_\nu\varphi=\partial_\nu U_{D_2}
     \quad\text{on }\partial O .
\end{equation}
Conversely, these conditions suffice. The boundary terms on
$\partial O$ cancel in Green's formula, so $\varphi$ in $A$
and $U_{D_2}$ in $\Omega_{D_2}$ join to form a solution in
$\Omega_{D_1}$. Exterior uniqueness identifies it with $U_{D_1}$.
The common component $M$ gives us a way to change the prescribed
normal derivative without changing the spectrum of the shell.

By rotating and scaling we may take $k=1$ and
$p=p_{\hat{\mathbf d}_0}$, where $\hat{\mathbf d}_0=\mathbf e_1$
for $d=2$ and $\hat{\mathbf d}_0=\mathbf e_3$ for $d=3$.
Here $\mathbf e_j$ is the $j$th coordinate vector.
To describe the interaction of two components we also need
incident fields defined only locally. If $E$ is a smooth
obstacle and $(\Delta+1)V=0$ near $\overline E$, we write
$S_E(V)=w$ for the unique outgoing solution of
\[
 (\Delta+1)w=0\quad\text{in }\Omega_E,\qquad
 w=-V\quad\text{on }\partial E .
\]
The operator $S_E$ is linear and $S_E(p)=u_E^s$. Only the trace
of $V$ on $\partial E$ enters the exterior problem.

We divide the construction into two problems. First, what
incident field $I$ near $\overline O$ would allow us to replace
$O$ by $K$? We seek two surfaces $\partial K,\partial O$ and a
solution of $(\Delta+1)I=0$ near $\overline O$ such that
\begin{equation}\label{eq:outline-pair}
 W=S_K(I)=S_O(I)\quad\text{in }\Omega_O .
\end{equation}
For a given $I$ and a trial outer surface $\partial O$, the exterior
problem determines the Cauchy data of $I+S_O(I)$ on $\partial O$.
We continue this field inwards and vary the two surfaces until
the continued field vanishes on $\partial K$. Subtracting $I$
in the shell then extends $S_O(I)$ to an outgoing field in
$\Omega_K$ with trace $-I$ on $\partial K$, which proves
\eqref{eq:outline-pair}.

Second, how can we produce $I$ with the prescribed plane wave
$p$? By \eqref{eq:outline-pair}, both $K$ and $O$ give
the same incident field $p+W$ at $M$. We must therefore choose
$M$ so that
\begin{equation}\label{eq:outline-return}
 I=p+S_M(p)+S_M(W)\qquad\text{near }\overline O .
\end{equation}
Indeed, for $E=K,O$ the field
\[
 p+S_E(I)+S_M(p+W)
\]
vanishes on $\partial M$ and agrees with $I+S_E(I)$ near
$\partial E$ on the exterior side. It is thus the total field
for $M\cup E$. Since $W$ itself depends on $I$, solving
\eqref{eq:outline-pair} and \eqref{eq:outline-return} together
accounts for all repeated reflections.

To solve \eqref{eq:outline-return}, we design $M$ to change the
illumination of the shell by an amount of order one through
$S_M(p)$ while keeping the return operator $W\mapsto S_M(W)$ small.
Take the diameter of $M$ and its distance from the shell both
comparable to $R$. Put $\alpha=(d-1)/2$. A normal displacement
of order $R^{-\alpha}$ on an illuminated patch of measure
comparable to $R^{2\alpha}$ can produce a field of order one
at the shell. Indeed, the wave returning from the patch decays
by a factor of order $R^{-\alpha}$, so the three factors give
$R^{-\alpha}R^{2\alpha}R^{-\alpha}=1$. To make the contributions
add in phase, we choose the oscillations of the displacement
to cancel the phases of incidence and propagation. The leading
contribution is a superposition of plane waves whose density we
control through the amplitude of the displacement. For $d=2$ this
allows us to approximate the required local Helmholtz field to arbitrary
accuracy. For $d=3$ we obtain analogous control of changes in the
axial trace of an axisymmetric field.
For incidence $W$, however, propagation
from the shell to $M$ contributes a further factor $R^{-\alpha}$.

Before choosing the amplitude, we account for the field reflected
by the undeformed surface under incidence $p$. For $d=2$ we use a
flat face. Estimates of the integrals beyond its ends show that
the reflected field tends to $-e^{-\ii x_1}$ as $R\to\infty$ through $\pi\N$.
We therefore subtract $p-e^{-\ii x_1}$ from the target.
For $d=3$ we use the sphere of radius $R$ centered at $4R\mathbf e_3$.
Cancellation between successive degrees in the spherical harmonic
expansion of the scattered field gives a uniform bound on its
axial trace continued to any fixed complex disk about the origin. Along a sequence of
radii tending to infinity, the axial trace of the total field
converges on that disk. This limiting trace gives the
background contribution that we subtract from the target before
choosing the deformation.

In both dimensions the exterior Dirichlet-to-Neumann map of the
reflector is bounded from $H^1$ to $L^2$ uniformly in $R$.
This estimate controls the effect of the deformation. Using also
the extra decay of $W$ on the way to $M$, we show that the return
operator $W\mapsto S_M(W)$ tends to zero in the analytic norms
near the shell.

To see the role of $I$ in \eqref{eq:outline-pair}, consider two circles
of radii $a<b$. For $j\in\mathbb Z$, let $J_j$ and $Y_j$ denote the Bessel
functions of the first and second kinds, respectively, of order $j$,
and let $H_j^{(1)}=J_j+\ii Y_j$ denote the Hankel function of the
first kind of the same order. In polar coordinates $(r,\theta)$,
take $I_*=J_1(r)e^{\ii\theta}$. The radial factor in the total field for the outer
circle is
\[
 J_1(r)-\frac{J_1(b)}{H_1^{(1)}(b)}H_1^{(1)}(r).
\]
We can choose $a,b$ so that this factor also vanishes at $a$.
If a plane wave gave the same far-field pattern for both disks, the radial factors
of all angular orders would vanish at both radii. Yet for our choice of
$a,b$ the order-zero factor does not vanish at $a$.

Why is approximation of the incident field enough? For $d=2$,
\cref{prop:local-pair} shows that nonuniqueness persists for an open
set of incident fields. For each $I$ sufficiently close to $I_*$ in
the norm of Section~\ref{sec:central-pair}, we can deform the two
circles to obtain strictly convex domains $K\Subset O$ with real analytic
boundaries satisfying \eqref{eq:outline-pair}.

Vanishing of the inner trace gives
one complex equation for the two real displacements. Inward
continuation amplifies the Fourier mode of index $n$ by a factor
comparable to $(b/a)^{|n|}$. We scale the corresponding outer
displacement coefficient by $(a/b)^{|n|}$ and decrease the width of the strip of analyticity as
we move inwards. In these variables the map from the shapes
and the incident field to the inner trace is $C^1$.

The linearized equations couple opposite Fourier indices. At
order zero our conformal parametrization requires the changes
in logarithmic radius to have the same mean on both curves.
Let $u_*$ be the total field for the outer circle with incidence $I_*$. We
divide the inner trace pointwise by $a\partial_r u_*(a,\theta)$. In the
linearization with respect to the shapes, the common change of scale
determines the real part of the mean of this normalized trace. We first
apply the implicit function theorem to the projected equation, leaving
only the imaginary part of the mean to be determined. The remaining scalar equation follows from
Green's identity for $v=\re u$ and $w=\im u$, where $u$ is the
inward continuation of $I+S_O(I)$. With $\nu$ pointing out of $K$,
write $[v,w]=v\partial_\nu w-w\partial_\nu v$. Since $u$ vanishes on
the outer curve,
\[
 0=\int_{\partial K}[v,w]\dd S
   =\im\int_{\partial K}\overline u\,\partial_\nu u\dd S.
\]
Near the reference annulus the coefficient of this imaginary mean is
nonzero, so the mean vanishes. The resulting map $I\mapsto W$ is
Lipschitz. To solve \eqref{eq:outline-return}, we choose a reflector
for which $p+S_M(p)$ is close to $I_*$ and the return operator is
small. Both estimates persist when we approximate the reflector by
a real analytic one at fixed $R$. The right side of the matching
equation is then a contraction on a closed ball about $I_*$.

For $d=3$, we impose rotational symmetry about the direction of
incidence. Each degree contributes only one real axisymmetric spherical
harmonic. To obtain two independent real eigenfunctions, we start with a
spherical shell of inner radius $a$ and outer radius $b$. We fix
$b-a=2\pi$ and vary $a$ until the second radial mode of degree zero and
the first radial mode of degree six resonate at eigenvalue one. No other degree
resonates. The ratios of the radial derivatives at the two
boundaries have opposite signs in these modes. More precisely,
the reference total field $u_*$ satisfies
\[
 b\partial_r u_*(b,\theta)=1+\ii P_6(\cos\theta),\qquad
 a\partial_r u_*(a,\theta)=1+\ii\beta P_6(\cos\theta),\qquad \beta<0,
\]
where $P_n$ denotes the Legendre polynomial of degree $n$ and $\theta$
is the polar angle from the axis. To handle the high degrees, we eliminate
the inner displacement from the linearized trace equations. The leading
operator sends degree $n$ to degrees at most $n+6$. The coefficient at $n+6$ is proportional to
$\beta-(b/a)^6$, which cannot vanish since $\beta<0$. For a
large exponential weight this term dominates the lower shifts.
The remainder can raise degrees by twelve, but its coefficients
tend to zero. We therefore fix the weight before choosing the
cutoff for the high degrees.

It remains to correct finitely many low degrees. Once we have matched
the real part of the prescribed trace variation in the projected
problem, the linearized flux constraint from Green's identity
forces the imaginary part of the residual to have zero spherical
mean. The conformal parametrization, however, requires the changes in
logarithmic radius on the two surfaces to have the same mean
with respect to the meridian angle. At the resonant degree six, varying the
incident field has no effect to first order. We therefore use degree
twelve of the inner displacement to correct the degree-six residual, since
$P_6P_{12}$ has a nonzero component of degree six.
Degree fourteen then corrects the meridian mean without disturbing
degree six. Varying finitely many coefficients of the incident field
resolves the remaining equations. Combined with the boundary
displacements, these variations give a bounded right inverse for the
projected linearization.

A regular axisymmetric Helmholtz field is determined locally by its values
on an open interval of the axis. We now vary the axial trace of the
incident field together with the two surfaces. For
each correction $v$ in a finite-dimensional cube we choose a
reflector that approximately produces the corrected trace.
Both the error in approximating this trace and the return operator depend
continuously on $v$ and are uniformly small on the cube. Treating them as independent parameters, we solve the
matching equations by the implicit function theorem and obtain
a new correction $v'$. Substituting the actual error and operator
gives a continuous self-map $v\mapsto v'$ of the cube
(\cref{lem:finite-match}). At a fixed point given by Brouwer's
theorem, the chosen reflector gives exact agreement at finite
separation.

For several pairs we first place the shells far enough apart
that the field scattered by each is small near all the others.
We then choose a single reflector to approximate the required
incident fields simultaneously. The field at each shell now
includes the waves scattered by the other shells, as made
precise in Section~\ref{sec:assembly}. Once the equations hold
at all $N$ shells, replacing any $K_j$ by $O_j$ leaves the
incident fields at all the other components unchanged. This
gives the $2^N$ choices in \cref{cor:many-components}.

Table~\ref{tab:construction} compares the two constructions.
Section~\ref{sec:assembly} also gives the uniform estimate
for the exterior Dirichlet-to-Neumann map used in both.
Section~\ref{sec:plane} treats $d=2$. For $d=3$ we construct
the shells in Section~\ref{sec:shell} and the reflector in
Section~\ref{sec:sphere-dtn}. Section~\ref{sec:main-proofs}
proves the main results. Section~\ref{sec:questions} discusses
connected obstacles and the number of incident directions needed
for uniqueness.

\begin{table}[!htb]
\centering
\caption{Construction of the shell and the common reflector.}
\label{tab:construction}
\small
\begin{tabular}{@{}lll@{}}
\toprule
 & $d=2$ & $d=3$\\
\midrule
Angular modes & $\cos\theta,\sin\theta$ & $1,P_6(\cos\theta)$\\
Local problem & \cref{prop:local-pair} & \cref{prop:spatial-trace,prop:right-inverse}\\
Initial reflecting surface & Flat face & Sphere\\
Reflected field & \cref{prop:mirror,lem:return} & \cref{prop:axial-control,lem:affine-target}\\
Fixed point & Contraction & Brouwer's theorem\\
Exact agreement & \cref{prop:planar-match} & \cref{prop:spatial-match}\\
\bottomrule
\end{tabular}
\end{table}

\section{Combining the scattered fields}\label{sec:assembly}

We first record a restriction on the region where the obstacles
differ. Let $D_1=M\cup K$ and $D_2=M\cup O$ be sound-soft obstacles,
where $K\Subset O$ are bounded strictly convex domains with $C^2$
boundaries and $M$ is either empty or an obstacle with
$\overline M\cap\overline O=\varnothing$.
If $u_{D_1}^\infty=u_{D_2}^\infty$ for $p_{\hat{\mathbf d}}$, then
$U_{D_1}=U_{D_2}$ in $\Omega_{D_2}$ by Rellich's lemma and
unique continuation. In particular, $U_{D_1}$ vanishes on
$\partial O$ as well as on $\partial K$.

The real and imaginary parts of $U_{D_1}$ are linearly independent
in $\Omega_{D_1}$ \cite{gintides} and hence, by unique continuation,
in $A=O\setminus\overline K$. Thus $k^2$ is a multiple Dirichlet
eigenvalue of $A$.
Numbering the eigenvalues $\lambda_j$ in increasing order with
multiplicity, we obtain from the Krahn--Szeg\H{o} inequality \cite{bp}
\[
 k^2\ge\lambda_2(A)\ge
 \lambda_1(B_1)\left(\frac{2|B_1|}{|A|}\right)^{2/d}.
\]
Consequently,
\begin{equation}\label{eq:shell-volume}
 k^d|A|\ge 2|B_1|\lambda_1(B_1)^{d/2}
\end{equation}
regardless of the size or position of $M$.

We now fix $k=1$ and $\hat{\mathbf d}=\hat{\mathbf d}_0$
throughout the construction. Let $B_r(\mathbf z)$ be
the open ball of radius $r$ about $\mathbf z$, and write $B_r=B_r(0)$.
For $E$ and $V$ as in Section~\ref{sec:ideas}, let $\nu$ be the
outward unit normal to $E$. Denote the normal derivative of the
total field, taken from $\Omega_E$, by
\[
 g_E(V)=\left.\partial_\nu\bigl(V+S_E(V)\bigr)\right|_{\partial E}.
\]
The outgoing fundamental solution is
$\Phi(\mathbf x)=F(|\mathbf x|)$, where
\[
 F(r)=
 \begin{cases}
  \ii H_0^{(1)}(r)/4,&d=2,\\
  e^{\ii r}/(4\pi r),&d=3.
 \end{cases}
 \qquad (\Delta+1)\Phi=-\delta_0 .
\]
Since $V$ solves the Helmholtz equation near $\overline E$,
Green's representation formula for sound-soft scattering \cite{ck} gives
\begin{equation}\label{eq:layer}
 S_E(V)(\mathbf x)=-\int_{\partial E}\Phi(\mathbf x-\mathbf y)g_E(V)(\mathbf y)\dd S_{\mathbf y},
 \qquad \mathbf x\in\Omega_E .
\end{equation}

In a multiple scattering problem \cite{martin}, each component
scatters the sum of the imposed wave and the fields from the other
components. If replacing one component leaves its scattered field
unchanged near the others, they receive exactly the same incident
fields. We use this observation at $N$ locations simultaneously.

\begin{lemma}\label{lem:assembly}
Let $M$ be a bounded smooth strictly star-shaped domain and let
$\mathcal B_j$ be open balls, $1\le j\le N$, with all $N+1$ closures
pairwise disjoint. Suppose that
$K_j\Subset O_j\Subset \mathcal B_j$ are smooth strictly convex domains and
$I_j$ solves the Helmholtz equation near $\overline{\mathcal B}_j$. Assume that
\begin{equation}\label{eq:local-agreement}
 S_{K_j}(I_j)=S_{O_j}(I_j)\quad\text{in }\Omega_{O_j}.
\end{equation}
Write $W_j$ for the common field outside $\overline{\mathcal B}_j$,
set $W_\Sigma=\sum_{j=1}^N W_j$ near $\overline M$ and let
$v=S_M(p)+S_M(W_\Sigma)$. If
\begin{equation}\label{eq:assembly}
 I_j=p+v+\sum_{l\ne j}W_l\qquad\text{near }\overline{\mathcal B}_j
 \quad(1\le j\le N),
\end{equation}
then the $2^N$ unions $M\cup\bigcup_j E_j$, with $E_j=K_j$ or $O_j$,
have connected exteriors and the same far-field pattern. Their total
fields agree outside $\overline M\cup\bigcup_j\overline O_j$.

For $N=1$ omit the subscripts on $K,O,I,W$. If $W\not\equiv0$,
$u_K^\infty\ne u_O^\infty$ and $|S_E(p)|<1$ on $\partial M$ for $E=K,O$,
then \eqref{eq:active-components} holds.
\end{lemma}

\begin{proof}
Each exterior is connected. A path to infinity can be rerouted
around each closed component in a thin collar of its connected
boundary, since the closures are pairwise disjoint. The sum
\[
 p+v+\sum_{j=1}^N S_{E_j}(I_j)
\]
solves the Helmholtz equation in the exterior of the chosen union
and has outgoing scattered part. Near $\partial E_j$, the field
from $E_l$ is $W_l$ for each $l\ne j$. Hence \eqref{eq:assembly}
reduces the sum to $I_j+S_{E_j}(I_j)$, which vanishes on
$\partial E_j$. On $\partial M$ the trace is $p+v+\sum_j W_j=0$.
Thus exterior uniqueness identifies the sum with the total field.

Strict nesting and separation give $2^N$ distinct unions.
By \eqref{eq:local-agreement} the total fields agree in
$\R^d\setminus(\overline M\cup\bigcup_j\overline O_j)$.

For $N=1$, equality of the far-field patterns of $M\cup E$ and $E$ alone,
with $E=K$ or $O$, would imply $p+S_E(p)=0$ on $\partial M$ by
continuity from the common exterior. This contradicts $|S_E(p)|<1$
there. If the common far-field pattern of the two unions equals $u_M^\infty$,
subtracting $p+S_M(p)$ from the total field for either union gives
\[
 W=-S_M(W)\quad\text{in }
 \R^d\setminus(\overline M\cup\overline{\mathcal B}_1).
\]
The right side solves the equation in a slightly larger ball
containing $\overline{\mathcal B}_1$ and disjoint from $\overline M$.
It agrees with $W$ on the intervening annulus, so together
they define an entire outgoing Helmholtz solution. Such a
solution vanishes identically \cite{ck}, contrary to $W\not\equiv0$.
\end{proof}

To control the change in the reflected field in both constructions,
we need an estimate for the Dirichlet-to-Neumann map that is
uniform as the reflector grows. Let $\Gamma_R$
be the smooth boundary of a bounded domain containing $\mathbf z_R$ and
let $\nu$ point out of the domain. Suppose that, for some
$c_1,c_2>0$ independent of $R\ge1$,
\[
 \mathbf X=\mathbf y-\mathbf z_R,\qquad |\mathbf X|\le c_2 R,\qquad \mathbf X\cdot\nu\ge c_1R
 \quad(\mathbf y\in\Gamma_R).
\]
For a smooth outgoing exterior solution $v$ with boundary trace $f$,
\begin{equation}\label{eq:uniform-dtn}
 \|\partial_\nu v\|_{L^2(\Gamma_R)}
 \le C\left(\|f\|_{L^2(\Gamma_R)}+
             \|\nabla_{\Gamma_R}f\|_{L^2(\Gamma_R)}\right),
\end{equation}
where $C$ depends only on $d,c_1,c_2$. This is the classical
Morawetz--Ludwig estimate for star-shaped obstacles \cite{cgls,ml}.
To see the uniformity in $R$, use the multiplier identity centered
at $\mathbf z_R$, with exterior normal $-\nu$ on $\Gamma_R$ and
nonpositive flux through an enclosing sphere \cite{ms}. After division
by $R$, the coefficient of $|\partial_\nu v|^2$ on the left is
$\mathbf X\cdot\nu/R\ge c_1$, while $|\mathbf X|/R\le c_2$ and
$(d-1)/R\le d-1$.

\section{The two-dimensional construction}\label{sec:plane}

We first solve \eqref{eq:outline-pair} for every incident field
$I$ near the cylindrical wave $I_*$. The common scattered field
$W$ will be Lipschitz continuous in $I$. Thus a reflector for
which $p+S_M(p)$ approximates $I_*$ and $W\mapsto S_M(W)$ has
small norm will allow us to solve \eqref{eq:outline-return}
by contraction.

\subsection{Two nested curves for a local incident field}\label{sec:central-pair}

For $d=2$, $p(\mathbf x)=e^{\ii x_1}$, and the far-field pattern of
$\Phi$ is the constant $c=e^{\ii\pi/4}/\sqrt{8\pi}$. For $B>0$ let
$\mathcal P_B=\{\mathbf X\in\C^2:|X_1|,|X_2|<B\}$. Denote by
$\mathcal Y_B$ the space of functions continuous on
$\overline{\mathcal P_B}$ and holomorphic in $\mathcal P_B$ that
satisfy
\[
 (\partial_{X_1}^2+\partial_{X_2}^2+1)I=0\quad\text{in }\mathcal P_B.
\]
Equipped with $\|I\|_{\mathcal Y_B}=\sup_{\overline{\mathcal P_B}}|I|$,
this is a Banach space by the Cauchy estimates on smaller polydisks.
We use the same letter for $I$ and its restriction to real points.
For $0<b_0<B$ and an outgoing Helmholtz solution $W$ in $|\mathbf x|>b_0$
that extends smoothly across the circle $|\mathbf x|=b_0$, set
\begin{equation}\label{eq:measurement-norm}
 \|W\|_*=\sup_{\partial B_{b_0}}(|W|+|\nabla W|).
\end{equation}
Exterior uniqueness makes \eqref{eq:measurement-norm} a norm on
the restrictions to $|\mathbf x|>b_0$. For derivatives with respect to
fields and shapes we regard the complex Banach spaces as real.

For $\mathbf x=r(\cos\theta,\sin\theta)$ the reference field is
$I_*(\mathbf x)=J_1(r)e^{\ii\theta}$, with $I_*(0)=0$. We use the standard
identities and small-argument expansions for Bessel and Hankel functions
in \cite{om}. In particular, the Jacobi--Anger formula gives an entire
extension of $I_*$,
\begin{equation}\label{eq:central-target}
 I_*(\mathbf X)=\frac{1}{2\pi\ii}\int_0^{2\pi}
 e^{\ii\varphi}e^{\ii(X_1\cos\varphi+X_2\sin\varphi)}\dd\varphi .
\end{equation}

For $0<a<b$, let $L=\log(b/a)$. The outgoing mode
$u_j(r,\theta)=H_j^{(1)}(r)e^{\ii j\theta}$ satisfies
\[
 u_j(a,\theta)=R_j u_j(b,\theta),\qquad
 R_j\coloneqq \frac{H_j^{(1)}(a)}{H_j^{(1)}(b)} .
\]

\begin{lemma}\label{lem:planar-radii}
There exist radii $0<a<b$, with $a$ arbitrarily small, for which
$B_a$ and $B_b$ have the same far-field pattern for the incident
wave $I_*$ and
\begin{equation}\label{eq:radial-conditions}
\begin{gathered}
 R_1\in\R,\qquad |R_1|>1,\qquad
 \sup_{n\in\Z}e^{-L|n|}|R_{1+n}|<\infty,\\
 \inf_{n\ge1}e^{-Ln}|R_{1+n}-\overline{R_{1-n}}|>0 .
\end{gathered}
\end{equation}
\end{lemma}

\begin{proof}
For $s=a,b$ and $r>s$ we have
$S_{B_s}(I_*)=-J_1(s)H_1^{(1)}(r)e^{\ii\theta}/H_1^{(1)}(s)$.
If $R_1$ is real, taking real parts in $H_1^{(1)}(a)=R_1 H_1^{(1)}(b)$ gives
$J_1(a)=R_1 J_1(b)$, so the two fields agree for $r>b$.

Let $j_*$ be the first positive zero of $J_1$. Since $J_1'(j_*)<0$,
the Wronskian gives $Y_1(j_*)>0$ and
\[
 (J_1/Y_1)'(r)=-\frac{2}{\pi rY_1(r)^2}
\]
near $j_*$. As $a\downarrow0$,
$J_1(a)/Y_1(a)\to0$. Thus for small $a>0$ there is a real analytic
choice $b=b(a)$ such that
\[
 b(a)\longrightarrow j_*,\qquad
 \frac{J_1(b)}{Y_1(b)}=\frac{J_1(a)}{Y_1(a)},\qquad
 R_1=\frac{Y_1(a)}{Y_1(b)}\longrightarrow-\infty.
\]
For fixed $n\ge1$ we have $1+n>|1-n|$. It follows that
$|R_{1+n}/R_{1-n}|\to\infty$ as $a\downarrow0$, since
\[
 |H_j^{(1)}(a)|\sim\frac{(j-1)!}{\pi}\left(\frac2a\right)^j
 \quad(j\ge1),\qquad
 |H_0^{(1)}(a)|\sim\frac2\pi|\log a|.
\]
Here $H_{-j}^{(1)}=(-1)^j H_j^{(1)}$, and the Wronskian ensures that
$H_j^{(1)}(b)\ne0$ for each $j$. Thus for fixed $n$ the real analytic
function $|R_{1+n}|^2-|R_{1-n}|^2$ has only isolated zeros on
this branch. Choose $a$ outside the countable union of these zero
sets. With $a,b$ now fixed, the large-order expansion in
\cite{om} gives
\[
 R_j=e^{L|j|}(1+o(1))\quad (|j|\to\infty),\qquad
 e^{-Ln}(R_{1+n}-\overline{R_{1-n}})\longrightarrow e^L-e^{-L}>0.
\]
This proves \eqref{eq:radial-conditions} since no term in the infimum vanishes.
\end{proof}

The condition $|R_1|>1$ ensures that the coefficient $1-R_1^2$
of the common change of scale in the linearized mean equation is nonzero.
The final lower bound in \eqref{eq:radial-conditions} separates
the two real displacements in the pair of modes $1+n$ and $1-n$.

Fix the radii in \cref{lem:planar-radii}, taking $a$ small enough that
\begin{equation}\label{eq:mode-zero}
 J_1(b)\ne0,\qquad
 \frac{J_0(a)}{H_0^{(1)}(a)}\ne\frac{J_0(b)}{H_0^{(1)}(b)} .
\end{equation}
Indeed $J_1(a)\ne0$ for small $a>0$, and $J_0(a)/H_0^{(1)}(a)\to0$.
At the limiting radius $j_*$, $J_0'=-J_1$ vanishes, so $J_0$ cannot vanish
there by uniqueness for Bessel's equation.

The total field for $B_b$ with incident wave $I_*$ continues to
$r>0$ as
\begin{equation}\label{eq:base-wave}
 u_*(r,\theta)=\left(J_1(r)-\frac{J_1(b)}{H_1^{(1)}(b)}H_1^{(1)}(r)\right)
 e^{\ii\theta}.
\end{equation}
It vanishes at $a$ as well as at $b$ since
$J_1(a)/H_1^{(1)}(a)=J_1(b)/H_1^{(1)}(b)$. At either radius $s\in\{a,b\}$,
write $\partial_r u_*(s,\theta)=g_s e^{\ii\theta}$. The same Wronskian
identity yields
\[
 g_s=\frac{J_1'(s)H_1^{(1)}(s)-J_1(s)(H_1^{(1)})'(s)}{H_1^{(1)}(s)}
     =-\frac{2\ii}{\pi sH_1^{(1)}(s)},\qquad \frac{b g_b}{a g_a}=R_1 .
\]

To offset the factor $e^{L|j|}$ in the radial continuation, we
require the outer displacement to be analytic on a strip of width
$L_1=L+1$ on either side of the real axis. This leaves one unit
of analytic width at the inner boundary.
For $v(\theta)=\sum_{n\in\Z}v_n e^{\ii n\theta}$ and integers $j\ge0$,
let $\mathcal F_j$ and $\mathcal X_j$ be the Fourier algebras with
respective norms
\[
 \|v\|_j=\sum_{n\in\Z}(1+|n|)^j|v_n|,\qquad
 \|v\|_{j,1}=\sum_{n\in\Z}(1+|n|)^j e^{|n|}|v_n| .
\]
Write $\langle v\rangle=v_0$ for the mean of $v$. Let $\mathcal X_j^0$
be the closed real subspace of $\mathcal X_j$ consisting of real-valued
functions $v$ with $\langle v\rangle=0$. On identifying
the physical plane with $\C$, we parametrize the perturbed annulus
by
\[
 Z(\zeta)=b e^{\ii\zeta+f(\zeta)},\qquad \zeta=\theta+\ii t .
\]
We seek a $2\pi$-periodic $f$ holomorphic in $|t|<L_1$.
Its real part prescribes the change in logarithmic radius.
The mean $f_0$ of $f(\theta+\ii t)$ is independent of $t$,
so the two real displacements must have the same mean.
We set $\im f_0=0$ to fix the angular origin.
Let $P,Q\in\mathcal X_6^0$ have Fourier coefficients
$P_n^{\mathrm F},Q_n^{\mathrm F}$, respectively. For $h\in\R$
we impose $f_0=h$ and
\[
 \re f(\theta)=h+\sum_{n\ne0}e^{-L|n|}P_n^{\mathrm F}e^{\ii n\theta},\qquad
 \re f(\theta+\ii L)=h+Q(\theta).
\]
For $n\ge1$ put $E_n=e^{Ln}$. The two equations
\[
 f_n+\overline{f_{-n}}=2E_n^{-1}P_n^{\mathrm F},\qquad
 E_n^{-1}f_n+E_n\overline{f_{-n}}=2Q_n^{\mathrm F}
\]
give
\[
 \overline{f_{-n}}=\frac{2(Q_n^{\mathrm F}-E_n^{-2}P_n^{\mathrm F})}{E_n-E_n^{-1}},
 \qquad f_n=2E_n^{-1}P_n^{\mathrm F}-\overline{f_{-n}} .
\]
Since $E_n-E_n^{-1}\ge(1-e^{-2L})E_n$, we obtain
\[
 \sum_{n\in\Z}(1+|n|)^6e^{L_1|n|}|f_n|
 \le C_L(\|P\|_{6,1}+\|Q\|_{6,1}+|h|).
\]
For small parameters $\sup|f'|<1/2$ on $|t|\le L_1$, so $Z'$ never
vanishes there. If two values of $Z$ agree, we shift one argument
by a multiple of $2\pi$ to equate the exponents. This gives
$|\zeta_1-\zeta_2|\le|\zeta_1-\zeta_2|/2$, proving injectivity
on the cylinder. The curves $t=0,L$ bound the outer and inner
domains $O,K$, respectively. Both curves lie inside the strip of
holomorphy and are $C^2$ close to separated circles of positive
curvature. Hence the boundaries are real analytic, the domains
are strictly convex, and $K\Subset O$.

Fix $b_0>2b$. For small parameters $\overline O\subset B_{b_0}$.
Since $|Z|\le b e^{L_1+\sup|f|}$, we can fix $B>b_0$ such that
the Cartesian pair $(\re Z,\im Z)$ and the complex neighborhoods
used below lie in $\mathcal P_B$, uniformly in the parameters.
Increasing $t$ moves inwards. On the outer strip
$-L_1\le t\le0$ let $U(\theta,t)$ be the pullback of $I+S_O(I)$
under $Z$. The conformal change of coordinates gives
\begin{equation}\label{eq:strip}
 U_{tt}+U_{\theta\theta}+\chi U=0,\qquad \chi\coloneqq |Z'|^2,\qquad U(\theta,0)=0 .
\end{equation}
Kirsch \cite{kirsch} and Potthast \cite{pott} studied shape
derivatives of the far-field pattern and of boundary integral operators,
respectively. Here we need the shape derivative of the trace at $t=L$, on
the inner side of the moving boundary $t=0$. To continue from $t=0$ to
$t=L$ we must first gain analytic width on the outer strip.

\begin{lemma}\label{lem:planar-trace}
For $(P,Q,h,I)$ near $(0,0,0,I_*)$ in
$\mathcal X_6^0\times\mathcal X_6^0\times\R\times\mathcal Y_B$,
the solution $U$ continues across $t=0$ to $t=L$. The map
\[
 (P,Q,h,I)\longmapsto\big(U(\cdot,L),U_t(\cdot,L)\big)
       \in \mathcal X_6\times\mathcal X_5
\]
is continuously differentiable over the reals.
\end{lemma}

\begin{proof}
For the finitely many low Fourier modes it suffices to control
the parameter dependence of the exterior field in the uniform
norm on $-L_1\le t\le0$. For the high modes we need $C^1$ dependence of
the trace $U(\cdot,-L_1)$ in $\mathcal F_6$, with Fourier weight
$(1+|n|)^6$.

Fix $\alpha_*>0$. For
$\mathbf x\in\Omega_O$ the scattered field has the combined layer
representation
\[
 S_O(I)(\mathbf x)=\int_0^{2\pi}
 \left(\partial_{\nu_{\mathbf y}}\Phi(\mathbf x-\mathbf y)-\ii\alpha_*\Phi(\mathbf x-\mathbf y)\right)
 \Big|_{\mathbf y=Z(\varphi)}\mu(\varphi)|Z'(\varphi)|\dd\varphi .
\]
Here $\mu$ is the density and $\nu_{\mathbf y}$ points out of $O$. Let
$\mathsf K_Z,\mathsf S_Z$ denote the boundary double and single
layers, respectively, including the arclength factor. Taking the
exterior trace gives
\[
 \left(\tfrac12\operatorname{Id}+\mathsf K_Z-
             \ii\alpha_*\mathsf S_Z\right)\mu=-I\circ Z.
\]
For a circle and any $\alpha_*>0$ this operator is invertible on
$C(\Sp^1)$, including at interior eigenvalues
\cite{ck}.

To estimate the variation of the kernels, put $\mathbf x=Z(\theta+\ii t)$,
$\mathbf y=Z(\varphi)$, $\vartheta=\dist(\theta-\varphi,2\pi\Z)$ and $s=|\mathbf x-\mathbf y|^2$.
Closeness in $C^1$ to the circular parametrization gives
$s\asymp(\vartheta+|t|)^2$, where $\asymp$ denotes two-sided bounds
up to positive constants uniform in the variables under consideration.
For unit variations of the shape parameters,
the bounds
\[
 s=O((\vartheta+|t|)^2),\qquad (\mathbf y-\mathbf x)\cdot\nu_{\mathbf y}=O(\vartheta^2+|t|)
\]
hold also after one or two differentiations. Indeed, $\mathbf x-\mathbf y$ and
its variations are $O(\vartheta+|t|)$. For the second estimate, insert
$Z(\theta)$ between $\mathbf y$ and $\mathbf x$ and use
$Z'(\varphi)\cdot\nu_{\mathbf y}=0$ for every shape. Near $s=0$ we have
$\Phi(\mathbf x-\mathbf y)=A_1(s)\log s+A_2(s)$ with analytic $A_1,A_2$
\cite{om}. Taking the normal derivative multiplies
the $s$-derivative by $2(\mathbf y-\mathbf x)\cdot\nu_{\mathbf y}$. Both kernels and their
first two variations are therefore bounded by
\[
 C\left(1+|\log(\vartheta+|t|)|+
            \frac{|t|}{(\vartheta+|t|)^2}\right).
\]
The integral in $\varphi$ is bounded uniformly in $(\theta,t)$ since
$\int_0^\pi |t|(\vartheta+|t|)^{-2}\dd\vartheta\le1$ for $t<0$.

At $t=0$ the jump term $\tfrac12\operatorname{Id}$ is independent
of the shape. Taylor's formula applied to the remaining kernels,
followed by integration in $\varphi$, gives $C^1$ dependence in
operator norm with a quadratic remainder. A Neumann series gives
the same property for the inverse near the circle. As $(P,Q,h,I)$ vary, denote the
first variations of $I$ and $Z$ by $\delta I$ and $\delta Z$.
The differential of $-I\circ Z$ at fixed $\varphi$ is
\[
 -(\delta I)(Z(\varphi))-\nabla I(Z(\varphi))\cdot\delta Z(\varphi) .
\]
Cauchy estimates in the polydisk bound the first two derivatives
of $I$ near the curves by $C\|I\|_{\mathcal Y_B}$. Thus the
density is jointly $C^1$ with a locally uniform quadratic
remainder. For $t<0$ we first integrate the Taylor remainder in $\varphi$
and then take the supremum over $t$. The integral bound above
thus gives a uniform quadratic remainder for $U$ up to $t=0$. At fixed strip coordinates, the
difference quotients of $U$ with respect to the parameters are continuous
up to $t=0$ and vanish there.
They converge uniformly on the closed strip to the derivative
extended by zero at $t=0$. In particular each Fourier coefficient
of $U$ depends $C^1$ on the parameters in $C([-L_1,0])$.

At $t=-L_1$ the curve stays a positive distance from $\partial O$.
Write $\mathbf x(\theta)=(\re Z,\im Z)$ on this curve and set
$\mathbf x^0(\theta)=b e^{L_1}(\cos\theta,\sin\theta)$.
By the Fourier estimate on $f$, the map $(P,Q,h)\mapsto\mathbf x-\mathbf x^0$
is smooth into $\mathcal F_6^2$ and vanishes at the origin.
The Taylor coefficients of $I$ at $\mathbf x^0(\theta)$,
\[
 c_\alpha(\theta)=\partial^\alpha I(\mathbf x^0(\theta))/\alpha!,
 \qquad \alpha=(\alpha_1,\alpha_2)\in\Z^2,\quad \alpha_1,\alpha_2\ge0,
\]
extend to a strip $|\im\theta|\le\sigma$ with $\sigma>0$. For $B$
large, a polydisk of fixed radius $r_0>0$ about each $\mathbf x^0(\theta)$
in this strip lies inside $\mathcal P_B$. Cauchy's inequality and
a shift of contour in the Fourier integral give
\[
 |(c_\alpha)_n|\le \|I\|_{\mathcal Y_B}r_0^{-|\alpha|}e^{-\sigma|n|},
 \qquad \|c_\alpha\|_6\le C_\sigma\|I\|_{\mathcal Y_B}r_0^{-|\alpha|}.
\]
For $\varepsilon_{\mathbf x}=\sum_{m=1}^2\|x_m-x_m^0\|_6<r_0/2$,
the sum of the norms of all terms of degree $j$ in
$\sum_\alpha c_\alpha(\mathbf x-\mathbf x^0)^\alpha$ is at most
$C_\sigma\|I\|_{\mathcal Y_B}(\varepsilon_{\mathbf x}/r_0)^j$. A shape derivative
introduces at most the factor $j$ and lowers the degree by one.
The derivative in $I$ replaces $I$ by $\delta I$.

The same estimates hold for each layer kernel as a function of
the target, with a constant in place of $\|I\|_{\mathcal Y_B}$.
Indeed, by separation we may reduce $\sigma$ and $r_0$ so that
$\sum_{j=1}^2(X_j-y_j)^2$ has uniformly positive real part on
these polydisks for all source points $\mathbf y$ and all sufficiently small $(P,Q,h)$.
The kernels and their first derivatives with respect to the source
coordinates and the components of the source normal are bounded and
holomorphic in $\mathbf X$ on these polydisks. Thus the Taylor
series and their first variations converge in $\mathcal F_6$
uniformly in $\varphi$. Integrating against the density with
the arclength factor proves that $U(\cdot,-L_1)$ is $C^1$ in
$\mathcal F_6$.

To recover the high Fourier modes of $U$ on $[-L_1,0]$, we use the two
boundary traces and the low modes of the physical solution throughout the
strip. This also determines the high modes of $U_t(\cdot,0)$. In our
estimates the analytic width increases from zero at $t=-L_1$ to $L_1$ at
$t=0$, then decreases to one at $t=L$. For a closed interval $J$
in either strip use the norm
\[
 \|V\|_{j,J}=\sum_{n\in\Z}(1+|n|)^j\sup_{t\in J}
                  e^{(L_1-|t|)|n|}|V_n(t)|
\]
on families with continuous Fourier coefficients. This space is
complete, since the norm is a weighted sum of uniform norms. It is
an algebra, since at each $t$ the weights are submultiplicative
under convolution by $1+|n|\le(1+|n-l|)(1+|l|)$ and
$|n|\le |n-l|+|l|$. In $\chi=b^2 e^{-2t+f+\bar f}|\ii+f'|^2$
a derivative costs one power of $1+|n|$.
The estimate on $f$ and $e^{(L_1-|t|)|n|-nt}\le e^{L_1|n|}$
give $C^1$ dependence of $\chi$ in
$\|\cdot\|_{5,J}$, with norm bounded by a constant $C_\chi$.
First take $J_-= [-L_1,0]$. For $N=|n|>0$, solving
$-U_n''+N^2 U_n=(\chi U)_n$ with the two Dirichlet data gives
\begin{align*}
 U_n(t)&=\frac{\sinh(-Nt)}{\sinh(NL_1)}U_n(-L_1)
       +\int_{-L_1}^0 G_N(t,r)(\chi U)_n(r)\dd r,\\
 G_N(t,r)&=
 \frac{\sinh(N(L_1+\min(t,r)))\sinh(-N\max(t,r))}
      {N\sinh(NL_1)} .
\end{align*}
The formula for $\sinh$ in terms of exponentials gives
\[
 \frac{\sinh(-Nt)}{\sinh(NL_1)}
 \le C_{L_1} e^{-(L_1+t)N},\qquad
 |G_N(t,r)|\le C_{L_1} N^{-1} e^{-N|t-r|}.
\]
Since $e^{(L_1+t)N-N|t-r|}\le e^{(L_1+r)N}$, for any $V$ we have
\[
 \sup_{-L_1\le t\le0} e^{(L_1+t)N}
 \left|\int_{-L_1}^0 G_N(t,r)(\chi V)_n(r)\dd r\right|
 \le\frac{C_{L_1}L_1}N
 \sup_{-L_1\le r\le0}e^{(L_1+r)N}|(\chi V)_n(r)|.
\]
Let $\mathcal G$ map $V$ to the integral term with $\chi V$ in
place of $\chi U$, projected onto modes $N>N_0$. Its norm in
$\|\cdot\|_{5,J_-}$ is at most $C_{L_1}L_1 C_\chi/N_0$. Take
$N_0$ large enough that this bound is less than $1/2$ and write
$U=U^l+U^h$ for the splitting at $N_0$. Given the finitely many
coefficients of the physical solution in $U^l$, we solve
\[
 U^h=U^{\mathrm b}+\mathcal G U^l+\mathcal G U^h,
\]
where $U^{\mathrm b}$ consists of the high modes contributed by
the boundary data $U_n(-L_1)$.
The exterior estimates give $C^1$ dependence of $U^l$ and $U^{\mathrm b}$
in the weighted norm. The preceding integral estimate also shows that
$\mathcal G$ depends linearly and continuously on $\chi$. Since $\chi$
depends $C^1$ on the shape and $\|\mathcal G\|<1/2$, the Neumann series
gives $C^1$ dependence of $U^h$ on the parameters.

To identify $U^h$ with the high modes of the physical field,
observe that $\mathcal G$ is also a contraction in the weaker
norm $\sup_{n,t}|V_n(t)|$. Indeed,
\[
 \sup_{n,t}|(\chi V)_n(t)|\le
 \sum_j\sup_t|\chi_j(t)|\sup_{n,t}|V_n(t)|
 \le C_\chi\sup_{n,t}|V_n(t)|.
\]
The physical field is bounded in this norm, and its high modes
satisfy the same equation. They therefore agree with $U^h$.

To estimate $\psi=U_t(\cdot,0)$ from the exterior, we split the
integral for each nonzero mode $U_n$ at $r=t$ before
differentiating on $J_-$. The two terms at $r=t$ cancel by
continuity of $G_N$. For $N>0$ and $t\ne r$,
$|\partial_tG_N(t,r)|\le C_{L_1}e^{-N|t-r|}$.
Together with the bounds on $U(\cdot,-L_1)$ and $\chi U$, this
gives uniform convergence of the differentiated Fourier series
up to $t=0$. For $r<0$ and $N>0$,
\[
 \partial_tG_N(0,r)=-\frac{\sinh(N(L_1+r))}{\sinh(NL_1)},\qquad
 |\partial_tG_N(0,r)|\le C_{L_1}e^{Nr}.
\]
Differentiation at $t=0$ contributes the boundary factor
$-N/\sinh(NL_1)$ on $U_n(-L_1)$. Thus for $N>0$,
\[
 e^{L_1N}|\psi_n|\le C_{L_1}N|U_n(-L_1)|
 +C_{L_1}\int_{-L_1}^0 e^{(L_1+r)N}|(\chi U)_n(r)|\dd r .
\]
Direct integration of $U_0''=-(\chi U)_0$ gives
\[
 \psi_0=-\frac{U_0(-L_1)}{L_1}
        -\frac1{L_1}\int_{-L_1}^0(L_1+r)(\chi U)_0(r)\dd r .
\]
Consequently
\[
 \sum_n (1+|n|)^5 e^{L_1|n|}|\psi_n|
 \le C_{L_1}\big(\|U(\cdot,-L_1)\|_6+\|\chi U\|_{5,J_-}\big).
\]
The map from these two inputs to $\psi$ is bounded and linear,
so $\psi$ depends $C^1$ on the parameters in the norm on the left.

For $0\le t\le L$ put $\mathcal I_t=[0,t]$, $D_0(t)=t$ and
$D_N(t)=\sinh(Nt)/N$ for $N>0$. With Cauchy data $(0,\psi)$ at $t=0$, the
continuation satisfies
\begin{equation}\label{eq:continuation}
 U_n(t)=D_N(t)\psi_n-\int_0^t D_N(t-r)(\chi U)_n(r)\dd r,\qquad N=|n|.
\end{equation}
For $0\le r\le t$ the weights satisfy
\[
 e^{(L_1-t)N}|D_N(t-r)|\le
 \frac{C_L}{1+N}e^{(L_1-r)N},\qquad
 e^{(L_1-t)N}|D_N'(t-r)|\le e^{(L_1-r)N}.
\]
Let $\mathcal A$ be the integral operator in
\eqref{eq:continuation}, including the minus sign. Multiplying
the first kernel bound by $(1+N)^5$, taking the supremum
on $\mathcal I_t$ and summing gives
\[
 \|\mathcal A V\|_{5,\mathcal I_t}
 \le C_L C_\chi\int_0^t\|V\|_{5,\mathcal I_r}\dd r .
\]
Iteration gives $\|\mathcal A^j\|\le(C_L C_\chi L)^j/j!$ for $t=L$,
so $(\operatorname{Id}-\mathcal A)^{-1}=\sum_{j\ge0}\mathcal A^j$
depends $C^1$ on the parameters. The factor $(1+N)^{-1}$ in the
bound for $D_N$ gains one order in both terms of
\eqref{eq:continuation}. Hence
\[
 \|U\|_{6,\mathcal I_L}+\|U_t\|_{5,\mathcal I_L}
 \le C_L\left(\sum_n(1+|n|)^5 e^{L_1|n|}|\psi_n|
 +\|\chi U\|_{5,\mathcal I_L}\right),
\]
where the estimate for $U_t$ follows from the bound for $D_N'$
and $D_N(0)=0$. The equation gives $U_{tt}$ in the norm of order
four. All three maps are $C^1$ in the parameters since the
formulas act by bounded linear maps on $\psi$ and $\chi U$.

At $t=0$ the continuation has exterior Cauchy data $(0,\psi)$
in strip coordinates. On both sides the normal derivative pointing
out of $O$ is $-|Z'|^{-1}U_t$, so the boundary terms cancel when
we test the Helmholtz equation across $\partial O$. At $t=L$
the remaining weight is $e^{(L_1-L)|n|}=e^{|n|}$, giving the
claimed differentiability in $\mathcal X_6\times\mathcal X_5$.
\end{proof}

\begin{theorem}\label{prop:local-pair}
For $b_0,B$ as above there are $\eta,C_0,C_1>0$ such that for each
$I$ in the closed ball
$\mathcal U=\{I\in\mathcal Y_B:\|I-I_*\|_{\mathcal Y_B}\le\eta\}$
one can choose strictly convex Jordan domains
$K(I)\Subset O(I)\Subset B_{b_0}$ with real analytic boundaries
satisfying
\begin{equation}\label{eq:local-identity}
 S_{K(I)}(I)=S_{O(I)}(I)\quad\text{in }\Omega_{O(I)} .
\end{equation}
Writing $W(I)$ for the common field on $|\mathbf x|\ge b_0$, we can make
these choices so that
\begin{gather}
 \|W(I)\|_*\le C_0,\qquad
 \|W(I)-W(J)\|_*\le C_0\|I-J\|_{\mathcal Y_B}\quad(I,J\in\mathcal U),
 \label{eq:local-bounds}\\
 W(I)\not\equiv0,\quad u_{K(I)}^\infty\ne u_{O(I)}^\infty,\quad
 \|S_E(p)\|_*\le C_1\quad \big(E=K(I),O(I)\big).
 \label{eq:planar-isolated}
\end{gather}
\end{theorem}

\begin{proof}
To solve $U(\cdot,L)=0$, we divide the trace by $a\partial_r
u_*(a,\theta)$, the derivative of the reference total field with respect to
$\log r$ at $r=a$. Set
\[
 T(\theta)=\frac{U(\theta,L)}{a g_a e^{\ii\theta}},\qquad
 \Pi T=T-\ii\langle\im T\rangle .
\]
We first solve $\Pi T=0$, which leaves only the imaginary part of the mean
of $T$ undetermined. The flux identity then gives the missing equation.
By \cref{lem:planar-trace}, $T$ is $C^1$ with values in
$\mathcal X_6$, since the index shift induced by $e^{-\ii\theta}$
is bounded there. At $(P,Q,h,I)=(0,0,0,I_*)$ the trace vanishes
by \eqref{eq:base-wave}. Fix $I=I_*$ and differentiate at this point
in a direction $(\delta P,\delta Q,\delta h)$. Write $Z_0(\zeta)=b e^{\ii\zeta}$.
The derivative $\delta U$ at fixed strip coordinates includes
the motion of the point at which we evaluate the field. At fixed
physical points the derivative is
\[
 v=\delta U\circ Z_0^{-1}
   -\nabla u_*\cdot(\delta Z\circ Z_0^{-1}).
\]
To justify this differentiation across $|\mathbf x|=b$, work on a fixed
compact subannulus of $a<|\mathbf x|<b e^{L_1}$ containing that circle
in its interior. For all nearby shapes the continued total field
solves the weak Helmholtz
equation there. In strip coordinates, $U$ depends $C^1$ on the shape in
the uniform norm on each side of $t=0$. For each shape variation, the two
traces of $\delta U$ agree because $U(\cdot,0)=0$ for every shape. The inverse coordinate map
varies $C^1$ on this compact set since $Z'$ stays away from zero.
Along a fixed shape direction, write $Z_\tau$ for the coordinate
map and $U^{(\tau)}$ for the pulled-back field at parameter $\tau$.
Then
\[
 \left(\frac{U^{(\tau)}-U^{(0)}}{\tau}\right)\circ Z_\tau^{-1}
       \longrightarrow \delta U\circ Z_0^{-1}
\]
uniformly, by uniform convergence of the difference quotients
and uniform continuity of $\delta U$. Differentiating
$U^{(0)}\circ Z_\tau^{-1}$ gives the second term in $v$ since the
base field has a continuous spatial gradient. Testing the
equation against compactly supported smooth functions and
passing to the limit gives $(\Delta+1)v=0$ across the circle.
The same argument applies on every compact
subannulus of $a<|\mathbf x|<b$. Outside $b$ the derivative agrees with
that of the outgoing combined layer, whose differentiated kernels
remain outgoing by their Hankel expansions. At $a$ the formula for
$v$ means the trace from $r>a$, given by the strip estimates.

The radial velocities at $b$ and $a$ are
\[
 b\left(\delta h+\sum_{n\ne0}e^{-L|n|}\delta P_n^{\mathrm F}e^{\ii n\theta}\right)
 \quad\text{and}\quad a(\delta h+\delta Q).
\]
The tangential derivatives of $u_*$ vanish on both circles.
Since $U(\cdot,0)=0$, the trace of $v$ at $b$ is
\[
 v(b,\theta)=-b g_b e^{\ii\theta}
  \left(\delta h+\sum_{n\ne0}e^{-L|n|}\delta P_n^{\mathrm F}e^{\ii n\theta}\right).
\]
Each Fourier coefficient $v_j(r)$ for $r>b$ is a multiple of
$H_j^{(1)}(r)$ by the radiation condition. Since $(\Delta+1)v=0$ across
$r=b$, uniqueness for the radial initial value problem extends
this representation to $a<r\le b$. Taking the trace gives
$v_j(a)=R_j v_j(b)$. At the moving inner circle
we have
\[
 \delta U(\theta,L)=v(a,\theta)+a g_a e^{\ii\theta}(\delta h+\delta Q).
\]
Dividing by $a g_a e^{\ii\theta}$ and using $b g_b/(a g_a)=R_1$
gives
\begin{equation}\label{eq:inverse-derivative}
 \delta T=(1-R_1^2)\delta h+\delta Q
   -R_1\sum_{n\ne0}e^{-L|n|} R_{1+n}\delta P_n^{\mathrm F} e^{\ii n\theta}
   =\Pi\delta T .
\end{equation}
The sum and $\delta Q$ have zero mean, and $R_1,\delta h$ are
real. Given $w\in\mathcal X_6$ of real mean, we solve
$\Pi\delta T=w$. The mean determines
$\delta h=\langle w\rangle/(1-R_1^2)$. Since $\delta P,\delta Q$ are real
and $w$ can be complex, we combine the equation at $n\ge1$ with
the conjugate of the equation at $-n$ to obtain
\[
 \begin{aligned}
 w_n&=\delta Q_n^{\mathrm F}-R_1 e^{-Ln}R_{1+n}\delta P_n^{\mathrm F},\\
 \overline{w_{-n}}&=\delta Q_n^{\mathrm F}-R_1 e^{-Ln}\overline{R_{1-n}}\delta P_n^{\mathrm F} .
 \end{aligned}
\]
Subtracting gives
\[
 \delta P_n^{\mathrm F}=-\frac{w_n-\overline{w_{-n}}}
 {R_1 e^{-Ln}(R_{1+n}-\overline{R_{1-n}})},\qquad
 \delta Q_n^{\mathrm F}=w_n+R_1 e^{-Ln}R_{1+n}\delta P_n^{\mathrm F} .
\]
The negative modes of both real variations are the conjugates of
the positive ones. By \eqref{eq:radial-conditions} each positive
pair is bounded in modulus by $C(|w_n|+|w_{-n}|)$. Multiplication
by $(1+n)^6 e^n$ and summation give
\[
 |\delta h|+\|\delta P\|_{6,1}+\|\delta Q\|_{6,1}\le C\|w\|_{6,1}.
\]
Thus the shape derivative of $\Pi T$ is an isomorphism from
$\mathcal X_6^0\times\mathcal X_6^0\times\R$ onto the real Banach
space $\{w\in\mathcal X_6:\im\langle w\rangle=0\}$. By the implicit
function theorem \cite{deimling},
there are $C^1$ functions $P,Q,h$ of $I$ near $I_*$, vanishing at
$I_*$, for which $\Pi T=0$.

It remains to show that the imaginary part of the mean of $T$ vanishes.
Since $\Pi T=0$, we have $T=\ii\gamma$ for some real $\gamma$, and hence
$U(\theta,L)=\ii\gamma a g_a e^{\ii\theta}$.
The variable $t$ increases inwards, so the outward flux across
a level curve is $-\im\int_0^{2\pi}\overline U U_t\dd\theta$.
The arclength and normal derivative factors $|Z'|$ and $|Z'|^{-1}$
cancel. By periodicity and \eqref{eq:strip} with $\chi$ real,
\[
 \frac{\dd}{\dd t}\im\int_0^{2\pi}\overline U\,U_t\dd\theta
 =\im\int_0^{2\pi}
 (|U_t|^2+|U_\theta|^2-\chi|U|^2)\dd\theta=0 .
\]
Since $U(\cdot,0)=0$, the imaginary part of the integral on the left
vanishes at $t=0$ and hence throughout $[0,L]$. At $t=L$ this gives
\[
 0=-\gamma\re\int_0^{2\pi}
             \overline{a g_a e^{\ii\theta}}U_t(\theta,L)\dd\theta .
\]
The real part of this integral is $-2\pi a^2|g_a|^2$ at the base point,
since $U_t(\theta,L)=-a g_a e^{\ii\theta}$ there. After shrinking
the neighborhood it stays negative, so $\gamma=0$.

The continued total field therefore vanishes on $\partial K$. In physical
coordinates, we subtract $I$ from this field in $O\setminus\overline K$.
The difference has trace $-I$ on $\partial K$ and agrees with $S_O(I)$ in
value and normal derivative on $\partial O$. Together they form an
outgoing solution in $\Omega_K$, so exterior uniqueness for $K$ gives
\eqref{eq:local-identity}.

On $\partial B_{b_0}$ the combined layer for $O$ and its first
spatial derivatives have smooth kernels. The dependence of the
density and shapes on $I$ therefore makes
$I\mapsto(W(I),\nabla W(I))|_{\partial B_{b_0}}$ continuously
differentiable in the uniform norm. Its derivative is bounded
on a sufficiently small open ball about $I_*$ by continuity at
$I_*$. Take $\mathcal U$ to be a smaller closed ball. Integrating
the derivative along the segment from $I$ to $J$ gives the second
bound in \eqref{eq:local-bounds}, and comparison with $W(I_*)$
gives the first.

To prove \eqref{eq:planar-isolated}, recall that
$K(I_*)=B_a$, $O(I_*)=B_b$ and both parametrizations depend
continuously on $I$ in $C^2$.
For the plane wave $p$ and the two reference disks, the mean of
$S_{B_r}(p)$ on $\partial B_{b_0}$ is
\[
 -\frac{J_0(r)}{H_0^{(1)}(r)}H_0^{(1)}(b_0),\qquad r=a,b .
\]
Indeed, $p$ has mean $J_0(r)$ on $\partial B_r$, and the mean
of the outgoing field is a multiple of $H_0^{(1)}$. By \eqref{eq:mode-zero}
these scattered means differ for $r=a,b$. Both depend continuously
on the boundary for fixed incidence $p$. For $K(I)$ we use the
boundary kernel estimates for $O(I)$ with reference radius $a$,
since the inner curve converges in $C^2$. Thus the two means
remain distinct for $I\in\mathcal U$ if $\eta$ is small. Equality
of the far-field patterns would imply equality of the scattered fields
in $\R^2\setminus\overline B_{b_0}$ by Rellich's lemma, hence
equality of their means on $\partial B_{b_0}$.

For the plane wave $p$, the scattered fields and their first spatial
derivatives on $\partial B_{b_0}$ depend continuously on the shapes. Thus
for sufficiently small $\eta$ we have $\|S_E(p)\|_*\le C_1$ for
$E=K(I),O(I)$ and all $I\in\mathcal U$, with a common constant $C_1$.
Since \eqref{eq:mode-zero} and \eqref{eq:base-wave} give $W(I_*)\not\equiv0$,
\eqref{eq:local-bounds} implies $W(I)\not\equiv0$ for all $I\in\mathcal U$
if $\eta$ is sufficiently small.
\end{proof}

To estimate the field incident on the distant reflector, let $W$
be any outgoing solution as in \eqref{eq:measurement-norm}. With
$\nu_{\mathbf y}$ pointing out of $B_{b_0}$, Green's representation
\cite{ck} gives
\begin{equation}\label{eq:central-radiation}
 W(\mathbf x)=\int_{\partial B_{b_0}}\!
 \big(W(\mathbf y)\partial_{\nu_{\mathbf y}}\Phi(\mathbf x-\mathbf y)
           -\Phi(\mathbf x-\mathbf y)\partial_{\nu_{\mathbf y}}W(\mathbf y)\big)\dd S_{\mathbf y},\qquad |\mathbf x|>b_0 .
\end{equation}
The Hankel expansion gives, for $r=|\mathbf x|\ge 2b_0+1$,
\begin{equation}\label{eq:outgoing-amplitude}
 |W(\mathbf x)|+|\nabla W(\mathbf x)|\le C r^{-1/2}\|W\|_*,
 \qquad |\nabla(e^{-\ii r}W(\mathbf x))|\le C r^{-3/2}\|W\|_* .
\end{equation}
In fact $|\mathbf x-\mathbf y|=r+O(1)$ and
$\nabla_{\mathbf x}(|\mathbf x-\mathbf y|-r)=O(r^{-1})$ on the circle.
Write $F(s)=e^{\ii s}\beta(s)$. The large-argument expansions in
\cite[Section~10.17]{om} give $\beta(s)=O(s^{-1/2})$,
$\beta'(s)=O(s^{-3/2})$ and $\beta''(s)=O(s^{-5/2})$. For the differentiated kernel the
additional factor $\partial_{\nu_{\mathbf y}}|\mathbf x-\mathbf y|$ is bounded with
$\mathbf x$-gradient $O(r^{-1})$. Inserting these estimates in
\eqref{eq:central-radiation} proves \eqref{eq:outgoing-amplitude}.
The same integral gives the holomorphic evaluation of $W$ when
$\mathbf x$ is replaced by $\mathbf x+\mathbf X$ with $\mathbf x$ real and $\mathbf X\in\overline{\mathcal P_B}$,
provided $r$ is sufficiently large in terms of $B,b_0$.
The distance then means the square root of
$\sum_{j=1}^2(x_j+X_j-y_j)^2$ with positive real part.
It is $r+O_{B,b_0}(1)$, so the bound for $|W|$ holds in that
polydisk with a constant depending on $B,b_0$.

\subsection{The reflecting face and the normal derivative}
\label{sec:pressure}\label{sec:planar-normal}

We first construct an auxiliary reflector with a flat face
containing the segment $y_1=R$, $|y_2|\le R$. The flat face
allows an explicit reflection formula. Once we have chosen $R$,
we approximate the deformed reflector by real analytic ones
and solve the matching equations for one of these approximants
(Section~\ref{sec:finite-distance}). We keep $B>b_0>0$ arbitrary
so that one polydisk can later contain several pairs.

At $(R,s)$ the incident plane wave has phase $R$ and propagation
back to the origin adds $\sqrt{R^2+s^2}$. A real oscillatory
displacement of the face has two conjugate terms. We choose the
phase of one to cancel the sum $R+\sqrt{R^2+s^2}$. Since both
the displacement and the outgoing kernel are of order $R^{-1/2}$,
integration along the face can produce a field of order one.
For incidence $W$ the decay on the way to the face supplies
another factor $R^{-1/2}$.

Fix $J=(1/4,1/2)$ and $A\in C_c^\infty(J;\C)$, extended by zero.
For $s,t\in\R$ and sufficiently large $R$ define
\begin{equation}\label{eq:displacement}
 \ell(t)=\sqrt{1+t^2},\quad \omega(t)=\frac{(1,t)}{\ell(t)},\quad
 h_R(s)=\frac{2}{\sqrt R}\re\left\{
  A(s/R)e^{-\ii R(1+\ell(s/R))}\right\}.
\end{equation}
The vector $\omega(t)$ points from the origin to $(R,Rt)$.
With $t=s/R$, the conjugate term leaves the doubled phase $2R(1+\ell(t))$.
On $J$, $\ell'(t)=t/\ell(t)$ is bounded away from zero, and the displaced
part of the face stays far from the corners. For each fixed integer $j\ge0$,
\[
 \supp h_R\subset RJ,\qquad
 \|\partial_s^j h_R\|_\infty\le C_{A,j}R^{-1/2}.
\]
Indeed each derivative of $A(s/R)$ gains a factor $R^{-1}$,
and the first derivative of $R\ell(s/R)$ is $\ell'(s/R)$,
with the higher ones uniformly bounded on the support.

Consider the triangle with vertices $(R,\pm(R+10))$ and
$(2R+10,0)$. To round its vertices inward over a distance independent of $R$, set
\[
 m_R(\mathbf y)=\max\left\{R-y_1,\,
 \frac{y_1+y_2-2R-10}{\sqrt2},\,
 \frac{y_1-y_2-2R-10}{\sqrt2}\right\}.
\]
Let $\psi$ be a smooth nonnegative radial mollifier supported
in $B_1$ with integral one. By convexity,
$\psi*m_R\ge m_R$, so the open convex set $\{\psi*m_R<0\}$
lies in the triangle. At $\mathbf z_R=(4R/3,0)$ the defining function
is strictly negative for large $R$. Convexity then precludes
a vanishing gradient on the zero level, so the boundary is
smooth. Convolution preserves any affine piece that is maximal
throughout a unit ball. Thus rounding affects only fixed
neighborhoods of the vertices. In particular the segment
$(R,s)$, $|s|\le R$, stays on the boundary, since the two
other affine functions are at most $-10/\sqrt2$ there and all
three are $1$-Lipschitz. Replace this segment by
\[
 Y_h(s)=(R+h_R(s),s),\qquad -R\le s\le R ,
\]
and denote the resulting domain and its boundary by $M_R$ and
$\Gamma_R$. Write $\Gamma_f$ for the graph and
$\Gamma_b=\Gamma_R\setminus\Gamma_f$. The domain lies to the
right of $\Gamma_f$, which stays clear of the other sides since
$\supp h_R$ is a distance of order $R$ from the vertices.

The original rounded triangle contains $B_{R/5}(\mathbf z_R)$ for large $R$,
since $m_R(\mathbf z_R)\le-R/3$ and $m_R$ is $1$-Lipschitz.
Let $\nu_R$ be the outward unit normal to $M_R$. At an unchanged boundary point $\mathbf y$ convexity gives
$(\mathbf y-\mathbf z_R)\cdot\nu_R\ge R/5$. On the graph the same dot product is
\[
 \frac{R/3-h_R(s)+s h_R'(s)}{\sqrt{1+h_R'(s)^2}}
 \ge R/6
\]
for large $R$. Thus for constants independent of $R$,
\begin{equation}\label{eq:uniform-star}
 (\mathbf y-\mathbf z_R)\cdot\nu_R\ge R/6,\qquad
 |\mathbf y-\mathbf z_R|\le C R,\qquad |\Gamma_R|\le C R .
\end{equation}
The length bound follows from the side lengths, the fixed
roundings and the bound on $h_R'$. The first inequality gives
strict star-shapedness with respect to a ball about $\mathbf z_R$.
Constants in the estimates below may depend on $A,B,b_0$, the
rounding and the central construction, but are uniform in $R$
and in the outgoing field $W$.

Write $S_R=S_{M_R}$ and $g_R=g_{M_R}$. To estimate
$g_R(p)$ we place a finite line source just behind the face.
Its field approximates the reflection of $p$ by the infinite
line. We will integrate the error in the normal derivative
against a kernel that vanishes on $y_1=R$.

For the radial kernel $F$ the small-argument formulas and large-argument
expansions in \cite{om} give
\begin{align}
 |F(r)|&\le C(1+|\log r|),\quad |F'(r)|\le C/r
         \qquad(0<r\le1),\label{eq:small-kernel}\\
 F(r)&=e^{\ii r}\beta(r),\qquad
 \beta(r)=c r^{-1/2}+O(r^{-3/2}),\label{eq:large-kernel}\\
 |\beta^{(j)}(r)|&\le C_j |r|^{-1/2-j}\qquad (j=0,1,2).\notag
\end{align}
The bounds in \eqref{eq:large-kernel} hold for $\re r\ge1$,
$|\im r|\le C_B$ for any fixed $C_B$, after adjusting the
constants on compact sets. For the derivative bounds one can
apply Cauchy estimates to $e^{-\ii r}F(r)$ in a smaller sector
about the positive real axis.

\begin{lemma}\label{lem:line-potential}
For every $\alpha\in\R$,
\begin{equation}\label{eq:plane-layer}
 \int_{\R}\Phi(\alpha,t)\dd t=\frac{\ii}{2}e^{\ii|\alpha|}.
\end{equation}
Moreover, for every $c_3>0$ there exists $C>0$ such that
whenever $T\ge1$ and $|\alpha|\le c_3T$,
\[
 \left|\int_T^\infty\Phi(\alpha,t)\dd t\right|
 +\left|\int_T^\infty\nabla\Phi(\alpha,t)\dd t\right|
 \le CT^{-1/2}.
\]
The same estimate holds on $(-\infty,-T]$.
\end{lemma}

\begin{proof}
By the Fourier transform formula in \cite{ch}, the right side of
\eqref{eq:plane-layer} is
$\sqrt{2\pi}$ times the unitary Fourier transform of $\Phi(\alpha,\cdot)$
at $\xi=0$. To justify the improper integral on the left,
truncate both rays at $|t|=T$. After $t\mapsto-t$ on the negative ray,
the phases are $\sqrt{\alpha^2+t^2}\pm\xi t$. For $t\ge T\ge2(1+|\alpha|)$
and $|\xi|\le1/4$, their derivatives are nondecreasing and bounded
below by $1/2$. Thus \eqref{eq:large-kernel} and integration by parts
as in \eqref{eq:parts} below give $O(T^{-1/2})$ for both tails,
uniformly in $\xi$ and locally uniformly in $\alpha$. The uniform limit thus
represents the distributional transform near $\xi=0$. At $\alpha=0$ continuity
follows from the same bound and the integrable majorant
$C(1+|\log|t||)$ in \eqref{eq:small-kernel} for $|t|,|\alpha|\le1$.

We now estimate the tails for $|\alpha|\le c_3T$. Set
$r(t)=\sqrt{\alpha^2+t^2}$. For $t\ge T\ge1$ the derivative $r'(t)=t/r(t)$ is
nondecreasing and at least $(1+c_3^2)^{-1/2}$. For a $C^1$ amplitude $b(t)$
tending to zero with integrable derivative,
\begin{align}
 \int_T^\infty e^{\ii r(t)}b(t)\dd t
 &= -\frac{e^{\ii r(T)}b(T)}{\ii r'(T)}
 -\int_T^\infty e^{\ii r(t)}
          \left(\frac{b(t)}{\ii r'(t)}\right)'\dd t,\notag\\
 \left|\int_T^\infty e^{\ii r(t)}b(t)\dd t\right|
 &\le C\left(\sup_{t\ge T}|b(t)|+\int_T^\infty|b'(t)|\dd t\right).
 \label{eq:parts}
\end{align}
Here $1/r'$ has total variation at most $1/r'(T)$. The same
estimate applies to any nondecreasing phase derivative bounded
below by a positive constant. For $b=\beta(r(t))$ the right side
is $O(T^{-1/2})$. The amplitudes for the two Cartesian derivatives
of $F(|(\alpha,t)|)$ are $(\ii\beta+\beta')(r(t))$ times
$\alpha/r(t)$ and $t/r(t)$, respectively. Both multipliers are
bounded with derivatives $O(1/t)$, giving the same $O(T^{-1/2})$
estimate. The substitution $t\mapsto-t$ treats the negative ray
and reverses the sign of the tangential derivative.
\end{proof}

\begin{lemma}\label{lem:front-pressure}
Define $g^0=-2\ii e^{\ii R}$ on $\Gamma_f$ and $g^0=0$ on $\Gamma_b$.
Then for large $R$,
\begin{equation}\label{eq:pressure}
 \|g_R(p)-g^0\|_{L^2(\Gamma_R)}\le C\log R .
\end{equation}
For any $W$ as in \eqref{eq:central-radiation},
\begin{equation}\label{eq:pressure-return}
 \|g_R(W)\|_{L^2(\Gamma_R)}\le C\|W\|_* .
\end{equation}
\end{lemma}

\begin{proof}
We choose the source density so that the potential of the full
line cancels $p$ on its right. Truncating the line to a segment
inside $M_R$ gives an outgoing potential in $\Omega_{M_R}$. Set
\[
 \tau=(2\|A\|_\infty+1)R^{-1/2},\qquad b_R=R+\tau,\qquad T_R=R-2 .
\]
The segment $\{(b_R,t): |t|\le T_R\}$ lies at least $R^{-1/2}$
to the right of $\Gamma_f$ and stays a fixed distance from the
other sides. Consider
\[
 U^0(\mathbf y)=p(\mathbf y)+2\ii e^{\ii b_R}\int_{-T_R}^{T_R}
            F\left(\sqrt{(y_1-b_R)^2+(y_2-t)^2}\right)\dd t .
\]
Then $U^0-p$ is outgoing and solves the homogeneous equation in
$\Omega_{M_R}$. Extending the integral to the full line gives by
\eqref{eq:plane-layer}
\[
 U^\ell(\mathbf y)\coloneqq e^{\ii y_1}-e^{\ii b_R+\ii |y_1-b_R|}
 =\begin{cases}
 e^{\ii y_1}-e^{2\ii b_R-\ii y_1},&y_1<b_R,\\
 0,&y_1\ge b_R .
 \end{cases}
\]

To estimate the two tails omitted from $U^0$, first take
$\mathbf y\in\Gamma_R$ with $|y_2|\le R-4$. On $\Gamma_f$ we have
$|y_1-b_R|\le C R^{-1/2}$. On $\Gamma_b$ we have $y_1>b_R$
and $|y_1-b_R|\le C(R-|y_2|)$ from the two sloping
sides and the bounded rounding at the right vertex. In both cases
$T_R-|y_2|\ge (R-|y_2|)/2$. In the upper omitted integral change
variable to $s=t-y_2\ge T_R-y_2$, and in the lower one to
$s=y_2-t\ge T_R+y_2$. Both lower limits are at least two,
and $|y_1-b_R|$ is bounded by a fixed multiple of either lower
limit. The tail estimates in \cref{lem:line-potential} yield
\[
 |U^0-U^\ell|+|\nabla(U^0-U^\ell)|\le C(R-|y_2|)^{-1/2}.
\]
The differentiated tails converge locally uniformly by the same
estimate. On the front write $\delta=y_1-b_R$.
Then $U^\ell=2\ii e^{\ii b_R}\sin\delta$ and
$\partial_1 U^\ell=2\ii e^{\ii b_R}\cos\delta$. The outward
normal is $(-1,h'_R)/\sqrt{1+(h'_R)^2}$. Thus
\[
 |U^\ell|+|\nabla_{\Gamma_R}U^\ell|
       +|\partial_{\nu_R}U^\ell-g^0|
 \le C(|\delta|+|h_R'|+\tau)\le C R^{-1/2}.
\]
On the rear all three terms vanish. The straight and graph
portions have $\dd S_{\mathbf y}\le C|\dd y_2|$ in their graph parameters,
and the rounded tip has bounded length. Combining the tail estimate with
the bounds for $U^\ell$, we find that on $|y_2|\le R-4$ the sum of the
squared $L^2$ norms of $U^0$, $\nabla_{\Gamma_R}U^0$ and
$\partial_{\nu_R}U^0-g^0$ is at most
\[
 C\left(1+\int_0^{R-4}\frac{\dd t}{R-t}\right)\le C'\log R .
\]

For $|y_2|>R-4$, the omitted tails may start near the kernel singularity,
so we estimate the finite segment integral in $U^0$ directly. This part of $\Gamma_R$ has bounded length and
$|y_1-b_R|\le C$. Its distance from the source segment is at least
$c_0R^{-1/2}$ for some $c_0>0$. Indeed, for $|y_2|\le T_R+1$ the
front is flat here and the rear stays a fixed distance from the
segment. For $|y_2|>T_R+1$ the vertical separation alone exceeds one.
For bounded $|t-y_2|$ the integral of
the absolute kernel is bounded by \eqref{eq:small-kernel}. For the
gradient, split at $|t-y_2|=c_0 R^{-1/2}$. On the inner interval
the integrand is $O(\sqrt R)$ and its length is $O(R^{-1/2})$.
On the rest of the bounded interval the integrand is bounded by
$C(1+|t-y_2|^{-1})$. Integration gives $O(1+\log R)$. On each of the at
most two subintervals where $|t-y_2|\ge1$, we write each integral of
the kernel or its first derivatives as a difference of two tails
and apply \cref{lem:line-potential}.
The end portions have bounded length, and on them $U^0$ and its gradient
are $O(1+\log R)$. Together with the $O(\sqrt{\log R})$ estimate away from
the ends, this gives
\[
 \|U^0\|_{H^1(\Gamma_R)}
 +\|\partial_{\nu_R}U^0-g^0\|_{L^2(\Gamma_R)}
 \le C\log R .
\]
In the rest of Section~\ref{sec:plane}, $\|\cdot\|_2$ denotes the
$L^2(\Gamma_R)$ norm. Since $p+S_R(p)-U^0$ is outgoing with trace $-U^0$,
\eqref{eq:uniform-dtn} gives
\[
 \|g_R(p)-g^0\|_2
 \le C\|U^0\|_{H^1(\Gamma_R)}+
       \|\partial_{\nu_R}U^0-g^0\|_2
 \le C'\log R.
\]

For incidence $W$, every $\mathbf y\in\Gamma_R$ satisfies $|\mathbf y|\ge R-1$.
Combining \eqref{eq:outgoing-amplitude} and \eqref{eq:uniform-star} gives
\[
 \|W\|_{H^1(\Gamma_R)}+\|\partial_{\nu_R}W\|_{L^2(\Gamma_R)}
 \le C|\Gamma_R|^{1/2}R^{-1/2}\|W\|_*\le C'\|W\|_* .
\]
Apply \eqref{eq:uniform-dtn} to $S_R(W)$ with trace $-W$ and
add $\partial_{\nu_R}W$ to obtain \eqref{eq:pressure-return}.
\end{proof}

\subsection{The reflected field and the return operator}
\label{sec:end-integrals}\label{sec:control}

The error bound for $g_R(p)$ in \eqref{eq:pressure} grows with
$R$, while the $L^2$ norm of the free-space kernel on the
illuminated face is of order one. To gain a factor $R^{-1/2}$,
we subtract an image source so that the kernel vanishes on
$y_1=R$ and is small on the displaced face. Green's formula then gives a
contribution from the displaced face and an integral along each of the two
rays beyond it.

For a point $\mathbf x$ near the central domains let
$\mathbf x^*=(2R-x_1,x_2)$ be its image in the line $y_1=R$ and put
$Y(s)=(R,s)$. Introduce
\[
 G_R(\mathbf x,\mathbf y)=\Phi(\mathbf y-\mathbf x)-\Phi(\mathbf y-\mathbf x^*),\qquad
 P_R(\mathbf x,s)=\partial_{y_1}G_R(\mathbf x,Y(s)).
\]
We have $G_R(\mathbf x,Y(s))=0$. For complex $\mathbf x$ we use $G_R$ only
in the strip $|y_1-R|\le1$. Both squared distances there admit
square roots with positive real part for large $R$, as in the
discussion after \eqref{eq:outgoing-amplitude}.
Write $\rho_R(s)=\sqrt{R^2+s^2}$. For $\mathbf x\in\overline{\mathcal P_B}$
and large $R$,
\[
 d_{\mathbf x}(s)\coloneqq \sqrt{(R-x_1)^2+(s-x_2)^2}
        =\rho_R(s)-\frac{R x_1+s x_2}{\rho_R(s)}+O_B(\rho_R(s)^{-1}).
\]
At $\mathbf y=Y(s)$ the two squared distances both equal $d_{\mathbf
x}(s)^2$. Their $y_1$ derivatives are $2(R-x_1)$ and $-2(R-x_1)$,
respectively, so
\begin{equation}\label{eq:poisson}
 P_R(\mathbf x,s)=2\frac{R-x_1}{d_{\mathbf x}(s)}F'(d_{\mathbf x}(s))
         \eqqcolon e^{\ii\rho_R(s)}p_R(\mathbf x,s).
\end{equation}
By \eqref{eq:large-kernel}, uniformly for real $s$,
\begin{equation}\label{eq:poisson-amplitude}
 |p_R(\mathbf x,s)|\le C R\rho_R(s)^{-3/2},\qquad
 |\partial_s p_R(\mathbf x,s)|\le C R\rho_R(s)^{-5/2}.
\end{equation}
Indeed $d_{\mathbf x}'=(s-x_2)/d_{\mathbf x}$, so $d_{\mathbf x}'-\rho_R'=O_B(\rho_R^{-1})$.
In \eqref{eq:poisson}, $p_R$ is the product of $2(R-x_1)/d_{\mathbf x}$,
$e^{\ii(d_{\mathbf x}-\rho_R)}$ and $(\ii \beta+\beta')(d_{\mathbf x})$.
Their derivatives with respect to $s$ are bounded respectively by
$CR\rho_R^{-2}$, $C\rho_R^{-1}$ and $C\rho_R^{-3/2}$. The product rule
gives \eqref{eq:poisson-amplitude}.

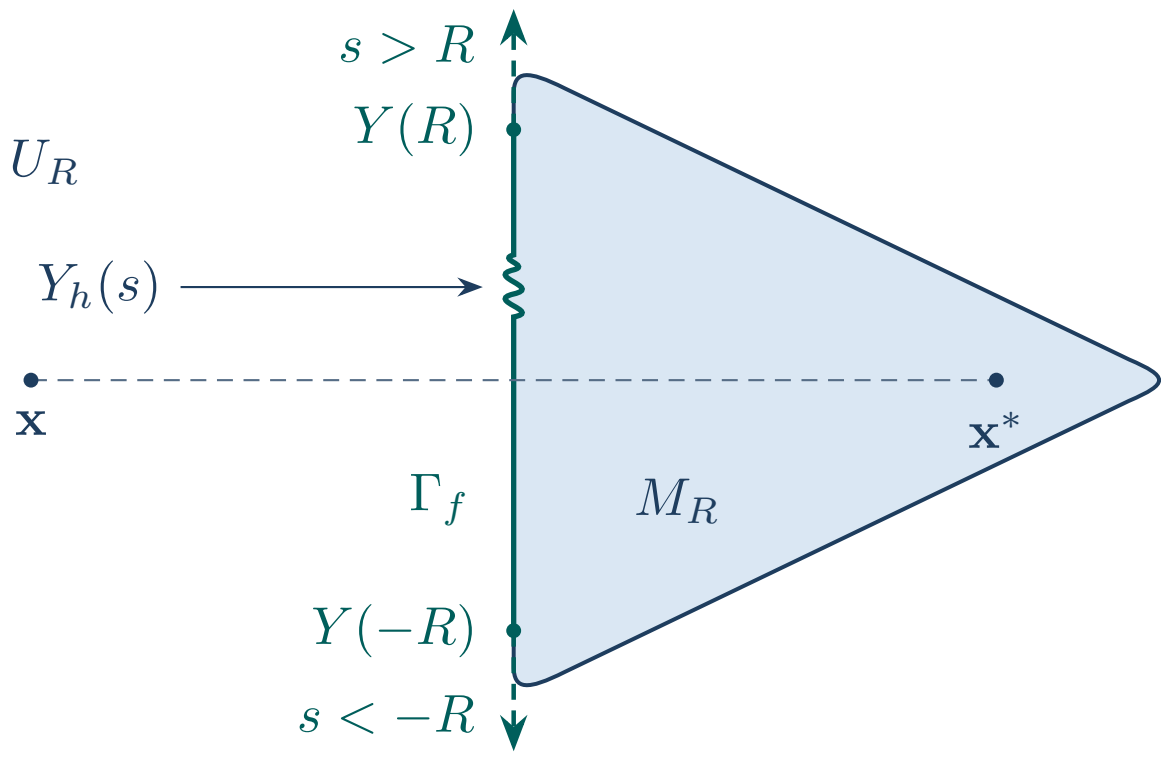
\begin{figure}[!htb]
\centering
\begin{tikzpicture}[x=1.02cm,y=.76cm,>=Stealth,font=\small]
\definecolor{edge}{RGB}{30,61,94}
\definecolor{wave}{RGB}{0,94,91}
\definecolor{soft}{RGB}{218,231,243}
\def\face{(0,-2.18)--(0,.55)
  ..controls(.19,.60)and(-.19,.69)..(0,.75)
  ..controls(.19,.81)and(-.19,.90)..(0,.96)
  ..controls(.11,1.00)and(-.11,1.05)..(0,1.09)--(0,2.18)}
\path[fill=soft] \face--(0,2.49)
  ..controls(0,2.7)and(.09,2.7)..(.33,2.54)
  --(3.99,.18)..controls(4.25,.03)and(4.25,-.03)..(3.99,-.18)
  --(.33,-2.54)..controls(.09,-2.7)and(0,-2.7)..(0,-2.49)--cycle;
\draw[edge,line width=.75pt] (0,2.18)--(0,2.49)
  ..controls(0,2.7)and(.09,2.7)..(.33,2.54)
  --(3.99,.18)..controls(4.25,.03)and(4.25,-.03)..(3.99,-.18)
  --(.33,-2.54)..controls(.09,-2.7)and(0,-2.7)..(0,-2.49)--(0,-2.18);
\draw[wave,line width=1pt] \face;
\draw[wave,densely dashed,line width=.85pt,->] (0,2.18)--(0,3.23);
\draw[wave,densely dashed,line width=.85pt,->] (0,-2.18)--(0,-3.23);
\draw[edge!75,densely dashed] (-3.13,0)--(3.13,0);
\foreach \x/\lbl in {-3.13/{\mathbf x},3.13/{\mathbf x^*}} {
 \fill[edge] (\x,0) circle (1.4pt) node[below=2pt] {$\lbl$};}
\foreach \h/\lbl in {2.18/{R},-2.18/{-R}} {
 \fill[wave] (0,\h) circle (1.4pt) node[left=3pt] {$Y(\lbl)$};}
\node[edge] at (1.06,-1.05) {$M_R$};
\node[edge] at (-3.04,1.90) {$U_R$};
\node[wave] at (-.48,-1.04) {$\Gamma_f$};
\node[wave,anchor=east] at (-.12,2.92) {$s>R$};
\node[wave,anchor=east] at (-.12,-2.92) {$s<-R$};
\draw[edge,->] (-2.16,.81)--(-.2,.81);
\node[edge,anchor=east] at (-2.15,.81) {$Y_h(s)$};
\end{tikzpicture}
\caption{The curve $\Gamma_f$, the two dashed rays and the
image point $\mathbf x^*$ outside $U_R$.}
\label{fig:image}
\end{figure}

For $V=p$ or $V=W$ as in \eqref{eq:central-radiation}, define
\[
 E_R(V)(\mathbf x)=\int_{|s|>R}P_R(\mathbf x,s)(V+S_R(V))(Y(s))\dd s .
\]
The integral extends over the two dashed rays in \cref{fig:image}.
Each ray starts on a short undeformed part of $\Gamma_b$,
where the total field has zero trace. Including these segments
lets us use the reflection formula on the whole line. We claim that
\begin{equation}\label{eq:reflection}
 S_R(V)(\mathbf x)=-V(\mathbf x^*)-\int_{\Gamma_f}G_R(\mathbf x,\mathbf y)g_R(V)(\mathbf y)\dd S_{\mathbf y}
                   -E_R(V)(\mathbf x).
\end{equation}
First let $\mathbf x\in B_{b_0}$ be real. The region
$U_R=\{\mathbf y\in\R^2:y_1<R+h_R(y_2)\}$ lies in $\Omega_{M_R}$, with
$\mathbf x\in U_R$ and $\mathbf x^*\notin\overline{U_R}$.

The incident field $W$ need not extend to the central ball.
We apply Green's formula to $S_R(V)$, which solves the homogeneous
equation throughout $U_R$ for both choices of $V$. Since
$(\Delta_{\mathbf y}+1)G_R(\mathbf x,\mathbf y)=-\delta_{\mathbf x}$ in $U_R$, we obtain
\[
 S_R(V)(\mathbf x)=\int_{\partial U_R}
 \big(G_R\partial_n S_R(V)-S_R(V)\partial_n G_R\big)\dd S_{\mathbf y} ,
\]
where $n$ points out of $U_R$.
For fixed $R$, truncate $U_R$ by a semicircle of large radius $r$ centered
at $(R,0)$. Both $G_R$ and $S_R(V)$ are $O(r^{-1/2})$ on this semicircle,
and their radial derivatives equal $\ii$ times the respective fields up to
$O(r^{-3/2})$. The leading terms cancel, so the integral over the
semicircle is $O(r^{-1})$. On the rays $|s|>R$ the first
term vanishes and $\partial_nG_R=P_R$. On $\Gamma_f$ we have
$n=-\nu_R$ and thus
\[
 S_R(V)=-V,\qquad
 \partial_n S_R(V)=-g_R(V)-\partial_n V.
\]
The graph contributes
\[
 -\int_{\Gamma_f}G_R g_R(V)\dd S_{\mathbf y}+
 \int_{\Gamma_f}(V\partial_n G_R-G_R\partial_n V)\dd S_{\mathbf y} .
\]
In the second integral both functions solve the homogeneous equation
throughout $|y_1-R|\le1$, $|y_2|\le R$. Apply the divergence theorem
to $V\nabla G_R-G_R\nabla V$ between $y_1=R-1$ and the graph, then
between $y_1=R-1$ and the vertical segment. The two left edges and
the two pairs of short horizontal edges agree and cancel on
subtraction. Thus the second integral equals
$\int_{-R}^R V(Y(s))P_R(\mathbf x,s)\dd s$.

On the full line, for $V=p$, differentiation of \eqref{eq:plane-layer}
at $\alpha=R-x_1>0$ gives
\[
 \int_{\R}p(Y(s))P_R(\mathbf x,s)\dd s
 =2 e^{\ii R}\left.\frac{\dd}{\dd\alpha}
       \left(\tfrac{\ii}{2}e^{\ii\alpha}\right)\right|_{\alpha=R-x_1}
 =-e^{\ii(2R-x_1)}=-p(\mathbf x^*).
\]
The derivative kernel is absolutely integrable at infinity by
\eqref{eq:poisson-amplitude}. For $V=W$ apply Green's identity
instead in $\{y_1>R\}$. There $(\Delta_{\mathbf y}+1)G_R=\delta_{\mathbf x^*}$,
the normal is $-\mathbf e_1$ on the line, and both $W$ and $G_R$ are
outgoing. Hence
\[
 W(\mathbf x^*)=\int_{\R}(-P_R(\mathbf x,s)) W(Y(s))\dd s .
\]
Thus for both incident fields the integral of $P_R V$ over the full line
is $-V(\mathbf x^*)$. Restricting it to $[-R,R]$ removes the two tails of
$P_R V$. Green's formula also subtracts the tails of $P_R S_R(V)$,
giving $-E_R(V)$ in \eqref{eq:reflection}.

For large $R$ all terms extend holomorphically in $\mathbf x$ to a
neighborhood of $\overline{\mathcal P_B}$. For $S_R(V)$ this
follows from \eqref{eq:layer} and separation from $\Gamma_R$.
On $\Gamma_f$ the complex distances in both kernels have real
parts at least $R-O_B(1)$. For $W(\mathbf x^*)$ use
\eqref{eq:central-radiation}, and for the tails use
\eqref{eq:poisson-amplitude} and boundedness of the real traces
for fixed $R$. The identity theorem in one coordinate at a time
extends \eqref{eq:reflection} to the polydisk.

In the contribution of $S_R(V)$ to $E_R(V)$, the representation
\eqref{eq:layer} pairs $P_R$ with $\Phi$. Far along either ray their
phases increase together, so we can integrate by parts. Near an end of the
face $\Phi$ may have a logarithmic singularity, but $P_R$ is already
$O(R^{-1/2})$.

\begin{lemma}\label{lem:end-estimate}
There is a constant $C$ such that for all sufficiently large
$R$ and every $W$ as in \eqref{eq:central-radiation},
\begin{align}
 \sup_{\overline{\mathcal P_B}}|E_R(p)|
 &\le C R^{-1/2}(\log R)^{3/2},\label{eq:end-p}\\
 \sup_{\overline{\mathcal P_B}}|E_R(W)|
 &\le C R^{-1/2}(1+\log R)^{1/2}\|W\|_* .
 \label{eq:end-w}
\end{align}
\end{lemma}

\begin{proof}
For the direct contribution of $V$ to $E_R(V)$, write
$s=\sigma r$ on the two rays, where $\sigma=\pm1$ and $r\ge R$.
Here $\rho_R'(r)$ increases from $1/\sqrt2$ to one.
For $p(Y(\sigma r))=e^{\ii R}$, \eqref{eq:parts} and
\eqref{eq:poisson-amplitude} give
\[
 \left|\int_R^\infty P_R(\mathbf x,\sigma r)p(Y(\sigma r))\dd r\right|
 \le C\left(R^{-1/2}+\int_R^\infty R r^{-5/2}\dd r\right)
 \le C'R^{-1/2}.
\]
For the outgoing field, write $W(Y(\sigma
r))=e^{\ii\rho_R(r)}b_\sigma(r)$. Then \eqref{eq:outgoing-amplitude} gives
$|b_\sigma(r)|\le Cr^{-1/2}\|W\|_*$ and $|b_\sigma'(r)|\le
Cr^{-3/2}\|W\|_*$. The phase is now $2\rho_R$.
The product amplitude and its derivative are bounded by
$CRr^{-2}\|W\|_*$ and $CRr^{-3}\|W\|_*$, respectively, so
\[
 \left|\int_R^\infty P_R(\mathbf x,\sigma r)W(Y(\sigma r))\dd r\right|
 \le C\left(R^{-1}+\int_R^\infty Rr^{-3}\dd r\right)\|W\|_*
 \le C'R^{-1}\|W\|_*.
\]

For $S_R(V)$ we insert \eqref{eq:layer} and integrate along
the ray first. For $\mathbf y\in\Gamma_R$ set
\[
 T_\sigma(\mathbf x,\mathbf y)=\int_R^\infty P_R(\mathbf x,\sigma r)
                         \Phi(Y(\sigma r)-\mathbf y)\dd r,\qquad
 d_\sigma(\mathbf y)=|\mathbf y-(R,\sigma R)|.
\]
We first prove the pointwise bound
\begin{equation}\label{eq:tail-point}
 |T_\sigma(\mathbf x,\mathbf y)|\le
 C R^{-1/2}(1+d_\sigma(\mathbf y))^{-1/2}.
\end{equation}
Write $D(r)=\sqrt{(R-y_1)^2+(r-\sigma y_2)^2}$. On $[R,R+12]$
we have $|D(r)-d_\sigma(\mathbf y)|\le12$. For $d_\sigma(\mathbf y)\ge24$
the integral of $|F(D(r))|$ over this interval is at most
$C d_\sigma(\mathbf y)^{-1/2}$. For $d_\sigma(\mathbf y)<24$ use
$D(r)\ge|r-\sigma y_2|$. Where $D(r)<1$, the bound
$1+|\log|r-\sigma y_2||$ is integrable uniformly under translation
on this set. Elsewhere $F$ is bounded. This proves
\eqref{eq:tail-point} for the short integral by
\eqref{eq:poisson-amplitude}.

For $r\ge R+12$ we have $|y_2|\le R+10$ and hence
$D(r)\ge2$. The phase $\rho_R(r)+D(r)$ has increasing derivative
\[
 \frac{r}{\rho_R(r)}+\frac{r-\sigma y_2}{D(r)}\ge 1/\sqrt2,
 \qquad
 D''(r)=\frac{(R-y_1)^2}{D(r)^3}\ge0.
\]
Moreover $D(R+12)\ge c_2(1+d_\sigma(\mathbf y))$ for an absolute
$c_2>0$, by the preceding distance comparison and $D(R+12)\ge2$.
Since $D$ is increasing,
\[
 \sup_{r\ge R+12}|\beta(D(r))|
 +\int_{R+12}^\infty |\beta'(D(r))|D'(r)\dd r
 \le C D(R+12)^{-1/2}.
\]
The analogous bound for $p_R(\mathbf x,\sigma r)$ is $CR^{-1/2}$.
The product rule and \eqref{eq:parts} prove \eqref{eq:tail-point}
for the remaining integral.

On $\Gamma_f$ we have $d_\sigma(Y_h(t))\ge |t-\sigma R|$.
On each straight sloping side, measure arclength along its
line from the orthogonal projection of $(R,\sigma R)$. Then
$d_\sigma$ is at least the absolute value of this coordinate.
Each side has length $O(R)$, while the rounded portions and
the two remaining pieces of the flat face have bounded length.
Thus
\begin{align}
 \int_{\Gamma_R}\frac{\dd S_{\mathbf y}}{1+d_\sigma(\mathbf y)}
 &\le C\left(1+\int_0^{CR}\frac{\dd t}{1+t}\right)
 \le C'(1+\log R),\notag\\
 \|T_\sigma(\mathbf x,\cdot)\|_{L^2(\Gamma_R)}
 &\le C R^{-1/2}(1+\log R)^{1/2}.\label{eq:tail-l2}
\end{align}
Equation \eqref{eq:layer} gives
\begin{equation}\label{eq:tail-layer}
 \int_R^\infty P_R(\mathbf x,\sigma r)S_R(V)(Y(\sigma r))\dd r
   =-\int_{\Gamma_R} T_\sigma(\mathbf x,\mathbf y)g_R(V)(\mathbf y)\dd S_{\mathbf y} .
\end{equation}
By continuity of the single layer, \eqref{eq:layer} also holds on the
short part of the ray that lies on $\Gamma_b$. For fixed $R$, the
logarithmic estimate bounds the integral of $|P_R(\mathbf x,\sigma
r)\Phi(Y(\sigma r)-\mathbf y)|$ over $R\le r\le4R+40$ uniformly in
$\mathbf y$. For $r>4R+40$ the absolute value of this product is at most
$C R r^{-2}$. Since $g_R(V)\in L^1(\Gamma_R)$, Fubini's theorem justifies
interchanging the integrals in \eqref{eq:tail-layer}. Taking $V=W$ and combining
\eqref{eq:pressure-return} with \eqref{eq:tail-l2} bounds the
scattered term. Together with the direct term this proves
\eqref{eq:end-w}.

For $V=p$, the factor $\|g^0\|_2=O(\sqrt R)$ would cancel
the gain $R^{-1/2}$ in \eqref{eq:tail-l2}. We therefore treat
the constant density separately. Replacing $g_R(p)$ by $g^0$
in \eqref{eq:tail-layer} costs at most
\[
 \|T_\sigma(\mathbf x,\cdot)\|_2\|g_R(p)-g^0\|_2
 \le C R^{-1/2}(\log R)^{3/2}.
\]
We next replace $Y_h(t)$ by $Y(t)$ and its arclength factor by
one in the integral of the constant density. For $t\in\supp h_R$
we use the same integral to define $T_\sigma(\mathbf x,\mathbf y)$ in a neighborhood
of the segment joining $Y(t)$ to $Y_h(t)$. Throughout the segment
$r-\sigma t\ge R/2$ for $r\ge R$. Thus $D(r)\ge R/2$ and the
preceding integration by parts applies from $r=R$ onwards, giving
\[
 |\partial_{y_1}T_\sigma(\mathbf x,\mathbf y)|\le C R^{-1}.
\]
Indeed the new amplitude in place of $\beta(D)$ is
$(\ii \beta+\beta')(D)(y_1-R)/D$. The ratio $(y_1-R)/D$ has modulus at
most one, and its $r$-derivative has modulus at most $D'/D$. Thus the
supremum norm of the new amplitude plus the $L^1$ norm of its
$r$-derivative on $[R,\infty)$ is at most $C D(R)^{-1/2}\le CR^{-1/2}$.
For $p_R(\mathbf x,\sigma r)$, \eqref{eq:poisson-amplitude} bounds the
same sum by $CR^{-1/2}$. Differentiation under
the integral is justified by separation and the $O(Rr^{-2})$
bound at infinity. Without differentiation the same argument gives
$|T_\sigma|\le C R^{-1}$ along each segment from $Y(t)$ to $Y_h(t)$ for
$t\in\supp h_R$. The error from replacing the graph and its arclength
factor is therefore at most
\[
 C\int_{RJ}R^{-1}\big(|h_R(t)|+|h_R'(t)|^2\big)\dd t
 \le C'R^{-1/2}.
\]

On the flat segment the change of variable $\xi=r-\sigma t$ gives
the same inner integral for both signs,
\[
 \int_{-R}^R T_\sigma(\mathbf x,Y(t))\dd t
 =\int_R^\infty P_R(\mathbf x,\sigma r)
                     \int_{r-R}^{r+R}F(\xi)\dd \xi\dd r .
\]
Put $\widetilde F(w)=\int_w^\infty F(\xi)\dd \xi$ for $w\ge0$. This is bounded
by \eqref{eq:small-kernel} and \eqref{eq:parts}. For $w\ge1$,
integration by parts gives
\[
 \widetilde F(w)=\ii e^{\ii w} \beta(w)+\ii\int_w^\infty e^{\ii \xi} \beta'(\xi)\dd \xi .
\]
The last integral is $O(w^{-3/2})$ by \eqref{eq:parts} and the
bound on $\beta''$. Thus $\widetilde\beta(w)=e^{-\ii w}\widetilde F(w)$ equals
$\ii\beta(w)+O(w^{-3/2})$. Using $\widetilde F'(w)=-F(w)$ and the
preceding expansion, we obtain
\[
 |\widetilde\beta(w)|\le C w^{-1/2},\qquad
 |\widetilde\beta'(w)|=|-\ii \widetilde\beta(w)-\beta(w)|\le C w^{-3/2}.
\]
The inner integral equals $\widetilde F(r-R)-\widetilde F(r+R)$. On $[R,R+1]$ it
is bounded and hence contributes $O(R^{-1/2})$. On $r\ge R+1$ the two phases are
$\rho_R(r)+r\mp R$ and have derivative at least one. For either
choice, $\sup|\widetilde\beta(r\mp R)|+\int_{R+1}^\infty|\widetilde\beta'(r\mp R)|\dd r$
is bounded. The product with $p_R$ has the corresponding bound
$CR^{-1/2}$. Equation \eqref{eq:parts} bounds the flat integral by
$CR^{-1/2}$. Since $|g^0|=2$ on the front, summing the replacement
errors, this bound and the direct term over both rays proves
\eqref{eq:end-p}.
\end{proof}

We can now evaluate the contribution of the displaced face in
\eqref{eq:reflection}. For $V=p$ the reflection from the line
carries the phase $e^{2\ii R}$, which is one for $R\in\pi\N$.
Recall that $\mathcal Y_B$ consists of holomorphic solutions of the
Helmholtz equation on $\mathcal P_B$ that extend continuously to
$\overline{\mathcal P_B}$, with the supremum norm.

\begin{proposition}\label{prop:mirror}
For $A\in C_c^\infty(J;\C)$ define
\begin{equation}\label{eq:synthesis}
 I_A(\mathbf x)=e^{\ii x_1}-e^{-\ii x_1}
       -4c\int_J A(t)\ell(t)^{-3/2}e^{-\ii \omega(t)\cdot \mathbf x}\dd t .
\end{equation}
For all sufficiently large $R\in\pi\N$, the restriction of
$I_R=p+S_R(p)$ to a neighborhood of $\overline B_{b_0}$ extends
to $\mathcal Y_B$, with
\begin{equation}\label{eq:illumination}
 \|I_R-I_A\|_{\mathcal Y_B}\le C R^{-1/2}(\log R)^{3/2}.
\end{equation}
\end{proposition}

\begin{proof}
On the line $y_1=R$ we have $G_R(\mathbf x,\mathbf y)=0$. For $s/R\in J$ and
$|y_1-R|\le1$ the first two $y_1$ derivatives of either fundamental
solution are bounded by $CR^{-1/2}$ on the polydisk of $\mathbf x$.
Taylor's formula and \eqref{eq:poisson} give
\begin{equation}\label{eq:graph-taylor}
 \begin{aligned}
 G_R(\mathbf x,Y_h(s))&=h_R(s)P_R(\mathbf x,s)+O(R^{-1/2}|h_R(s)|^2),\\
 \|G_R(\mathbf x,\cdot)\|_{L^2(\Gamma_f)}&\le CR^{-1/2}.
 \end{aligned}
\end{equation}
Indeed, $G_R$ is $O(R^{-1})$ on a graph of length $O(R)$ and
vanishes off the support of the displacement. Thus the error
from replacing $g_R(p)$ by $g^0$ is $O(R^{-1/2}\log R)$ by
\eqref{eq:pressure}. With the constant density the Taylor error
integrates to $O(R\cdot R^{-1/2}R^{-1})=O(R^{-1/2})$.
Replacing the arclength factor $\sqrt{1+(h_R')^2}$ by one
introduces an error of at most $C R\cdot R^{-1}R^{-1}=C R^{-1}$. Consequently
\begin{equation}\label{eq:front-main}
 -\int_{\Gamma_f}G_R(\mathbf x,\mathbf y)g_R(p)(\mathbf y)\dd S_{\mathbf y}
 =2\ii e^{\ii R}\int_{RJ} h_R(s)P_R(\mathbf x,s)\dd s
     +O(R^{-1/2}\log R).
\end{equation}
For $s=Rt$ we have
\[
 d_{\mathbf x}(Rt)=R\ell(t)-\omega(t)\cdot \mathbf x+O_B(R^{-1}),\qquad
 \frac{R-x_1}{d_{\mathbf x}(Rt)}=\ell(t)^{-1}+O_B(R^{-1}).
\]
Since $F'(r)=e^{\ii r}(\ii c r^{-1/2}+O(|r|^{-3/2}))$,
substitution in \eqref{eq:poisson} yields
\[
 P_R(\mathbf x,Rt)=2\ii c R^{-1/2}\ell(t)^{-3/2}
            e^{\ii R\ell(t)-\ii \omega(t)\cdot \mathbf x}+O_B(R^{-3/2}).
\]
The remainder in this expansion of $P_R$ contributes $O(R^{-1})$ to the
integral over $RJ$ in \eqref{eq:front-main}. With $\phi(t)=1+\ell(t)$, we
expand the real part in \eqref{eq:displacement} as
\[
 h_R(Rt)=R^{-1/2}\left(A(t)e^{-\ii R\phi(t)}
                         +\overline{A(t)}e^{\ii R\phi(t)}\right).
\]
Substituting the expansions of $h_R(Rt)$ and $P_R(\mathbf x,Rt)$
in the leading term of \eqref{eq:front-main} with $\dd s=R\dd t$ gives
\begin{align*}
 &2\ii e^{\ii R}\int_{RJ}h_R(s)P_R(\mathbf x,s)\dd s\\
 &\qquad=-4c\int_J \left(A(t)+\overline{A(t)}e^{2\ii R\phi(t)}\right)
                \ell(t)^{-3/2}e^{-\ii \omega(t)\cdot \mathbf x}\dd t
     +O(R^{-1}).
\end{align*}
The first term gives the superposition in \eqref{eq:synthesis}.
The conjugate term arises because $h_R$ is real. One integration
by parts bounds it by $O(R^{-1})$ uniformly for
$\mathbf x\in\overline{\mathcal P_B}$. Indeed, $\phi'(t)=t/\ell(t)$ is
bounded away from zero on $J$, and the amplitude has compact
support in $J$ and uniformly bounded $C^1$ norm.
For $R\in\pi\N$ we have $p(\mathbf x^*)=e^{2\ii R-\ii x_1}=e^{-\ii x_1}$.
Substitution in \eqref{eq:reflection} and the bound
\eqref{eq:end-p} give \eqref{eq:illumination}. The separated
kernel representation for $S_R(p)$ and the plane waves in
\eqref{eq:synthesis} give $I_R,I_A\in\mathcal Y_B$.
\end{proof}

For incidence $W$ the reflected field is small near the central
pair, uniformly for bounded Cauchy data in \eqref{eq:measurement-norm}.

\begin{lemma}\label{lem:return}
For all sufficiently large $R$ and every outgoing $W$ as in
\eqref{eq:central-radiation}, $S_R(W)$ near the origin extends
holomorphically to the central polydisk. The linear map taking $W$
to this extension $\mathcal R_R W\in\mathcal Y_B$ satisfies
\begin{equation}\label{eq:feedback}
 \|\mathcal R_R W\|_{\mathcal Y_B}\le
 C\sqrt{\frac{1+\log R}{R}}\,\|W\|_* .
\end{equation}
\end{lemma}

\begin{proof}
For $\mathbf x\in\overline{\mathcal P_B}$ the reflected point $\mathbf x^*$ is
within a fixed complex polydisk about $(2R,0)$. Hence
$|W(\mathbf x^*)|\le C R^{-1/2}\|W\|_*$ by \eqref{eq:central-radiation}
and its complex estimate. By \eqref{eq:pressure-return} and
\eqref{eq:graph-taylor},
\[
 \left|\int_{\Gamma_f}G_R(\mathbf x,\mathbf y)g_R(W)(\mathbf y)\dd S_{\mathbf y}\right|
 \le \|G_R(\mathbf x,\cdot)\|_{L^2(\Gamma_f)}
       \|g_R(W)\|_{L^2(\Gamma_f)}
 \le C R^{-1/2}\|W\|_* .
\]
By \eqref{eq:layer}, $S_R(W)$ extends to a function $\mathcal R_R
W\in\mathcal Y_B$. For $V=W$, the two estimates above and \eqref{eq:end-w}
bound all three terms on the right of \eqref{eq:reflection}. Taking the
supremum over $\overline{\mathcal P_B}$ gives \eqref{eq:feedback}. Linearity follows from exterior uniqueness.
\end{proof}

The integral in \eqref{eq:synthesis} is a Herglotz wave with
directions restricted to an open arc. Colton and Kress \cite{ckh}
proved density of Herglotz waves in the $H^1$ norm for Helmholtz
solutions on bounded domains in $\R^3$ with connected $C^2$
boundary. Our planar approximation is in the uniform norm on a
complex polydisk. For the target $I_*(\mathbf x)=J_1(r)e^{\ii\theta}$,
this approximation follows from analytic dependence on the direction.

\begin{lemma}\label{lem:arc-control}
For each $\varepsilon>0$ there is an
$A\in C_c^\infty(J;\C)$ with $\|I_A-I_*\|_{\mathcal Y_B}<\varepsilon$.
\end{lemma}

\begin{proof}
Since $-4c\ell(t)^{-3/2}$ never vanishes, the last term in
\eqref{eq:synthesis} can have any density in $C_c^\infty(J;\C)$.
Let $\mathcal L$ be the closure of these terms in $\mathcal Y_B$.
For $t_0\in J$, choose smooth nonnegative densities of integral
one with supports shrinking to $t_0$. By uniform continuity,
the corresponding integrals converge in $\mathcal Y_B$ to
$e^{-\ii\omega(t_0)\cdot\mathbf x}$. The directions $-\omega(t_0)$
fill an open arc.

The map $\varphi\mapsto P_\varphi$, where
$P_\varphi(\mathbf x)=e^{\ii(x_1\cos\varphi+x_2\sin\varphi)}$,
is entire in $\mathcal Y_B$ since the exponential series converges
uniformly on $\overline{\mathcal P_B}$ for $\varphi$ in compact sets.
Its image in $\mathcal Y_B/\mathcal L$ vanishes on an interval
and hence vanishes identically. Thus $\mathcal L$ contains every
$P_\varphi$ and, by Riemann sums in \eqref{eq:central-target}, also $I_*$.
Since $I_*-P_0+P_\pi\in\mathcal L$, the claim follows.
\end{proof}

\subsection{Exact matching at finite separation}
\label{sec:finite-distance}

The flat portions of $\partial M_R$ preclude real analyticity.
We now fix $R$ and truncate the Fourier series of the radial
function about $\mathbf z_R$. For the matching argument we need
convergence of the reflected plane wave and, for the radiation
from the central pairs, convergence in operator norm. The latter
will preserve the contraction in the incident fields.

\begin{lemma}\label{lem:planar-approximation}
Let $B>b_0>0$. Fix $A$ as in Section~\ref{sec:planar-normal}
and take $R$ sufficiently large that \eqref{eq:uniform-star}
holds for $M_R$, $\|h_R\|_\infty<1$ and $R-2>4(B+b_0+1)$. There are
strictly star-shaped domains $M_j$ with real analytic boundaries
such that $\partial M_j\to\partial M_R$ in $C^2$,
$\overline M_j\subset\{y_1>R-2\}$ and the following estimate holds
for some $\epsilon_j\to0$. Take $V=p$ or $V=W$ with $W$ as in
\eqref{eq:central-radiation}, and define
\[
 \Lambda(V)=
 \begin{cases}
  1, & V=p,\\
  \|W\|_*, & V=W.
 \end{cases}
\]
Then
\begin{equation}\label{eq:reflector-change}
 \|S_{M_j}(V)-S_{M_R}(V)\|_{\mathcal Y_B}
       \le\epsilon_j \Lambda(V).
\end{equation}
The norm is taken on the holomorphic extensions to the central
polydisk.
\end{lemma}

\begin{proof}
By \eqref{eq:uniform-star}, every ray from $\mathbf z_R$
crosses $\partial M_R$ transversely from inside to outside.
Each ray therefore meets $\partial M_R$ exactly once, since $M_R$
is bounded and contains $\mathbf z_R$. Thus there is a smooth positive
periodic function $r$ such that the map
\[
 \mathbf y(\theta)=\mathbf z_R+r(\theta)(\cos\theta,\sin\theta)
\]
parametrizes $\partial M_R$. Let $r_j$ be the symmetric Fourier
partial sum of $r$ of degree $j$. Four integrations by parts bound
the nonzero coefficients by $C_R |n|^{-4}$, so $r_j\to r$ in
$C^2$. For large $j$, $r_j$ is positive and the corresponding
analytic embedding $\mathbf y_j(\theta)=\mathbf z_R+r_j(\theta)(\cos\theta,\sin\theta)$ encloses a strictly star-shaped domain
$M_j$. Since $\|h_R\|_\infty<1$ and $\mathbf y_j\to \mathbf y$ uniformly,
$\overline M_j\subset\{y_1>R-2\}$ for all sufficiently large $j$.

Using the coupling $\alpha_*>0$ from the proof of
\cref{lem:planar-trace}, let $A_j$ and $A_\infty$ be the combined
boundary operators
$\tfrac12\operatorname{Id}+\mathsf K-\ii\alpha_*\mathsf S$
pulled back to the parameter circle by $\mathbf y_j$ and $\mathbf y$, respectively.
The limiting curve is smooth, so $A_\infty$ is invertible
by \cite{ck}. To prove convergence
in operator norm on $C(\Sp^1)$, let
$\delta=\dist(\theta-\varphi,2\pi\Z)$. Chord
lengths are comparable to $\delta$ uniformly for large $j$, by
regularity at the diagonal and injectivity off it. With $\nu_{M_j}$ denoting the outward unit normal to
$\partial M_j$, Taylor expansion gives
\[
 |(\mathbf y_j(\theta)-\mathbf y_j(\varphi))\cdot\nu_{M_j}(\mathbf y_j(\varphi))|
 \le C_R\delta^2 .
\]
Together with \eqref{eq:small-kernel}, this bounds the integral
kernels by $C_R(1+|\log\delta|)$. The integrals over $\delta<h$ tend
uniformly to zero as $h\downarrow0$. On $\delta\ge h$ the kernels
converge uniformly for fixed $h$. This proves $A_j\to A_\infty$.
In particular the inverses are uniformly bounded and
\[
 A_j^{-1}-A_\infty^{-1}
   =A_j^{-1}(A_\infty-A_j)A_\infty^{-1}\longrightarrow0 .
\]

Let $L_j,L_\infty$ denote evaluation of the combined potentials on
$\overline{\mathcal P_B}$. The real parts of the squared complex
distances from this set to the sources are uniformly positive for
the chosen large $R$. Indeed, the first coordinate separation on
the real slice is at least $R-2-B$, and the imaginary coordinates
have squared norm at most $2B^2$. Together with $\mathbf y_j\to \mathbf y$ in $C^2$, this
separation gives uniform convergence of both potential kernels, including
their arclength factors. This proves
$L_j\to L_\infty$ in operator norm from $C(\Sp^1)$ to $\mathcal Y_B$.
In the real neighborhood of the curves, $|V|+|\nabla V|\le C_R \Lambda(V)$
by \eqref{eq:outgoing-amplitude} and the explicit formula for $p$.
Hence
\[
 \|V\circ \mathbf y_j-V\circ \mathbf y\|_\infty
 \le C_R \Lambda(V)\|\mathbf y_j-\mathbf y\|_\infty .
\]
These estimates and the identity $S_{M_j}(V)=-L_j A_j^{-1}(V\circ \mathbf y_j)$ give
\[
 \|S_{M_j}(V)-S_{M_R}(V)\|_{\mathcal Y_B}=o(1)\Lambda(V)
\]
as $j\to\infty$ with $R$ fixed. This proves \eqref{eq:reflector-change}.
\end{proof}

A single reflector will now provide the incident fields for all
$N$ pairs. For $N=1$ each sum over other centers is empty.

\begin{theorem}\label{prop:planar-match}
Let $d=2$. For each positive integer $N$ and $L_*>0$ there are
$M,\mathcal B_j,K_j,O_j,I_j$ satisfying the hypotheses of
\cref{lem:assembly}, including the additional hypotheses for $N=1$.
All the boundaries are real analytic and
$\dist(\overline M,\overline{\mathcal B}_j)>L_*$ for $1\le j\le N$.
\end{theorem}

\begin{proof}
The amplitude on the reflecting face depends on the locations
of the pairs. We therefore choose their spacing before fixing
the reflector.

Fix $\mathcal U$ and $\eta,C_0,C_1$ as in \cref{prop:local-pair}.
Place the centers at $\mathbf z_j=(0,(j-1)D)$, $1\le j\le N$, with
$D>4B+4b_0+1$, and set $\mathcal B_j=B_{b_0}(\mathbf z_j)$. Since
$\mathbf z_j\cdot \mathbf e_1=0$, the incident wave in each set of local
coordinates is $p(\mathbf z_j+\mathbf X)=e^{\ii X_1}$. For $W$ as in
\eqref{eq:measurement-norm} and $j\ne l$ we express the field
$W(\cdot-\mathbf z_l)$ in the coordinates at $\mathbf z_j$ by
\[
 (\mathcal L_{jl} W)(\mathbf X)=W(\mathbf z_j-\mathbf z_l+\mathbf X),\qquad \mathbf X\in\overline{\mathcal P_B}.
\]
By \eqref{eq:central-radiation} and its complex estimate,
\[
 \|\mathcal L_{jl}W\|_{\mathcal Y_B}\le C D^{-1/2}\|W\|_*.
\]
The same decay holds for $I_*(\mathbf z_j-\mathbf z_l+\mathbf X)$ with a fixed constant.
At $\mathbf x=\mathbf z_j-\mathbf z_l+\mathbf X$, take
$r=\sqrt{x_1^2+x_2^2}$ with positive real part. In the continued
representation $I_*(\mathbf x)=J_1(r)(x_1+\ii x_2)/r$, the ratio $(x_1+\ii
x_2)/r$ stays bounded. Since $r=|\mathbf z_j-\mathbf z_l|+O_B(1)$, the
large-argument expansion for bounded $|\im r|$ in \cite{om} gives
$|J_1(r)|\le C_B D^{-1/2}$.
Choose $D$ so large that for every $j$
\[
 \sum_{l\ne j}\|I_*(\mathbf z_j-\mathbf z_l+\cdot)\|_{\mathcal Y_B}<\eta/8,\qquad
 (N-1)C D^{-1/2} C_0<\min(\eta/8,1/4).
\]
Define $H(\mathbf x)=\sum_{j=1}^N I_*(\mathbf x-\mathbf z_j)$, choose
$b'>\max_j|\mathbf z_j|+2b_0+1$ and fix $B'>b'+B+1$.
The circle $\partial B_{b'}$ encloses all the central disks and
$\mathcal P_{B'}$ contains the translated closed polydisks.
In \eqref{eq:central-target}, translation by $\mathbf z_j$ multiplies
the integrand by $e^{-\ii \mathbf z_j\cdot(\cos\varphi,\sin\varphi)}$.
By the proof of \cref{lem:arc-control}, the closure in $\mathcal Y_{B'}$
of the integral terms in \eqref{eq:synthesis} contains every plane wave.
Riemann sums with the translation factors place $H$ in this closure as
well. Approximating $H(\mathbf x)-e^{\ii x_1}+e^{-\ii x_1}$ by one such
integral gives a single $A$ with $\|I_A-H\|_{\mathcal Y_{B'}}<\eta/8$.

Write $\mathbf I=(\widetilde I_1,\ldots,\widetilde I_N)\in\mathcal U^N$
for incident fields in local coordinates. Set
\[
 \widetilde W_l=W(\widetilde I_l),\qquad W_l(\mathbf x)=\widetilde W_l(\mathbf x-\mathbf z_l),\qquad
 W_\Sigma(\mathbf x)=\sum_{l=1}^N W_l(\mathbf x)\quad (|\mathbf x|\ge b').
\]
Each translation is fixed, so $W_\Sigma$ is outgoing by
\eqref{eq:outgoing-amplitude}.
We use the maximum norm on the product of incident field spaces.
By \eqref{eq:outgoing-amplitude} and \eqref{eq:local-bounds}, on
$\partial B_{b'}$ the sum $W_\Sigma$ has Cauchy norm at most
$C_{N,D}C_0$, and the difference for two tuples $\mathbf I,\mathbf J$
has Cauchy norm at most $C_{N,D}C_0\|\mathbf I-\mathbf J\|$.

With $A,b',B'$ now fixed, \cref{prop:mirror,lem:return} give
arbitrarily large $R\in\pi\N$ such that
\begin{equation}\label{eq:choice}
 \|I_R-I_A\|_{\mathcal Y_{B'}}<\eta/8,\qquad
 C_{N,D}C_0\|\mathcal R_R\|<\min(\eta/8,1/4).
\end{equation}
Here $\mathcal R_R$ acts on outgoing fields equipped with the norm
\eqref{eq:measurement-norm} on $\partial B_{b'}$ and takes values in
$\mathcal Y_{B'}$. Choose $R$ so large that \eqref{eq:uniform-star}
holds, $R-2>\max\{L_*+b',4(B'+b'+1)\}$ and $\|h_R\|_\infty<1$.
For $N=1$ we also use \eqref{eq:outgoing-amplitude} and
\eqref{eq:planar-isolated} to require that
\[
 |S_E(p)(\mathbf x)|<1/2\qquad
 (|\mathbf x|\ge R-2,\ E=K(I),O(I),\ I\in\mathcal U).
\]

Starting with local incident fields $\mathbf I$, add to $I_R$
the waves arriving directly from the other centers and the
reflection of $W_\Sigma$ by $M_R$. This defines a map
$\mathcal Q$ with components
\[
 \mathcal Q_j(\mathbf I)(\mathbf X)=I_R(\mathbf z_j+\mathbf X)
    +\sum_{l\ne j}(\mathcal L_{jl}\widetilde W_l)(\mathbf X)
    +S_R(W_\Sigma)(\mathbf z_j+\mathbf X).
\]
On the $j$th polydisk, replacing $I_R$ successively by $I_A$,
$H$ and the $j$th translate of $I_*$ costs less than $\eta/8$
at each step. The choice of $D$ controls the sum over $l\ne j$, while
\eqref{eq:choice} and the Cauchy bounds for $W_\Sigma$ control the
reflected term. Each has norm below $\eta/8$ and Lipschitz constant at
most $1/4$.
Hence, with $\mathbf I_*=(I_*,\ldots,I_*)$,
\[
 \|\mathcal Q(\mathbf I)-\mathbf I_*\|\le5\eta/8,\qquad
 \|\mathcal Q(\mathbf I)-\mathcal Q(\mathbf J)\|
 \le\tfrac12\|\mathbf I-\mathbf J\| .
\]

Keep $R$ fixed and apply \cref{lem:planar-approximation} with $b',B'$ in
place of $b_0,B$ to obtain analytic reflectors $M_i$. Replacing $M_R$ by
$M_i$ in the two reflected fields defines $\mathcal Q^{(i)}$ and leaves
the direct interactions $\mathcal L_{jl}\widetilde W_l$ unchanged. Applying
\eqref{eq:reflector-change} to $p$, $W_\Sigma$ and the difference
of two such sums gives
\begin{align*}
 \|\mathcal Q^{(i)}(\mathbf I)-\mathcal Q(\mathbf I)\|
   &\le \epsilon_i(1+C_{N,D}C_0),\\
 \|(\mathcal Q^{(i)}-\mathcal Q)(\mathbf I)-
          (\mathcal Q^{(i)}-\mathcal Q)(\mathbf J)\|
   &\le \epsilon_i C_{N,D}C_0\|\mathbf I-\mathbf J\|.
\end{align*}
The term $S_{M_i}(p)-S_{M_R}(p)$ cancels in the second inequality
since it is independent of $\mathbf I$. Choose $i$ so large that
$\epsilon_i(1+C_{N,D}C_0)<3\eta/8$ and $\epsilon_i C_{N,D}C_0<1/4$.
Then $\mathcal Q^{(i)}$ maps the complete space $\mathcal U^N$
into itself with Lipschitz constant at most $3/4$.
Let $\mathbf I$ be its fixed point
\cite{deimling}.

In physical coordinates take $M=M_i$ and
\[
 K_j=\mathbf z_j+K(\widetilde I_j),\qquad O_j=\mathbf z_j+O(\widetilde I_j),\qquad
 I_j(\mathbf x)=\widetilde I_j(\mathbf x-\mathbf z_j).
\]
Translation of \eqref{eq:local-identity} gives
\eqref{eq:local-agreement}. Put $v=S_M(p)+S_M(W_\Sigma)$.
Since $b_0<B$, the fixed point equations give \eqref{eq:assembly}
on a real neighborhood of each closed ball. By the definition of
$v$, we also have $p+v+W_\Sigma=0$ on $\partial M$.
The separation follows from
$\overline M\subset\{y_1>R-2\}$ and $R-2>L_*+b'$.
For $N=1$ the center is the origin. Equation
\eqref{eq:planar-isolated} gives $W\not\equiv0$ and $u_K^\infty\ne u_O^\infty$,
and our choice of $R$ gives $|S_E(p)|<1/2$ on $\partial M$ for
$E=K,O$.
\end{proof}

\section{The three-dimensional construction: the axisymmetric shell}\label{sec:shell}

We first construct an axisymmetric shell and derive the
equations for varying its two boundaries and the local incident
field so that the scattered fields agree. In
Section~\ref{sec:sphere-dtn} we complete the construction by
deforming a sphere to produce the required correction to the
incident plane wave.

Let $d=3$, $k=1$ and $p(\mathbf x)=e^{\ii x_3}$. We impose rotational
symmetry about the $x_3$-axis. For $d=2$, the single factor
$e^{\ii\theta}$ supplied two independent real functions.
An axisymmetric spherical harmonic is real up to a scalar, so
we combine two different degrees at the same Dirichlet eigenvalue.

\subsection{Two resonant modes}\label{sec:modes}

For a shell of thickness $2\pi$, the second radial mode of degree
zero has eigenvalue one. By varying the inner radius we can give
the first radial mode of degree six the same eigenvalue.
The radial derivatives on the two spheres then have positive
ratio in degree zero and negative ratio in degree six. We use
both the sign difference and the gap of six degrees to construct
a right inverse in Section~\ref{sec:spatial-inverse}.

In the meridian plane write $z=x_3$, $\rho=(x_1^2+x_2^2)^{1/2}$
and $z+\ii\rho=r e^{\ii\theta}$ for $0\le\theta\le\pi$.
On the full parameter circle we extend the cylindrical radius
by $\rho=r\sin\theta$ and axisymmetric scalar fields by even
reflection. As for $d=2$, we regard the complex function spaces as real
when differentiating with respect to fields and shapes.

We will control the incident field through its values on the
axis. To recover the field near the shell from these values,
let $\mathcal A_B$ be the space of functions continuous on
$|z|\le B$ and holomorphic on $|z|<B$, with the supremum norm.
For $R_*>0$, $B>5R_*$ and $f\in\mathcal A_B$, set
\begin{equation}\label{eq:axis-extension}
 I_f(\mathbf x)=\sum_{j=0}^\infty
 \frac{(-1)^j(x_1^2+x_2^2)^j}{4^j(j!)^2}
 (1+\partial_z^2)^j f(z),\qquad \max_{1\le l\le3}|x_l|\le R_*,\quad \mathbf x\in\C^3 .
\end{equation}
For $j=l+m$, $l,m\ge0$, the term containing $f^{(2l)}$ in the
binomial expansion is bounded in modulus by
\[
 \|f\|_{\mathcal A_B}
 \frac{(R_*^2/2)^{l+m}(2l)!}{(l+m)!\,l!\,m!\,(B/2)^{2l}}
 \le \|f\|_{\mathcal A_B}
 \left(\frac{2R_*^2}{(B/2)^2}\right)^l
 \frac{(R_*^2/2)^m}{(m!)^2}.
\]
Indeed, the disk of radius $B/2$ about $z$ lies inside $\{\zeta\in\C:|\zeta|<B\}$,
so we may use Cauchy's estimate together with $(l+m)!\ge l!m!$
and $\binom{2l}{l}\le4^l$. Since $8R_*^2/B^2<1$, the sum
converges uniformly even after a small increase in $R_*$.
Cauchy's estimates on the larger polydisk bound each fixed
derivative on the original polydisk by $C\|f\|_{\mathcal A_B}$.

The transverse Laplacian sends $\rho^{2j}$ to $4j^2\rho^{2j-2}$
for $j\ge1$. Thus for a field of the form
$\sum_{j\ge0}a_j(z)\rho^{2j}$ the Helmholtz equation gives
\[
 4(j+1)^2a_{j+1}=-(1+\partial_z^2)a_j,\qquad j\ge0 .
\]
With $a_0=f$, this recurrence gives the coefficients in
\eqref{eq:axis-extension}, so $I_f$ solves the Helmholtz equation and
$I_f(z\mathbf e_3)=f(z)$. Conversely, a regular axisymmetric solution is real
analytic \cite{ck}. In its expansion about an axis point a rotation through
$\varphi$ multiplies $(x_1+\ii x_2)^j(x_1-\ii x_2)^l$ by
$e^{\ii(j-l)\varphi}$. Invariance leaves only $j=l$, so
the expansion is in powers of $\rho^2$ with the same recurrence.
Two such solutions agreeing on an open interval of the axis agree
near that interval and, by unique continuation, throughout the
connected component of their common domain containing it.

Let $P_n$ be the Legendre polynomial with $P_n(1)=1$, and write
$P_n$ also for $P_n(\cos\theta)$ when it is an angular factor.
The polynomials $P_n(\cos\theta)$ form a complete orthogonal
system in the axisymmetric subspace of $L^2(\Sp^2)$, with
$\int_{-1}^1 P_n(x)P_l(x)\dd x=2\delta_{nl}/(2n+1)$
\cite{ck}. Denote by $j_n,y_n$ the spherical Bessel
functions and by $h_n=j_n+\ii y_n$ the outgoing spherical Hankel
function. We use the identities and power series for these functions in
\cite{om}. For $v=j_n,y_n,h_n$ the radial equation and Wronskian identity
read
\begin{equation}\label{eq:spherical-wronskian}
 (r^2 v')'+(r^2-n(n+1))v=0,\qquad
 j_n y_n'-j_n' y_n=r^{-2}.
\end{equation}
Thus $h_n$ has no zero on the positive real axis. The regular wave
$j_n(r)P_n$ has axis value $j_n(z)$ also for $z<0$, by parity.
Its continuation through the origin follows from the power series and the
solid harmonic $r^nP_n$.

The outgoing solution with trace $P_n$ on the sphere of radius
$b$ is $h_n(r)P_n/h_n(b)$. For $0<a<b$, the multiplier
\[
 D_n=\frac{h_n(a)}{h_n(b)}
\]
is real precisely at a Dirichlet resonance of the shell in degree $n$.

\begin{lemma}\label{lem:shell}
There exist $1<a<\sqrt{56}$ and $b=a+2\pi$ such that
\begin{equation}\label{eq:shell-resonance}
\begin{gathered}
 D_n\in\R\quad\Longleftrightarrow\quad n\in\{0,6\},\\
 D_0=b/a,\qquad D_6<0,\qquad j_6(b)\ne0 .
\end{gathered}
\end{equation}
For these radii the axisymmetric real Dirichlet eigenspace at
eigenvalue one in $B_b\setminus\overline B_a$ has dimension two.
\end{lemma}

\begin{proof}
By \eqref{eq:spherical-wronskian}, $D_n$ is real precisely when
$j_n(a)y_n(b)-y_n(a)j_n(b)=0$, or equivalently, when a nontrivial
radial solution vanishes at $a$ and $b$. Set $t=r-a$. Multiplying
the radial solution by $r$ and fixing the derivative at $t=0$
reduces the condition to $w(2\pi)=0$, where
\[
 w''+(1-q_n(t))w=0,\qquad
 q_n(t)\coloneqq \frac{n(n+1)}{(a+t)^2},\qquad w(0)=0,\quad w'(0)=1 .
\]
The pair $(w,w')$ never vanishes by uniqueness for the initial
value problem. Write $(w,w')=s(\sin\alpha,\cos\alpha)$ with $s>0$
and continuous angle $\alpha$ starting at $\alpha(0)=0$.
Differentiation gives
\[
 \alpha'=1-q_n\sin^2\alpha .
\]
At every multiple of $\pi$ the angle has derivative one,
so $\alpha(t)>0$ for $t>0$. Suppose two continuous potentials
on $[0,2\pi]$ satisfy $q^{(1)}<q^{(2)}$ on $(0,2\pi)$. Extending
each by its endpoint values and applying the comparison theorem
for Pr\"ufer angles \cite{teschl}, we obtain
$\alpha_1(t)>\alpha_2(t)$ for $0<t\le2\pi$ when both angles start at zero.

For the constant potential $3/4$ the solution $2\sin(t/2)$ has
its first positive zero at $2\pi$, where the angle is $\pi$.
In degree six the potential is $42/(a+t)^2$. At $a=1$ it exceeds
$3/4$ on $[0,2\pi]$ since $1+2\pi<\sqrt{56}$. At $a=\sqrt{56}$
it is less than $3/4$ for $t>0$. As $a$ runs from $1$ to
$\sqrt{56}$, the final angle increases continuously and strictly
from below $\pi$ to above $\pi$. Fix the unique $a$ for which
it equals $\pi$.

The final angle in degree zero is $2\pi$. Comparison in $n$
therefore places the final angles in $(\pi,2\pi)$ for
$1\le n\le5$ and in $(0,\pi)$ for $n>6$. Only degrees zero
and six contribute. In each, the value zero at $a$ leaves the
initial derivative as the only free parameter. Completeness of
$\{P_n\}$ in the axisymmetric subspace gives the asserted
multiplicity.

The explicit $h_0(r)=-\ii e^{\ii r}/r$ gives $D_0=b/a$.
At resonance, $j_n(a)/h_n(a)=j_n(b)/h_n(b)$. For the solution
\[
 v_n(r)=j_n(r)-\frac{j_n(b)}{h_n(b)}h_n(r)
\]
we consequently have, at $r=a,b$,
\begin{equation}\label{eq:shell-derivative}
 r v_n'(r)=r\,\frac{j_n'(r)h_n(r)-j_n(r)h_n'(r)}{h_n(r)}
           =\frac{-\ii}{r h_n(r)} .
\end{equation}
For $n=6$, $b$ is the first zero of $v_6$ after $a$. The function
$r v_6$ is a constant multiple of the real solution $w(r-a)$,
whose derivatives at the two zeros have opposite signs. Thus
\[
 0>\frac{b v_6'(b)}{a v_6'(a)}=\frac ab D_6 .
\]

Finally, the first positive zeros of $J_{15/2}$ and $J_{15/2}'$
are both at least $15/2$ \cite{om}. Since $0<a<\sqrt{56}<15/2$,
both functions are positive at $a$. The recurrence relation gives
\[
 j_6(a)=\sqrt{\frac{\pi}{2a}}J_{13/2}(a)
 =\sqrt{\frac{\pi}{2a}}\left(J_{15/2}'(a)+\frac{15}{2a}J_{15/2}(a)\right)>0 .
\]
The resonance relation then gives $j_6(b)\ne0$.
\end{proof}

Fix the radii of \cref{lem:shell}. For the rest of the spatial
construction put $L=\log(b/a)$, $Y=P_6(\cos\theta)$ and
$\beta=D_0/D_6<0$. We normalize the two modes by their contributions to
the scaled radial derivative of the total field at $b$, taking the term of
degree zero to be real and that of degree six to be purely imaginary. The reference incident
field and its axis value are
\begin{align}
 I_*(\mathbf x)&=\ii b h_0(b)j_0(r)-b h_6(b) j_6(r)Y,\label{eq:shell-wave}\\
 f_*(z)&=\ii b h_0(b)j_0(z)-b h_6(b)j_6(z).\notag
\end{align}
Replacing $j_n(r)$ by $v_n(r)$ in \eqref{eq:shell-wave} gives
the total field $u_*$ for $B_b$, continued to the shell. It
vanishes at both $a$ and $b$. By \eqref{eq:shell-derivative}
the two terms in the scaled derivative at $b$ are $1$ and
$\ii Y$. Passing from $b$ to $a$ multiplies the term of degree
$n$ by $b/(aD_n)$, giving
\begin{equation}\label{eq:shell-normal}
 G_b\coloneqq b\,\partial_r u_*(b,\cdot)=1+\ii Y,\qquad
 G_a\coloneqq a\,\partial_r u_*(a,\cdot)=1+\ii\beta Y .
\end{equation}
For incidence $I_*$ the two balls thus have the same scattered
field, whose coefficient of $h_6(r)Y$ is $b j_6(b)\ne0$ by
\cref{lem:shell}. To compare the same balls under the plane wave $p$, we
use the Jacobi--Anger expansion \cite{ck}
\begin{equation}\label{eq:plane-expansion}
 e^{\ii r\cos\theta}
   =\sum_{n=0}^\infty (2n+1)\ii^n j_n(r)P_n(\cos\theta).
\end{equation}
For a ball of radius $s$ the scattered coefficient of $h_1(r)P_1$
is $-3\ii j_1(s)/h_1(s)$. Its values at $a$ and $b$ differ by
\eqref{eq:shell-resonance}, so the plane wave distinguishes the
two balls in isolation.

\subsection{Continuation to the inner surface}\label{sec:spatial-trace}

Our goal is to continue the exterior total field to the inner
surface and prove that the trace there depends $C^1$ on the shape
parameters and the incident field. To obtain Cauchy data of
sufficient analytic width on the outer surface, we first solve a
boundary value problem in an auxiliary shell outside it. We then
continue the field inwards, decreasing the width with the
logarithmic distance from the outer surface.

Continuation of an outgoing field through the spherical shell
multiplies degree $n$ by $D_n$. The large-order asymptotics
\cite{om} give, for fixed $r>0$,
\[
 h_n(r)=-\ii(2n-1)!!\,r^{-n-1}(1+o(1))\quad(n\to\infty).
\]
Thus $D_n\sim e^{(n+1)L}$, which explains why we again take the
strip of analyticity for the outer displacement to be wider by $L$
than that for the inner one.
For $d=3$, however, we also have to pass between Fourier and Legendre
coefficients without losing analytic width and to control the
meridian coordinates at the axis.

For $\gamma\ge1$ and an integer $j\ge0$ set
\[
 \|v\|_{j,\gamma}=\sum_{n\in\Z}(1+|n|)^j e^{\gamma|n|}|v_n|,
 \qquad v(\theta)=\sum_{n\in\Z}v_n e^{\ii n\theta}.
\]
Functions of finite norm form a complex Banach algebra.
Let $X_{j,\gamma}$ be its even subspace and let $X_{j,\gamma}^{\R}$
consist of the real-valued members of $X_{j,\gamma}$. We use
Fourier series for products and Legendre series for the radial
equations. To give the two systems the same leading coefficient
in each degree, put
\[
 \kappa_n=4^{-n}\binom{2n}{n},\qquad Q_n=P_n/\kappa_n,\qquad n\ge0 .
\]
The generating function for $P_n(\cos\theta)$ \cite{ck} factors into $(1-z
e^{\ii\theta})^{-1/2}(1-z e^{-\ii\theta})^{-1/2}$ for $|z|<1$.
Comparing coefficients gives
\begin{equation}\label{eq:legendre-fourier}
 P_n(\cos\theta)=\sum_{l=0}^n \kappa_l \kappa_{n-l}e^{\ii(n-2l)\theta}.
\end{equation}
For an even function $v$ we write $v_n^{\mathrm L}$ and
$v_n^{\mathrm Q}$ for its coefficients in the bases $P_n$ and $Q_n$,
respectively. Thus $v_n^{\mathrm Q}=\kappa_n v_n^{\mathrm L}$.

To let the width vary with the radial coordinate $t$, we take
the supremum in each Fourier coefficient before summing. For
a compact interval $J$, a continuous width $\mu:J\to[1,\infty)$
and continuous coefficients $V_n$ on $J$, put
\[
 \|V\|_{j,J}
  =\sum_{n\in\Z}(1+|n|)^j
     \sup_{t\in J}\big(e^{\mu(t)|n|}|V_n(t)|\big).
\]
This mixed norm is submultiplicative by convolution. Angular
differentiation costs one power of $1+|n|$. Changing
basis and dividing an odd function by $\sin\theta$ preserve both
the order and the width.

\begin{lemma}\label{lem:angular-width}
Let $j\ge0$ be an integer and $\gamma\ge1$. Let $\mu:J\to[1,\infty)$
be continuous on a compact interval $J$. Each $v\in X_{j,\gamma}$
has a unique expansion in the $Q_n$, and
\begin{equation}\label{eq:legendre-norm}
 \left\|\sum_{n\ge0}v_n^{\mathrm Q}Q_n\right\|_{j,\gamma}
 \asymp\sum_{n\ge0}(1+n)^j e^{\gamma n}|v_n^{\mathrm Q}|.
\end{equation}
For $V$ even in $\theta$ with $\|V\|_{j,J}<\infty$, the corresponding
expansion at variable width satisfies
\begin{equation}\label{eq:mixed-legendre}
 \left\|\sum_{n\ge0} V_n^{\mathrm Q}(t) Q_n\right\|_{j,J}
 \asymp \sum_{n\ge0}(1+n)^j
 \sup_{t\in J} e^{\mu(t)n}|V_n^{\mathrm Q}(t)|.
\end{equation}
If $V$ is odd in $\theta$ and $\|V\|_{j,J}<\infty$,
then $V/\sin\theta$ extends through both poles as an even function and
\[
 \left\|\frac{V}{\sin\theta}\right\|_{j,J}\le C\|V\|_{j,J}.
\]
The constants are independent of $\gamma$, $J$ and $\mu$.
\end{lemma}

\begin{proof}
Since $\kappa_{l+1}/\kappa_l=(2l+1)/(2l+2)$ increases with $l$, we have
$\kappa_l \kappa_{n-l}\le \kappa_n$. In the basis $1,2\cos\theta,2\cos(2\theta),\ldots$,
the coefficient of degree $n$ in $Q_n$ is one and all lower
coefficients belong to $[0,1]$. Counting each Fourier pair
once changes the norm by at most a factor of two. In this
norm the matrix taking $Q_n$ coefficients to cosine coefficients
has the form $\operatorname{Id}+A$, with weighted column bound
\[
 \|A\|\le
 \sup_{n\ge0}\sum_{l=1}^{\lfloor n/2\rfloor}
 \left(\frac{1+n-2l}{1+n}\right)^j e^{-2\gamma l}
 \le \sum_{l\ge1} e^{-2\gamma l}<1 .
\]
The Neumann series therefore gives an invertible change of basis
and \eqref{eq:legendre-norm}. For the mixed norm, each shift from
$n$ to $n-2l\ge0$ in \eqref{eq:legendre-fourier} multiplies the
exponential weight by $e^{-2l\mu(t)}\le e^{-2l}$. Taking the
supremum in $t$ before summing thus gives the same column bound
with $\gamma=1$. The Neumann series now gives \eqref{eq:mixed-legendre}.

For the division estimate we use
\[
 \frac{\sin(n\theta)}{\sin\theta}
 =\sum_{l=0}^{n-1}e^{\ii(n-1-2l)\theta},\qquad n\ge1 .
\]
For the output frequencies $\pm(n-1-2l)$ with $n-1-2l\ge0$, the polynomial
weight does not increase, and the ratio of the exponential weights is
$e^{-(1+2l)\mu(t)}\le e^{-(1+2l)}$. The sum of these ratios is bounded
independently of $n$ and $t$. The quotient therefore
extends through both poles at the same order and width.
\end{proof}

For the boundary displacements take $\sigma>1$ sufficiently
large as in Section~\ref{sec:spatial-inverse}, and put
\begin{equation}\label{eq:spatial-width}
 T=L+\sigma-1,\qquad
 \mu(t)=L+\sigma-|t|,\qquad -T\le t\le L .
\end{equation}
In every interval norm below we restrict this $\mu$ to the
given interval. The spheres $r=b$ and $r=a$ correspond to
$t=0$ and $t=L$, respectively. In the shell the weight is
$e^{\sigma|n|}e^{(L-t)|n|}$. Its second factor accounts for
the growth of the $n$th mode over the remaining logarithmic
distance $L-t$ to the inner sphere.
To obtain Cauchy data of width
$\sigma+L$ at $t=0$ we use the auxiliary interval $[-T,0]$.
Choose $\sigma$ so that one is not a Dirichlet eigenvalue on
$b<r<be^T$. In each angular degree the radial solution with
value zero and derivative one at $b$ has isolated zeros.
This excludes at most countably many $T$ and still allows
arbitrarily large $\sigma$.

Let $\mathcal D Q_n=D_nQ_n$ and $E Q_n=e^{-Ln}Q_n$.
By the large-order asymptotics above and \eqref{eq:legendre-norm},
\begin{equation}\label{eq:shell-large}
 D_n e^{-Ln}\longrightarrow e^L,\qquad
 \mathcal D:X_{6,\sigma+L}\longrightarrow X_{6,\sigma}
       \quad\text{is bounded}.
\end{equation}
In the other direction, $E:X_{6,\sigma}\to X_{6,\sigma+L}$ is
an isomorphism with $E^{-1}Q_n=e^{Ln}Q_n$.
For an axisymmetric function $v$ the meridian mean and the
spherical mean are, respectively,
\[
 \langle v\rangle=\frac1{2\pi}\int_0^{2\pi}v\dd\theta,\qquad
 \Pi_0v=\frac12\int_0^\pi v\sin\theta\dd\theta=v_0^{\mathrm L}.
\]
The shape parameters form the real Banach space
\begin{equation}\label{eq:spatial-shape}
 \mathcal X=\{s=(\xi,\eta)\in (X_{6,\sigma}^{\R})^2:
                      \langle E\xi\rangle=\langle\eta\rangle\}
\end{equation}
with the sum norm. The means in \eqref{eq:spatial-shape} use
$\dd\theta$. Their equality lets us prescribe $E\xi$ at $t=0$
and $\eta$ at $t=L$ as the real part of a single periodic
holomorphic function.

For $\zeta=\theta+\ii t$ write
\begin{equation}\label{eq:meridian}
 Z(\zeta)=b\exp(\ii\zeta+\psi_s(\zeta)),\qquad
 \psi_s(\zeta)=\sum_{n\in\Z} \psi_n^s e^{\ii n\zeta}.
\end{equation}
The coefficients $\psi_n^s$ are real. First form $v=E\xi$ in the $Q_n$
basis. With $v_n$ and $\eta_n$ denoting the Fourier coefficients of $v$
and $\eta$, respectively, choose
\[
 \psi_0^s=\langle v\rangle,\qquad
 \psi_{-n}^s=\frac{2(\eta_n-e^{-Ln}v_n)}{e^{Ln}-e^{-Ln}},\qquad
 \psi_n^s=2v_n-\psi_{-n}^s\quad(n>0).
\]

Set $J_*=[-T,L]$. In the meridian write $z=\re Z$ and $\rho=\im Z$.
Rotating the meridian about the axis gives the following map on
$a\le r\le be^T$, initially for $0<\theta<\pi$:
\[
 H=\frac{\rho}{be^{-t}\sin\theta},\qquad
 \Psi_s(\mathbf x)=(H x_1,H x_2,z),\qquad
 t=\log(b/r),\quad \cos\theta=x_3/r .
\]
We write $Z'=\partial_\zeta Z$ and form $|Z'|^2$ for real $(\theta,t)$.

\begin{lemma}\label{lem:meridian-geometry}
For $s$ sufficiently small in $\mathcal X$, $H$ extends across the
axis and $\Psi_s$ extends to a $C^2$ diffeomorphism of the closed
shell $a\le r\le be^T$ onto its image. As $s\to0$, $\Psi_s$ tends
to the identity in $C^2$. The images of $t=L$ and $t=0$ enclose
strictly convex domains $K_s\Subset O_s$, respectively, with real
analytic boundaries. Moreover,
\[
 \|\psi_s\|_{6,J_*}+\|H-1\|_{6,J_*}
 +\big\||Z'|^2-b^2e^{-2t}\big\|_{5,J_*}
 \le C\|s\|_{\mathcal X}.
\]
Both $H$ and $|Z'|^2$ depend smoothly on $s$ in the indicated norms.
\end{lemma}

\begin{proof}
Since $|\psi_{-n}^s|\le C_L e^{-Ln}(|\eta_n|+e^{-Ln}|v_n|)$,
\[
 \sum_n(1+|n|)^6 e^{(\sigma+L)|n|}|\psi_n^s|
 \le C_L\big(\|\eta\|_{6,\sigma}+\|E\xi\|_{6,\sigma+L}\big)
 \le C\|s\|_{\mathcal X}.
\]
Since $\mu(t)+|t|=\sigma+L$, this gives
$\|\psi_s\|_{6,J_*}\le C\|s\|_{\mathcal X}$. The series therefore
defines a holomorphic function in the interior of the strip. Its
real part has the prescribed traces $E\xi$ at $t=0$ and $\eta$ at
$t=L$: for $n>0$ their Fourier coefficients are
$(\psi_n^s+\psi_{-n}^s)/2=v_n$ and
$(e^{-Ln}\psi_n^s+e^{Ln}\psi_{-n}^s)/2=\eta_n$, respectively,
and the means agree by \eqref{eq:spatial-shape}.

For real $\theta,t$, the reality of the coefficients of $\psi_s$ gives
$Z(-\theta+\ii t)=\overline{Z(\theta+\ii t)}$. Thus $z$ is even and $\rho$
is odd. At $s=0$ we have $Z=be^{-t+\ii\theta}$ and $H=1$.
Applying \cref{lem:angular-width} to $\rho-be^{-t}\sin\theta$
gives the extension of $H$ and the bound for $H-1$. Since
$Z'=(\ii+\partial_\theta\psi_s)Z$, the algebra estimate at order
five gives the bound for $|Z'|^2$. Smooth dependence follows from
the bounded linear map $s\mapsto\psi_s$, the exponential series
in the Banach algebra and the bounded division operator.

For small $\|s\|_{\mathcal X}$,
$\|\partial_\zeta \psi_s\|_\infty<1/2$ on the strip and $H>0$.
Integrating $\psi_s'$ on the segment between $\zeta_1$ and $\zeta_2$
gives $|\psi_s(\zeta_1)-\psi_s(\zeta_2)|\le|\zeta_1-\zeta_2|/2$.
Thus $\ii\zeta+\psi_s(\zeta)$ is injective on the strip. Translation
of $\zeta$ by $2\pi$ adds $2\pi\ii$ to this exponent, so $Z$ is
injective modulo the period.

Even series in our angular spaces are analytic functions of
$x=\cos\theta$ up to both endpoints. Indeed, write $\cos(n\theta)$
as the polynomial in $x$ given by $(w^n+w^{-n})/2$ for
$w+w^{-1}=2x$. In a complex neighborhood of $[-1,1]$ both roots
have moduli between $e^{-1/2}$ and $e^{1/2}$. The series and any fixed
number of $x$ derivatives converge on a smaller neighborhood by
Cauchy's estimate. The same argument applies after one or two
$t$ derivatives of $z$ and $H$. Indeed, $\partial_t Z=\ii\partial_\theta Z$,
and the numerators obtained by differentiating $e^t\rho/b$ remain
odd, so \cref{lem:angular-width} still applies after differentiation.
Each derivative costs only one angular order. Thus $\Psi_s$ tends to
the identity in $C^2$ as $s\to0$, including at the axis. Its
Jacobian stays nonzero, and the injectivity on the meridian
together with $H>0$ makes $\Psi_s$ a diffeomorphism onto its image.
The images of $t=L$ and $t=0$ are therefore real analytic
surfaces enclosing strictly nested domains for small $s$.
Since the embeddings tend in $C^2$ to round spheres, their
principal curvatures stay positive and their tangent planes support
them strictly. The support assertion follows locally by the uniform
positive second fundamental form and away from the diagonal by
compactness and the strict inequality on each sphere.
\end{proof}

We now record the scattered field outside the deformed shell.
Fix a sphere of radius $b_0>2b$ on which to measure the
scattered field and its normal derivative. In choosing $\sigma$
impose also $r_T=be^T>100b_0$. In \eqref{eq:axis-extension}
take $R_*=100r_T$ and $B>5R_*$. All these radii are fixed
before we construct the reflector.

Let $\mathcal W$ consist of pairs of continuous axisymmetric
complex functions on $\Sp^2$ with the sum of the uniform norms.
For $w=(w_0,w_1)\in\mathcal W$ define
\begin{equation}\label{eq:spatial-radiation}
 W_w(\mathbf x)=\int_{\partial B_{b_0}}\!
  \big(w_0(\mathbf y/b_0)\partial_{\nu_{\mathbf y}}\Phi(\mathbf x-\mathbf y)
      -w_1(\mathbf y/b_0)\Phi(\mathbf x-\mathbf y)\big)\dd S_{\mathbf y},\qquad |\mathbf x|>b_0 .
\end{equation}
Here $\partial_{\nu_{\mathbf y}}$ acts on the source variable and points
out of the ball. The formula defines $W_w$ for every pair,
whether or not it arises as the Cauchy data of an outgoing solution. For small $s$
we have $O_s\Subset B_{b_0}$, and we write the Cauchy data
of the scattered field as
\[
 \mathcal J(s,f)(\omega)
 =\big(S_{O_s}(I_f)(b_0\omega),\,
         \partial_r S_{O_s}(I_f)(b_0\omega)\big),
 \qquad \omega\in\Sp^2 .
\]
By the representation formula \cite{ck},
$W_{\mathcal J(s,f)}=S_{O_s}(I_f)$ in
$\R^3\setminus\overline B_{b_0}$. In this case the two traces
of $W_{\mathcal J(s,f)}$ are exactly $\mathcal J(s,f)$.

To estimate the Cauchy data on $\partial O_s$, we write the
equation in meridian coordinates. An axisymmetric Helmholtz
solution $u$ satisfies
\[
 \partial_z(\rho\,\partial_z u)+\partial_\rho(\rho\,\partial_\rho u)
 +\rho u=0,\qquad \rho>0 .
\]
Under the conformal map \eqref{eq:meridian}, the Jacobian
$|Z'|^2$ cancels the two inverse scale factors in the gradient
term of the weak equation and remains in the zeroth-order
term. Hence the pullback $U$ satisfies
\begin{equation}\label{eq:meridian-div}
 \partial_t(\rho\, U_t)+\partial_\theta(\rho\,U_\theta)
                 +\rho |Z'|^2 U=0 .
\end{equation}
Set $\mathcal L=\partial_{\theta\theta}+\cot\theta\,\partial_\theta$
and $\chi_0(t)=b^2e^{-2t}$. Inserting $\rho=be^{-t}\sin\theta\,H$ and
using the gradient in $(\theta,t)$ gives
\begin{equation}\label{eq:spatial-strip}
 \begin{aligned}
 U_{tt}-U_t+\mathcal L U+\chi_0 U&=\mathcal P_s U,\\
 \mathcal P_s U&\coloneqq -\nabla\log H\cdot\nabla U-(|Z'|^2-\chi_0)U .
 \end{aligned}
\end{equation}
For a closed subinterval $J$ of $J_*$ let $\mathcal Y(J)$ be the
space of even functions with $C^1$ Fourier coefficients in $t$
and finite norm
\[
 \|U\|_{\mathcal Y(J)}=\|U\|_{6,J}+\|U_t\|_{5,J}.
\]
Completeness follows from uniform convergence on $J$ of each
coefficient and its derivative for a Cauchy sequence. Since
$\partial_t\psi_s=\ii\partial_\theta\psi_s$, differentiation
in $t$ in \eqref{eq:meridian} costs one angular order. In
particular,
\[
 H=\frac{\im\big(e^{\ii\theta+\psi_s}\big)}{\sin\theta},
 \qquad
 H_t=\frac{\im\big(e^{\ii\theta+\psi_s}\partial_t\psi_s\big)}
              {\sin\theta},\qquad
 \|H_t\|_{5,J}\le C\|s\|_{\mathcal X}.
\]
The bound for $H_t$ follows from \cref{lem:angular-width,lem:meridian-geometry}
since both numerators are odd. For $s$ small the series for $\log H$
converges in order six, and $\nabla\log H=H^{-1}\nabla H$
is $O(\|s\|_{\mathcal X})$ in order five. Thus
\begin{equation}\label{eq:small-meridian}
 \|\mathcal P_s U\|_{5,J}
     \le C\|s\|_{\mathcal X}\|U\|_{\mathcal Y(J)}
\end{equation}
with $C^1$ operator dependence on $s$. The two factors
$\partial_\theta\log H$ and $U_\theta$ are odd, so their
product is even. The singular coefficient $\cot\theta$ occurs
only in $\mathcal L$, which is diagonal in the Legendre basis,
$\mathcal L Q_n=-n(n+1)Q_n$.

We use the auxiliary shell outside $O_s$ to estimate the
Cauchy data at $t=0$ with the full analytic width.

\begin{lemma}\label{lem:outer-trace}
For $(s,f)$ near $(0,f_*)$ in $\mathcal X\times\mathcal A_B$,
let $U$ be the pullback of $I_f+S_{O_s}(I_f)$ to $J_-=[-T,0]$.
The maps
\[
 (s,f)\longmapsto U\in\mathcal Y(J_-),\qquad
 (s,f)\longmapsto\mathcal J(s,f)\in\mathcal W
\]
are $C^1$ over the reals. In particular,
$U_t(\cdot,0)\in X_{5,\sigma+L}$ depends $C^1$ on $(s,f)$.
\end{lemma}

\begin{proof}
The exterior problem supplies the Cauchy data $\mathcal J(s,f)$ of the
scattered field on $\partial B_{b_0}$ and the Dirichlet trace
$d_T=U(\cdot,-T)$ of the total field. Parametrize $\partial O_s$ by
$Y_s=\Psi_s(b\,\cdot)$ on $\Sp^2$ and use the combined potential
with kernel
\[
 \partial_{\nu_{\mathbf y}}\Phi(\mathbf x-\mathbf y)-\ii\alpha_*\Phi(\mathbf x-\mathbf y),\qquad \alpha_*>0 .
\]
The exterior trace operator includes $\tfrac12$ times the identity.
At $s=0$ the operator is invertible on continuous densities by the
argument following \cite[(3.27)]{ck}. Our boundary equation is the one in
that reference divided by two. We give the variation estimate for
a general smooth reference surface so that it also applies
to the reflector.

For an embedding $Y_s$ in a sufficiently small $C^2$ neighborhood
of a fixed smooth embedding, let $\nu_s$ be the outward unit
normal pulled back to $\Sp^2$. Put $\delta=|\omega-\omega'|$
and $\mathbf v=Y_s(\omega)-Y_s(\omega')$. Then $|\mathbf v|\asymp\delta$ and
$|\mathbf v\cdot\nu_s(\omega')|\le C\delta^2$. For variations of the embedding $Y_s$ in directions bounded in $C^2$,
the first two variations of $\mathbf v$ are $O(\delta)$ and those of
$\mathbf v\cdot\nu_s(\omega')$ are $O(\delta^2)$. In any local chart, the
linear term in the Taylor expansion of $Y_s$ about $\omega'$ is tangent to
the surface at $Y_s(\omega')$. Its dot product with $\nu_s(\omega')$
vanishes for every $s$, so the first two variations of this dot product
also vanish.
The chart estimates hold uniformly by a finite cover. The remaining
off-diagonal region is compact. The area density and the normal are
smooth functions of the first derivatives of an embedding.

The singular factors of the kernel in these coordinates have the form
$|\mathbf v|^{-1}$ and $(\mathbf v\cdot\nu_s(\omega'))|\mathbf v|^{-3}$ times smooth
functions of $|\mathbf v|$. By these estimates the kernels and their first
two variations are bounded by $C/\delta$. On $\delta<h$ the
integral of this bound is $O(h)$ uniformly in $\omega$, by polar
coordinates on the sphere. Taylor's formula now gives a quadratic
remainder in operator norm on $C(\Sp^2)$ and hence $C^1$ dependence.
Inversion is $C^1$ near an invertible reference operator by a
Neumann series. Composing $-I_f$ with
$Y_s$ is $C^1$ by \eqref{eq:axis-extension}, and the evaluation
kernels for the potential and its radial derivative on
$\partial B_{b_0}$ are smooth because the two surfaces are separated.
The field is axisymmetric by uniqueness. This proves the assertion
for $\mathcal J$. The same argument gives $C^1$ dependence of the
scattered Cauchy data on $\partial B_{b_0}$ for $K_s$. For a fixed
incident wave defined near the closed obstacle, these data depend $C^1$ on
$s$ in the uniform norm for either obstacle.

For the trace $d_T$ on the auxiliary surface $t=-T$ we need
$C^1$ dependence on $(s,f)$ in $X_{6,1}$. At $s=0$ the
meridian of this surface is
$\mathbf x^0(\theta)=r_T(\sin\theta,0,\cos\theta)$.
For $|\im\theta|\le2$ the complex bilinear square of $\mathbf x^0$ is $r_T^2$
and $|\mathbf x^0|\le 2e^2 r_T$, using the Euclidean norm on $\C^3$.
Consequently
\[
 \re\big((\mathbf x^0-\mathbf y)\cdot(\mathbf x^0-\mathbf y)\big)
 \ge r_T^2-4e^2 r_T b_0>r_T^2/2,\qquad |\mathbf y|=b_0 .
\]
For $|\im\theta|\le2$ and all sufficiently small complex $\mathbf h$, the
bilinear square of $\mathbf x^0(\theta)+\mathbf h-\mathbf y$ stays in the
right half-plane uniformly for $|\mathbf y|=b_0$. Its square root with
positive real part is holomorphic in $(\theta,\mathbf h)$. By
\eqref{eq:axis-extension} and \eqref{eq:spatial-radiation}, $I_f(\mathbf
x^0+\mathbf h)+W_{\mathcal J(s,f)}(\mathbf x^0+\mathbf h)$ and its first
derivatives with respect to $(s,f)$ are uniformly bounded for these
$\theta$ and $\mathbf h$. In the
Taylor series in $\mathbf h$ let $A_\alpha(\theta)$ be the coefficient
of $\mathbf h^\alpha$ for a multi-index $\alpha$. Cauchy's formula in $\mathbf h$
and a contour shift in $\theta$ give, for some $c>0$,
\[
 |(A_\alpha)_n|\le C c^{-|\alpha|}e^{-2|n|},\qquad
 \|A_\alpha\|_{6,1}\le C' c^{-|\alpha|}.
\]
These bounds also hold for first parameter derivatives in bounded
directions. For real $\theta$ and $t=-T$, substitute
$\mathbf h=(\im Z,0,\re Z)-\mathbf x^0$ in the Taylor series.
The three component norms of order six and width one have sum
$\varepsilon=O(\|s\|_{\mathcal X})$. The terms of total degree
$j$ after substitution have sum of norms
bounded by $C'(\varepsilon/c)^j$. One differentiation of the
displacement gives the summable bound
$C''j(\varepsilon/c)^{j-1}$ for $j\ge1$ when $\varepsilon<c/2$.
Thus substitution gives $C^1$ dependence. Reflection symmetry
makes the trace even, so $d_T\in X_{6,1}$.

On $J_-$ the two traces are $U(\cdot,-T)=d_T$ and $U(\cdot,0)=0$.
First replace $\mathcal P_s U$ in \eqref{eq:spatial-strip}
by an arbitrary even function $F$ with continuous coefficients
and $\|F\|_{5,J_-}<\infty$. In the basis $Q_n$ we obtain
\[
 \big(\partial_t^2-\partial_t-n(n+1)\big)U_n^{\mathrm Q}
     =F_n^{\mathrm Q}-\chi_0 U_n^{\mathrm Q} .
\]
The substitution $U_n^{\mathrm Q}=e^{t/2}V_n^{\mathrm Q}$ reduces the operator
on the left to $\partial_t^2-\tau_n^2$ on $V_n^{\mathrm Q}$, where
$\tau_n=n+1/2$. For $t\le r$ the Dirichlet Green kernel for
the operator on $U_n^{\mathrm Q}$ is
\[
 G_n(t,r)=-e^{(t-r)/2}
 \frac{\sinh(\tau_n(t+T))\sinh(-\tau_n r)}
      {\tau_n\sinh(\tau_n T)} .
\]
For $r<t$, replace the numerator in the fraction by
$\sinh(\tau_n(r+T))\sinh(-\tau_n t)$ and leave $e^{(t-r)/2}$ unchanged. The multiplier for the left boundary
value with zero right boundary value is
\[
 B_{-,n}(t)=e^{(t+T)/2}
        \frac{\sinh(-\tau_n t)}{\sinh(\tau_n T)} .
\]
Expansion of the hyperbolic functions gives
\begin{align*}
 |G_n(t,r)|+(1+n)^{-1}|\partial_t G_n(t,r)|
   &\le C_T (1+n)^{-1} e^{-n|t-r|},\\
 |B_{-,n}(t)|+(1+n)^{-1}|B_{-,n}'(t)|
   &\le C_T e^{-n(t+T)} .
\end{align*}
In the first inequality either one-sided derivative may be used at
$t=r$. The exponential factors absorb the weights since
$\mu(t)-\mu(r)\le |t-r|$ and $\mu(-T)=1$. Let $G$ be the
integral operator with kernels $G_n$ and let $B_-$ be the operator
with multipliers $B_{-,n}$. Then
\[
 \|G F\|_{\mathcal Y(J_-)}\le C_T\|F\|_{5,J_-},\qquad
 \|B_- d_T\|_{\mathcal Y(J_-)}\le C_T\|d_T\|_{6,1}
\]
by \eqref{eq:mixed-legendre}. If $U$ is supported in degrees
$n\ge N$, so is $\chi_0 U$, since $\chi_0$ depends only on $t$. Then
\[
 \|G(\chi_0 U)\|_{\mathcal Y(J_-)}
 \le C_T\|\chi_0 U\|_{5,J_-}
 \le\frac{C_T'\|\chi_0\|_\infty}{1+N}\|U\|_{\mathcal Y(J_-)} .
\]
Here the factor $(1+N)^{-1}$ follows by comparing orders five and
six in \eqref{eq:mixed-legendre}, in the Legendre basis.
For large $N$ a Neumann series thus solves the high degrees of
$U=B_-d_T+G(F-\chi_0 U)$.
In each of the finitely many remaining degrees solve the initial
value problem with data $(d_T)_n^{\mathrm Q}$ and zero derivative at $-T$.
To enforce $U_n^{\mathrm Q}(0)=0$, add a multiple of the homogeneous
solution with data $(0,1)$ at $-T$. By the choice of $T$, the homogeneous
solution with data $(0,1)$ at $-T$ is nonzero at $t=0$, so the required
multiple is uniquely determined. Variation of constants on this fixed
interval bounds the corrected solution and its derivative by
$C_{n,T}\big(|(d_T)_n^{\mathrm Q}|+\sup_{J_-}|F_n^{\mathrm Q}|\big)$.
The weights for the finitely many degrees are bounded above and
below. This gives, with $\chi_0$ included, the estimate
\[
 \|U\|_{\mathcal Y(J_-)}
 \le C_T\big(\|d_T\|_{6,1}+\|F\|_{5,J_-}\big).
\]
Write $\mathcal U_0(d_T,F)$ for this solution. Restoring the
terms that depend on the deformation gives
\[
 U=\mathcal U_0(d_T,0)+\mathcal U_0(0,\mathcal P_s U).
\]
By \eqref{eq:small-meridian} the second term defines an operator
on $\mathcal Y(J_-)$ of norm at most $C_T'\|s\|_{\mathcal X}$.
A second Neumann series gives a unique solution in this space
and $C^1$ dependence on $(s,f)$.

We identify this solution with the physical field by uniqueness
in the energy space. For the constructed solution,
\eqref{eq:spatial-strip} gives $U_{tt}$ in order four. Evenness
and analyticity in $\cos\theta$ give a $C^2$ spatial field
satisfying the equation at the poles by continuity. For the
physical solution, the Dirichlet data $-I_f|_{\partial O_s}$
of the scattered field are in $C^{1,\alpha}(\partial O_s)$ for
$0<\alpha<1$. By \cite[Theorem~3.13]{ck} the scattered field
is $C^{1,\alpha}$ up to $\partial O_s$. Thus the total field
has finite energy on the auxiliary shell.

Let $D=\{\mathbf x\in\R^3:b<|\mathbf x|<r_T\}$ and $D_s=\Psi_s(D)$.
Both fields solve the Helmholtz equation in $D_s$ and have the
same traces in the shell coordinates, $d_T$ at $t=-T$ and zero at
$t=0$. Their difference $V$ therefore belongs to $H^1_0(D_s)$ and
solves $-\Delta V=V$ weakly there.

For fixed $T$, $\Psi_s\to\operatorname{Id}$ in $C^1(\overline D)$,
so $\det D\Psi_s\to1$ and $(D\Psi_s)^{-1}\to\operatorname{Id}$
uniformly on $\overline D$. A change of variables gives
\[
 \frac{\int_{D_s}|\nabla(v\circ\Psi_s^{-1})|^2}
      {\int_{D_s}|v\circ\Psi_s^{-1}|^2}
 =(1+o(1))\frac{\int_D|\nabla v|^2}{\int_D|v|^2}
 \qquad (s\to0)
\]
uniformly for $0\ne v\in H^1_0(D)$. Since pullback by $\Psi_s$
is an isomorphism from $H^1_0(D_s)$ onto $H^1_0(D)$, the
min--max principle \cite{ck} gives
$\lambda_j(D_s)=(1+o(1))\lambda_j(D)$ uniformly in~$j$.
By the choice of $T$, no $\lambda_j(D)$ equals one. Since
$\lambda_j(D)\to\infty$, we have $\inf_j\left|1-1/\lambda_j(D)\right|>0$.
Hence one remains outside the Dirichlet spectrum of $D_s$ for
small~$s$, so $V=0$.
Evaluation of $U_t$ at $t=0$ is bounded from $\mathcal Y(J_-)$
to $X_{5,\sigma+L}$ because $\mu(0)=\sigma+L$.
\end{proof}

The flux through a sphere involves the spherical mean $\Pi_0$.
The conformal constraint in \eqref{eq:spatial-shape}
uses the meridian mean $\langle\cdot\rangle$. To isolate the
scalar equation determined by the flux, regard the trace space
$X=X_{6,\sigma}$ as a real Banach space and set
\begin{equation}\label{eq:flux-projection}
 \ell(w)=2\im\Pi_0(\overline{G_a}\,w),\qquad
 X_0=\ker\ell,\qquad
 \Pi w=w-\frac{\ell(w)}{\ell(\ii G_a)}\,\ii G_a .
\end{equation}
Since $\ell(\ii G_a)=\int_0^\pi |G_a|^2\sin\theta\dd\theta>0$,
$\Pi$ is a bounded real linear projection onto $X_0$.

\begin{proposition}\label{prop:spatial-trace}
For $(s,f)$ near $(0,f_*)$ in $\mathcal X\times\mathcal A_B$ the
exterior total field $I_f+S_{O_s}(I_f)$ near $\partial O_s$ extends
as a Helmholtz solution into $O_s\setminus\overline K_s$.
In meridian coordinates denote the continued field by $U$ and set
\begin{equation}\label{eq:trace-map}
 \mathcal F(s,f)=\Pi U(\cdot,L).
\end{equation}
The map $\mathcal F$ is $C^1$ into $X_0$ and
$\mathcal F(0,f_*)=0$. If $\mathcal F(s,f)=0$, then
\[
 S_{K_s}(I_f)=S_{O_s}(I_f)\qquad\text{in }\Omega_{O_s}.
\]
\end{proposition}

\begin{proof}
By \cref{lem:outer-trace} the physical field gives the Cauchy data
$U(0)=0$ and $U_t(0)=d_b\in X_{5,\sigma+L}$. On $J_+=[0,L]$
the width decreases from $\sigma+L$ to $\sigma$. Let $K(t)$
act diagonally on $Q_n$ with multipliers $K_n(t)$ solving the
homogeneous radial equation without $\chi_0$ with initial data
$(0,1)$. With $\tau_n=n+1/2$, we have
\[
 K_n(t-r)=e^{(t-r)/2}
   \frac{\sinh(\tau_n(t-r))}{\tau_n},\qquad 0\le r\le t\le L .
\]
Variation of constants gives
\begin{equation}\label{eq:spatial-volterra}
 U(t)=K(t)d_b+
       \int_0^t K(t-r)\big(\mathcal P_s U-\chi_0 U\big)(r)\dd r .
\end{equation}
Absorbing the factor $e^{t-r}\le e^L$ into
$C_L$, we obtain in each degree
\[
 |K_n(t-r)|+(1+n)^{-1}|K_n'(t-r)|
     \le C_L (1+n)^{-1} e^{n(t-r)} .
\]
The growth $e^{n(t-r)}$ cancels exactly with the weight ratio
$e^{n(\mu(t)-\mu(r))}$. At $r=0$ the kernel bounds and the weight ratio
give $\|K(\cdot)d_b\|_{\mathcal Y(J_+)}\le C_L\|d_b\|_{5,\sigma+L}$.
Denote the integral operator in \eqref{eq:spatial-volterra} by $\mathcal
V_s$. When we differentiate the integral once in $t$, the term from the
upper limit vanishes because $K_n(0)=0$. Taking the supremum
up to $t$ in each weighted coefficient and then summing gives
\[
 \|\mathcal V_s U\|_{\mathcal Y([0,t])}
 \le C\int_0^t\|U\|_{\mathcal Y([0,r])}\dd r .
\]
Indeed, the bounds on $K_n$ and $K_n'$ reduce the estimate to the norm
$\|\mathcal P_s U-\chi_0 U\|_{5,[0,r]}$. For the first term we use
\eqref{eq:small-meridian}. For the second we use $\|\chi_0
U\|_{5,[0,r]}\le\|\chi_0\|_\infty\|U\|_{6,[0,r]}$.
Iteration gives $\|\mathcal V_s^j\|\le (CL)^j/j!$.
Thus $\operatorname{Id}-\mathcal V_s$ is invertible and its inverse depends $C^1$
on $s$. This proves continuation in $\mathcal Y(J_+)$ with $C^1$
dependence on $(s,f)$.

The traces of $U,U_t$ agree on the two sides of $t=0$. Their
angular derivatives therefore agree there, and
\eqref{eq:spatial-strip} gives equality of $U_{tt}$ as well.
The continued field solves the Helmholtz equation across the
outer surface. At $(0,f_*)$ it equals $u_*$ by uniqueness in
\eqref{eq:spatial-volterra}. In particular $U(\cdot,L)=0$ at
that point and $\mathcal F(0,f_*)=0$.

To recover the scalar equation omitted by $\Pi$, multiply
\eqref{eq:meridian-div} by $\overline U$, integrate in $\theta$
and take imaginary parts. The endpoint terms vanish since
$\rho=0$ at both poles and the first derivatives are bounded.
Thus
\[
 \frac{\mathrm d}{\mathrm dt}
 \im\int_0^\pi \rho\,\overline U U_t\dd\theta=0 .
\]
Since $t$ increases inwards, the outward flux is $-2\pi\im\int_0^\pi
\rho\,\overline U U_t\dd\theta$. It vanishes at $t=0$ because $U(0)=0$,
and hence also at $t=L$. If $\Pi U(L)=0$, write $U(L)=c\,\ii G_a$ with $c\in\R$.
We obtain
\[
 0=c\,\im\int_0^\pi \rho(\theta,L)
                  \overline{\ii G_a}\,U_t(\theta,L)\dd\theta .
\]
At the reference shell $U_t(L)=-G_a$ and $\rho(\theta,L)=a\sin\theta$,
so the factor of $c$ is $a\int_0^\pi |G_a|^2\sin\theta\dd\theta>0$.
It stays positive by continuity for $(s,f)$ near $(0,f_*)$.
Hence $c=0$.

Subtracting $I_f$ from the continued field in
$O_s\setminus\overline K_s$ gives a solution that joins
$S_{O_s}(I_f)$ across $\partial O_s$. The resulting outgoing
field in $\Omega_{K_s}$ has trace $-I_f$ on $\partial K_s$, so
it equals $S_{K_s}(I_f)$ by exterior uniqueness.
\end{proof}

\subsection{A right inverse and the matching equations}\label{sec:spatial-inverse}

At the reference shell, variations of the incident field in degrees
zero and six leave the linearized inner trace unchanged. In every other
degree, a variation of the incident field affects only the trace
coefficient of the same degree. We use such variations in finitely many low
degrees. At high degrees we vary the two surfaces. Eliminating
the inner displacement leaves one real equation in which
multiplication by $Y=P_6(\cos\theta)$ and radial continuation
occur in opposite orders. In the $Q_n$ basis, the leading part of the
resulting operator raises the degree by at most six. Its shift from $n$ to
$n+6$ has a constant nonzero coefficient and is invertible between the
corresponding high-degree subspaces.

Write $Y$ also for multiplication by $P_6$. Denote the partial
derivatives of $\mathcal F$ at $(0,f_*)$ with respect to the
shape and the axial trace of the incident field by $F_s^0,F_f^0$,
respectively.

\begin{proposition}\label{prop:right-inverse}
For all sufficiently large $\sigma$ satisfying the nonresonance
condition of Section~\ref{sec:spatial-trace}, there are a finite-dimensional
real subspace $\mathcal V\subset\mathcal A_B$ of entire functions
and bounded real linear operators
\[
 \mathcal S:X_0\to\mathcal X,\qquad
 \mathcal C:X_0\to\mathcal V,\qquad
 F_s^0\mathcal S+F_f^0\mathcal C=\operatorname{Id}_{X_0}.
\]
The space $\mathcal V$ is spanned over $\R$ by finitely many
$j_n(z),\ii j_n(z)$ with $n\ne0,6$.
\end{proposition}

\begin{proof}
We first differentiate the inner trace before applying $\Pi$.
Although the changes in logarithmic radius have the same
meridian mean, the formula for the derivative will extend to
independent means. We impose the constraint when solving for
the low degrees.

By \eqref{eq:meridian}, a direction $(\xi,\eta)\in\mathcal X$ gives
radial velocities $bE\xi$ and $a\eta$ at the outer and inner
spheres. The tangential velocities make no contribution to
the trace derivative, since $u_*$ vanishes identically on each
sphere.

For the reference incident field $I_*$ in \eqref{eq:shell-wave},
let $u_s$ denote the continued
total field. Write $\dot U$ for the derivative of $u_s\circ\Psi_s$
at $s=0$ in the given direction and $\dot\Psi$ for the corresponding
coordinate velocity. The derivative at fixed physical points is
\[
 \dot u=\dot U-\dot\Psi\cdot\nabla u_* .
\]
Since $\Psi_0=\operatorname{Id}$, the reference coordinates
are physical coordinates. On compact subsets of $a<r<r_T$
composition with $\Psi_s^{-1}$ gives this derivative uniformly,
including across $r=b$. Indeed, $U(\cdot,0)=0$ for all $s$, so both traces of $\dot U$ vanish.
The spatial gradients of $u_*$ agree across $r=b$ by the matching
of Cauchy data in the proof of \cref{prop:spatial-trace}. Differentiating the Helmholtz
equation against compactly supported test functions shows that
$\dot u$ satisfies the homogeneous equation in distributions.
Interior elliptic regularity makes $\dot u$ smooth across $r=b$.
At $r=a$ the trace from $r>a$ exists since both terms extend
continuously to $t=L$.

In $r>b$ the differentiated combined potential gives the same
derivative near $b$ and extends it to an outgoing field. At $b$
the derivative of the moving trace is zero, so by \eqref{eq:shell-normal}
\[
 \dot u(b,\cdot)=-b E\xi\,\partial_r u_*(b,\cdot)=-G_b E\xi .
\]
In degree $n$ the outgoing radial factor is $h_n(r)/h_n(b)$.
In every degree, including $n=0,6$, the value and radial derivative
at $b$ determine the continuation down to $a$ by uniqueness for
the radial initial value problem. The multiplier from $b$ to $a$
is therefore $D_n$, and the series at $a$
converges in $X$ by \eqref{eq:shell-large} since
$G_b E\xi\in X_{6,\sigma+L}$. Adding the motion of the inner
surface, $\dot\Psi\cdot\nabla u_*=G_a\eta$ at $a$, gives the
unprojected trace derivative
\begin{equation}\label{eq:spatial-linear}
 \mathcal L_s(\xi,\eta)=(1+\ii\beta Y)\eta-\mathcal D\big((1+\ii Y)E\xi\big).
\end{equation}
For a variation $c j_n(z)$ of the axis values, $c\in\C$, the
corresponding incident field is $c j_n(r)P_n$. With the surfaces
fixed the scattered part has trace $-c j_n(b)P_n$ at $b$.
Continuation to $a$ and addition of the incident part give
\begin{equation}\label{eq:incident-linear}
 \mathcal L_f(c j_n)=c\big(j_n(a)-D_n j_n(b)\big)P_n .
\end{equation}
Since
\[
 j_n(a)-D_n j_n(b)=
 \frac{\ii}{h_n(b)}
 \big(j_n(a)y_n(b)-y_n(a)j_n(b)\big),
\]
the multiplier vanishes precisely for $n=0,6$ by
\cref{lem:shell}.

Both unprojected trace derivatives take values in $X_0$ for the variations
considered above. In \eqref{eq:incident-linear}
each term with nonzero multiplier is orthogonal to $1,Y$ for
the spherical measure. For \eqref{eq:spatial-linear} allow
arbitrary real $\xi,\eta\in X$. The pairing of $G_a\eta$ with
$G_a$ is real. In the pairing of $\mathcal D(G_b E\xi)$ with
$G_a$ only degrees zero and six contribute, with real multipliers
$D_0,D_6$. Taking the imaginary part gives
\[
 \ell\big(\mathcal D((1+\ii Y)E\xi)\big)
 =(D_0-\beta D_6)\int_0^\pi Y(E\xi)\sin\theta\dd\theta=0 .
\]
Consequently $F_s^0=\mathcal L_s$ on $\mathcal X$, and
$F_f^0$ agrees with \eqref{eq:incident-linear} on each of the
variations $c j_n$.

To eliminate the inner displacement, write
$\mathcal D=\mathcal D_r+\ii\mathcal D_i$, where the
diagonal entries of $\mathcal D_r,\mathcal D_i$ are the real and
imaginary parts of $D_n$. Given $w=w_1+\ii w_2\in X_0$ with
$w_1,w_2$ real, the real part of $\mathcal L_s(\xi,\eta)=w$
determines $\eta$,
\begin{equation}\label{eq:eliminate-eta}
 \eta=w_1+\mathcal D_r E\xi-\mathcal D_i Y E\xi .
\end{equation}
The imaginary part is
$\beta Y\eta-\mathcal D_i E\xi-\mathcal D_r YE\xi=w_2$. Eliminating $\eta$ gives
\begin{equation}\label{eq:shift-equation}
 \begin{aligned}
 \mathcal K\xi&=w_2-\beta Y w_1,\\
 \mathcal K&\coloneqq \beta Y\mathcal D_r E-\beta Y\mathcal D_i YE-\mathcal D_i E-\mathcal D_r YE .
 \end{aligned}
\end{equation}
To compare the two orders of multiplication by $Y$ and radial
continuation, write $YE=E(E^{-1}YE)$. Since $E$ maps
$X_{6,\sigma}$ into $X_{6,\sigma+L}$ and multiplication by $Y$
preserves the latter space, $E^{-1}YE$ is bounded on $X_{6,\sigma}$.
Its entry from degree $n$ to degree $l$ is $e^{L(l-n)}$ times
the corresponding entry of $Y$. Together with \eqref{eq:shell-large}
this gives boundedness of all terms in \eqref{eq:shift-equation}
on $X_{6,\sigma}^{\R}$.

The polynomial $P_6 Q_n$ has degree $n+6$ and parity $(-1)^n$.
Its coefficients below $n-6$ vanish, since pairing against such a
$P_l$ transfers $P_6$ to $P_l$, producing a polynomial of degree
less than $n$. All the entries are bounded independently of $n$
by the multiplication bound in $X_{6,1}$, \eqref{eq:legendre-norm}
and $|l-n|\le6$. In \eqref{eq:legendre-fourier} the highest
positive Fourier coefficients of $P_6,Q_n,Q_{n+6}$ are $\kappa_6,1,1$
for $n>0$, respectively. Hence the coefficient of $Q_{n+6}$ in
$Y Q_n$ is $\kappa_6$, also for $n=0$ because $Q_0=1$.

The top coefficient $\kappa_6$ determines the invertible part of
\eqref{eq:shift-equation} at high degrees. We work with the
weighted sequence norm on the right of \eqref{eq:legendre-norm}.
By \eqref{eq:shell-large} the diagonal entries of
$\mathcal D_r E-e^L\operatorname{Id}$ and $\mathcal D_i E$
tend to zero. Consequently the remainder
\[
 \mathcal K_0=\mathcal K-e^L(\beta Y-E^{-1}YE)
\]
is a finite-band matrix whose entries tend to zero along every
diagonal. Indeed,
\[
 \begin{aligned}
 \mathcal D_r YE&=(\mathcal D_r E)(E^{-1}YE),\\
 Y\mathcal D_i YE&=Y(\mathcal D_i E)(E^{-1}YE).
 \end{aligned}
\]
The second product can raise a degree by twelve. To control it
we fix the width and discard finitely many input degrees. Let
$\mathsf P_{n_0}$ project onto degrees at least $n_0$. For
$\varpi_n=(1+n)^6e^{\sigma n}$ the ratios $\varpi_l/\varpi_n$
with $|l-n|\le12$ are bounded at fixed $\sigma$. Thus
\[
 \|\mathcal K_0 \mathsf P_{n_0}\|
 \le \sup_{n\ge n_0}\sum_{|l-n|\le12}
     \frac{\varpi_l}{\varpi_n}|(\mathcal K_0)_{ln}|
 \longrightarrow0 \quad (n_0\to\infty).
\]

Separate the shift by six degrees from the lower shifts by writing
$e^L(\beta Y-E^{-1}YE)=d_6 \mathsf T_6+\mathcal K_1$, where
\[
 \mathsf T_6 Q_n=Q_{n+6},\qquad d_6=e^L \kappa_6(\beta-e^{6L})\ne0 .
\]
The sign $\beta<0$ ensures that the two contributions to $d_6$
cannot cancel. By parity all shifts in $\mathcal K_1$ are at
most four upwards. Since their coefficients are uniformly bounded
and $\varpi_l/\varpi_n\le5^6 e^{4\sigma}$ for $l\le n+4$, the
column sums give $\|\mathcal K_1\|\le C e^{4\sigma}$ with $C$
independent of $\sigma,n_0$. On degrees $n\ge n_0$, $d_6 \mathsf T_6$ is
bijective onto the space supported in degrees at least $n_0+6$ and
\[
 \|(d_6 \mathsf T_6)^{-1}\|
 =|d_6|^{-1}\sup_{n\ge n_0}\frac{\varpi_n}{\varpi_{n+6}}
 \le |d_6|^{-1}e^{-6\sigma}.
\]
First choose $\sigma$ so large that
$C|d_6|^{-1}e^{-2\sigma}<1/4$, respecting the conditions on $T$
in Section~\ref{sec:spatial-trace}. With this $\sigma$ fixed, choose
$n_0\ge15$ so large that
$|d_6|^{-1}e^{-6\sigma}\|\mathcal K_0 \mathsf P_{n_0}\|<1/4$.
Hence
\[
 \left\|(d_6 \mathsf T_6)^{-1}\mathsf P_{n_0+6}
   (\mathcal K_1+\mathcal K_0)\mathsf P_{n_0}\right\|<\tfrac12 .
\]
A Neumann series now gives a bounded real inverse for
\[
 \mathsf P_{n_0+6}\mathcal K:
 \mathsf P_{n_0}X_{6,\sigma}^{\R}\ \longrightarrow\
 \mathsf P_{n_0+6}X_{6,\sigma}^{\R}.
\]
Applying this inverse to $\mathsf P_{n_0+6}(w_2-\beta Yw_1)$
gives $\xi$ with no terms below degree $n_0$.
Equation~\eqref{eq:eliminate-eta} then determines $\eta$. The resulting $\xi,\eta$ depend linearly
and continuously on $w$. The real equation now holds in every
degree, and the imaginary equation holds from $n_0+6$ onwards.

Writing $r=w_2-\beta Yw_1-\mathcal K\xi$, we have
\[
 w-\mathcal L_s(\xi,\eta)=\ii r,\qquad
 \deg r<n_0+6,\qquad
 \int_0^\pi r\sin\theta\dd\theta=0 .
\]
Indeed $r$ is a real polynomial in $\cos\theta$ by the projection above.
Since $r$ is real and $G_a=1+\ii\beta Y$, \eqref{eq:flux-projection} gives
$\ell(\ii r)=2\Pi_0 r=\int_0^\pi r\sin\theta\dd\theta$. This integral
vanishes because $w\in X_0$ and $\ell(\mathcal L_s(\xi,\eta))=0$ even for
independent meridian means.

The incident field cannot correct the residual at degree six,
since its multiplier in \eqref{eq:incident-linear} vanishes.
We must also impose the equality of meridian means in
\eqref{eq:spatial-shape}. The polynomial $Y P_{12}$ has a
nonzero coefficient of degree six, whereas $Y P_{14}$ has no
terms of degree at most six. We first cancel the degree-six residual and then match
the meridian means. This changes the real part of the residual
only in degrees twelve and fourteen, where we can compensate
by varying the incident field.

In the Legendre basis $(P_n)_{n\ge0}$, add $\eta_c=A_{12}P_{12}+A_{14}P_{14}$ to $\eta$, where
\begin{align*}
 A_{12}&=\frac{r_6^{\mathrm L}}{\beta(P_6 P_{12})_6^{\mathrm L}},\\
 A_{14}&=\frac{\langle E\xi\rangle-\langle\eta\rangle-
                      A_{12}\langle P_{12}\rangle}{\langle P_{14}\rangle}.
\end{align*}
Since $\beta<0$, it remains to verify that $(P_6 P_{12})_6^{\mathrm L}$
and $\langle P_{14}\rangle$ are nonzero. By \eqref{eq:legendre-fourier},
the highest Fourier coefficient of $P_6^2$ gives $(P_6^2)_{12}^{\mathrm
L}=\kappa_6^2/\kappa_{12}$. We use Legendre orthogonality for the
degree-six projection and the constant Fourier coefficient of $P_{14}$ for
the meridian mean. This gives
\[
 (P_6 P_{12})_6^{\mathrm L}=\frac{13}{2}
     \int_0^\pi P_6^2P_{12}\sin\theta\dd\theta
   =\frac{13\kappa_6^2}{25\kappa_{12}}>0,\qquad
 \langle P_{14}\rangle=\kappa_7^2>0 .
\]
Also $(P_6 P_{14})_6^{\mathrm L}=0$ since $P_6^2$ has degree below $14$.
The choice of $A_{14}$ gives $\langle\eta+\eta_c\rangle
=\langle E\xi\rangle$, so the corrected pair lies in $\mathcal X$.
Its residual
\[
 h=\ii r-(1+\ii\beta Y)\eta_c
\]
has no terms of degree zero or six. Indeed, $\eta_c$ is
orthogonal to $1,Y$, and both $r$ and $Y\eta_c$ have zero
spherical mean. The degree-six terms cancel since
$(Y\eta_c)_6^{\mathrm L}=r_6^{\mathrm L}/\beta$. As $n_0\ge15$, we have
$\deg(Y\eta_c)\le20\le n_0+5$. Thus $h$ has degree at most
$n_0+5$ and we can set
\begin{equation}\label{eq:finite-correction}
 \mathcal S w=(\xi,\eta+\eta_c),\qquad
 \mathcal Cw=\sum_{\substack{0\le n\le n_0+5\\ n\ne0,6}}
   \frac{h_n^{\mathrm L}\,j_n(z)}{j_n(a)-D_nj_n(b)} .
\end{equation}
All denominators are nonzero by \eqref{eq:incident-linear}
and \cref{lem:shell}. Each of the finitely many coefficient
functionals is bounded, and every $j_n$ belongs to $\mathcal A_B$.
Take $\mathcal V$ to be the real span of $j_n,\ii j_n$ over the
indices in \eqref{eq:finite-correction}. Then
$F_f^0\mathcal Cw=h$ by \eqref{eq:incident-linear}, while
$F_s^0\mathcal S w=w-h$ by \eqref{eq:spatial-linear}.
This proves the right inverse identity.
\end{proof}

For $d=2$ we fixed the reflector before solving for the incident
field. For $d=3$, however, the right inverse in
\cref{prop:right-inverse} changes finitely many coefficients of the
incident trace together with the two surfaces. We therefore let
the reflector vary with these coefficients. We first solve the
matching equations with the error in the incident field and the
return operator as independent parameters. Substituting their
actual values then gives a finite-dimensional fixed point problem,
which requires only continuous dependence on the coefficients.

Let $N\ge1$ be the number of central pairs. Equip $\mathcal X^N$, $X_0^N$,
$\mathcal A_B^N$, $\mathcal W^N$ and $\mathcal V^N$ with the maximum
norms. Write $\mathbf f_*=(f_*,\ldots,f_*)$ and let
$\mathbf F,\mathbf J,\mathbf S,\mathbf C$ act componentwise by
$\mathcal F,\mathcal J,\mathcal S,\mathcal C$, respectively.
Choose a real basis $v_1,\ldots,v_{m_0}$ of $\mathcal V^N$,
where $m_0=\dim_{\R}\mathcal V^N$, and set
\[
 Q=\left\{\sum_{l=1}^{m_0} t_l v_l:\ |t_l|\le1\right\}.
\]
Let
$\mathcal B(\mathcal W^N,\mathcal A_B^N)$ denote the Banach space
of bounded real linear maps with the operator norm.

\begin{lemma}\label{lem:finite-match}
Given any sufficiently small neighborhood of
$(0,\mathbf f_*)$ in $\mathcal X^N\times\mathcal A_B^N$, there is
$\epsilon>0$ with the following property. Suppose the continuous maps
\[
 \mathcal E:Q\to\mathcal A_B^N,\qquad
 \mathcal R:Q\to\mathcal B(\mathcal W^N,\mathcal A_B^N)
\]
satisfy $\sup_{v\in Q}(\|\mathcal E(v)\|+\|\mathcal R(v)\|)<\epsilon$.
Then there exist $v\in Q$ and $(\mathbf s,\mathbf f)$ in the given
neighborhood satisfying
\begin{equation}\label{eq:finite-match}
 \mathbf F(\mathbf s,\mathbf f)=0,\qquad
 \mathbf f=\mathbf f_*+v+\mathcal E(v)+\mathcal R(v)\mathbf J(\mathbf s,\mathbf f).
\end{equation}
\end{lemma}

\begin{proof}
For a trial correction $v$, $\mathcal E(v)$ is the error in
producing $\mathbf f_*+v$, and $\mathcal R(v)$ accounts for
reflection and direct propagation between centers. We first treat the
trace error and the return operator as independent parameters
\[
 (\mathcal E_0,\mathcal R_0)\in
 \mathcal A_B^N\times\mathcal B(\mathcal W^N,\mathcal A_B^N).
\]
Use the right inverse to parametrize the shapes by $\mathbf S w$
and the correction by $\mathbf Cw$. The full change of trace
$g=\mathbf f-\mathbf f_*$ is a separate unknown. For
$x=(w,g)\in X_0^N\times\mathcal A_B^N$ put
\[
 \mathcal G(x;\mathcal E_0,\mathcal R_0)=
 \begin{pmatrix}
  \mathbf F(\mathbf S w,\mathbf f_*+g)\\
  g-\mathbf Cw-\mathcal E_0-\mathcal R_0\mathbf J(\mathbf S w,\mathbf f_*+g)
 \end{pmatrix}.
\]
By \cref{lem:outer-trace,prop:spatial-trace} and continuity of
the bilinear evaluation $(\mathcal R_0,\mathbf w)\mapsto
\mathcal R_0\mathbf w$, this map is $C^1$ in all variables near
zero with values in $X_0^N\times\mathcal A_B^N$. It satisfies
$\mathcal G(0;0,0)=0$. If $A_1,A_2$ act componentwise by
$F_s^0,F_f^0$, the derivative in $x$ at zero is
\[
 L_0(w,g)=(A_1\mathbf S w+A_2 g,\ g-\mathbf Cw).
\]
For a right-hand side $(r_1,r_2)$, using the second row to eliminate $g$
from the first gives $(A_1\mathbf S+A_2\mathbf C)w+A_2r_2=r_1$. By
\cref{prop:right-inverse}, $A_1\mathbf S+A_2\mathbf C=\operatorname{Id}$
on $X_0^N$. Thus
\[
 L_0(w,g)=(r_1,r_2)
 \quad\Longleftrightarrow\quad
 w=r_1-A_2r_2,\qquad g=r_2+\mathbf Cw .
\]
Thus $L_0$ has a bounded inverse. The implicit function theorem
\cite{deimling} gives a $C^1$
solution $x=(w,g)$ of $\mathcal G=0$ for
$\|\mathcal E_0\|+\|\mathcal R_0\|<\epsilon$, with $x=0$ at
$(\mathcal E_0,\mathcal R_0)=(0,0)$. Since $\mathbf S,\mathbf C$
are bounded and zero lies in the interior of $Q$ relative to
$\mathcal V^N$, we can take $\epsilon$ so small that
$(\mathbf S w,\mathbf f_*+g)$ lies in the prescribed neighborhood
and $\mathbf Cw\in Q$ for every such parameter pair.

Now substitute $(\mathcal E(v),\mathcal R(v))$ for
$(\mathcal E_0,\mathcal R_0)$ and denote the solution by
$(w(v),g(v))$. The uniform bound in the hypothesis makes this
substitution possible throughout $Q$. Continuity of
$\mathcal E,\mathcal R$ gives a continuous map
$v\mapsto\mathbf Cw(v)$ from the compact convex cube $Q$ into
itself. In the chosen basis, Brouwer's theorem
\cite{deimling} gives $v=\mathbf Cw(v)$.
At this fixed point the two rows of $\mathcal G=0$ give
\eqref{eq:finite-match} with $\mathbf s=\mathbf S w(v)$ and
$\mathbf f=\mathbf f_*+g(v)$.
\end{proof}

\section{The three-dimensional construction: the spherical reflector}\label{sec:sphere-dtn}

For each correction $v$ in the cube $Q$ of \cref{lem:finite-match}
we need a reflector that produces the incident traces $\mathbf f_*+v$
up to a small error. Both the error and the return operator
must depend continuously on $v$ and be uniformly small on $Q$.
We construct the reflectors as real analytic radial graphs over
a sphere of radius $R$ centered at $\mathbf z_R=4R\mathbf e_3$.
Write $M_0=B_R(\mathbf z_R)$,
$S_0=S_{M_0}$ and $g_0=g_{M_0}$. For a field $V$ regular near
the origin let $(\mathcal T V)(z)=V(z\mathbf e_3)$. We use the same
notation for the holomorphic continuation of this trace to a
fixed disk $|z|\le B$ when it exists.

The area $4\pi R^2$ compensates for a displacement of order
$R^{-1}$ and the factor $R^{-1}$ from propagation back to the
origin when the phases cancel. A wave from the central pair
has already lost a factor of order $R^{-1}$ on its way to the
sphere. We first analyze the outgoing Dirichlet-to-Neumann
map on the sphere (\cref{lem:sphere-dtn}). This map gives the normal
derivative estimates in \cref{lem:spatial-pressure}. To control the
reflected plane wave on an axial disk, we also need cancellation between
successive degrees in the spherical expansion. This yields a uniform bound
on $\mathcal T S_0(p)$ and a sequence of radii tending to infinity along
which $\mathcal T(p+S_0(p))$ converges in $\mathcal A_B$
(\cref{lem:background-ball}). We then compute
the effect of the deformation (\cref{prop:axial-control}).

\subsection{Scattering by the reference ball}
\label{sec:spherical-symbol}\label{sec:background-ball}

Write $\mathbf y=\mathbf z_R+r\omega$, $\omega\in\Sp^2$.
For a smooth function $f$ on $\Sp^2$ let $w$ be the outgoing
solution of $(\Delta+1)w=0$ in $\Omega_{M_0}$ with
$w(\mathbf z_R+R\omega)=f(\omega)$. The exterior Dirichlet-to-Neumann
map on the reference sphere, pulled back to $\Sp^2$, is
\[
 (\Lambda_R f)(\omega)=\left.\partial_r w(\mathbf z_R+r\omega)\right|_{r=R}.
\]
Throughout this section $\|\cdot\|_2$ denotes the norm in
$L^2(\Sp^2,\dd\omega)$ and $\dd S_{\mathbf y}=R^2\dd\omega$ on the sphere.
Recall $\kappa_j=4^{-j}\binom{2j}{j}$ from \eqref{eq:legendre-fourier}.
For $x>0$, we use the notation below, where the identity in the
first line follows from the finite product formula \cite[(10.1.27)]{as}.
\begin{align}
 A_n(x)&\coloneqq x^2|h_n(x)|^2=\sum_{j=0}^n w_{nj}(x),&
 w_{nj}(x)&\coloneqq \kappa_j\frac{(n+j)!}{(n-j)!}\,x^{-2j},\label{eq:hankel-product}\\
 A_n^\sharp(x)&\coloneqq \sum_{j=0}^n j w_{nj}(x),&
 m_n(x)&\coloneqq A_n^\sharp(x)/A_n(x).\notag
\end{align}
Since $w_{n0}=1$ and all the weights are positive, $A_n\ge1$.
The mean of $j$ under the weights $w_{nj}/A_n$ is $m_n\in[0,n]$.
Thus $A_n'/A_n=-2m_n/x$. Using this identity for the real part
of the logarithmic derivative and the Wronskian in
\eqref{eq:spherical-wronskian} for the imaginary part, we obtain
\begin{equation}\label{eq:hankel-log}
 l_n(x)\coloneqq \frac{h_n'(x)}{h_n(x)}
       =-\frac{1+m_n(x)}{x}+\frac{\ii}{A_n(x)},\qquad
 |l_n(x)|\le1+\frac{1+n}{x}.
\end{equation}
In particular $|h_n(x)|$ decreases with $x$. Set
$L_R=-\Delta_{\Sp^2}/R^2$ and $\lambda_n=n(n+1)/R^2$.
On spherical harmonics of degree $n$, separation of variables
gives the multipliers $l_n(R)$ for $\Lambda_R$ and $\lambda_n$
for $L_R$ \cite{ck}. By \eqref{eq:hankel-log},
$\Lambda_R:H^1(\Sp^2)\to L^2(\Sp^2)$ is bounded for each $R$.

At points of tangential propagation the phase $\psi$ below
satisfies $|\nabla_{\Sp^2}\psi|=1$. We thus need control of the
multipliers as $\lambda_n$ passes through one.

\begin{lemma}\label{lem:sphere-dtn}
Define the continuous function
\[
 d_*(\lambda)=
 \begin{cases}
 \ii\sqrt{1-\lambda},&0\le\lambda\le1,\\
 -\sqrt{\lambda-1},&\lambda>1 .
 \end{cases}
\]
For every finite $C>0$,
\begin{equation}\label{eq:sphere-multiplier}
 \sup_{\lambda_n\le C}|l_n(R)-d_*(\lambda_n)|\longrightarrow0
 \quad (R\to\infty).
\end{equation}
Suppose $\psi\in C^\infty(\Sp^2,\R)$, $\alpha\in C^\infty(\Sp^2,\C)$
and $|\nabla_{\Sp^2}\psi|\le1$. Then
\begin{equation}\label{eq:oscillatory-dtn}
 \|\Lambda_R(\alpha e^{\ii R\psi})
  -e^{\ii R\psi}d_*(|\nabla_{\Sp^2}\psi|^2)\alpha\|_2\longrightarrow0
\end{equation}
uniformly for families of $\psi,\alpha$ bounded in $C^j(\Sp^2)$
for each $j\ge0$.
\end{lemma}

\begin{proof}
It suffices first to determine the limits of $A_n(R)^{-1}$ and
$m_n(R)/R$ in \eqref{eq:hankel-log} along any sequence with
$R\to\infty$ and $\lambda_n\to\lambda<\infty$. Along such a
sequence $n/R\to\sqrt\lambda$. Extend $w_{nj}$ by zero for
$j>n$. For $0\le j<n$,
\begin{equation}\label{eq:hankel-ratio}
 \frac{w_{n,j+1}(R)}{w_{nj}(R)}
 =\frac{2j+1}{2j+2}
     \left(\lambda_n-\frac{j(j+1)}{R^2}\right).
\end{equation}
If $\lambda<1$, these ratios are eventually bounded by some
$\kappa<1$. For each fixed $j$, $w_{nj}(R)\to \kappa_j\lambda^j$,
including the case $\lambda=0$. The bound $w_{nj}(R)\le\kappa^j$ for large
$R$ allows us to sum the limits and keeps $A_n^\sharp(R)$ bounded. The
binomial series then gives $A_n(R)\to(1-\lambda)^{-1/2}$.

If $\lambda=1$, for every fixed $J$ we have
$\liminf_{R\to\infty} A_n(R)\ge\sum_{j=0}^J \kappa_j$.
These sums diverge by the binomial series, so $A_n(R)\to\infty$.
To bound the mean, fix $0<\epsilon<1$. For large $R$ we have
$\lambda_n\le1+\epsilon^2/8$, so the ratios in
\eqref{eq:hankel-ratio} are at most $1-\epsilon^2/8$
for $j\ge\lceil\epsilon R/2\rceil$. Comparison with the weight
at $\lceil\epsilon R/2\rceil$ gives
\[
 0\le\frac{m_n(R)}R
 \le\epsilon+\frac nR\sum_{j\ge\epsilon R}\frac{w_{nj}(R)}{A_n(R)}
 \le\epsilon+\frac{n(n+1)}R
             (1-\epsilon^2/8)^{\epsilon R/2-1}.
\]
Since $n=O(R)$, first letting $R\to\infty$ and then $\epsilon\downarrow0$
gives $m_n(R)/R\to0$.

If $\lambda>1$, put $s_*=\sqrt{\lambda-1}$ and choose
$0<\epsilon<\min(s_*,\sqrt\lambda-s_*)$. On $j\le(s_*-\epsilon/2)R$
the second factor in \eqref{eq:hankel-ratio} exceeds one by a fixed
amount for all large $R$. The first factor tends to one with $j$.
Hence for some integer $J$ and some $\delta>0$,
\[
 \frac{w_{n,j+1}(R)}{w_{nj}(R)}
 \begin{cases}
 \ge 1+\delta,& J\le j\le (s_*-\epsilon/2)R,\\
 \le 1-\delta,& (s_*+\epsilon/2)R\le j<n .
 \end{cases}
\]
The second bound follows directly from the second factor.
Since $w_{nJ}(R)\to \kappa_J\lambda^J>0$, the first bound implies
at least exponential growth of $A_n(R)$. For
$J\le j\le(s_*-\epsilon)R$, comparison with the weight at
$\lfloor(s_*-\epsilon/2)R\rfloor$ gives
$w_{nj}(R)/A_n(R)\le(1+\delta)^{-\epsilon R/2+2}$.
The finitely many terms before $J$ have bounded total weight.
For $j\ge(s_*+\epsilon)R$, comparison with the weight at
$\lceil(s_*+\epsilon/2)R\rceil$ bounds the normalized weights
by $(1-\delta)^{\epsilon R/2-2}$. Since $n=O(R)$, the total
normalized weight outside $|j/R-s_*|<\epsilon$ tends to zero.
It follows that $m_n(R)/R\to s_*$.

In all three cases \eqref{eq:hankel-log} gives
$l_n(R)\to d_*(\lambda)$. Compactness of $[0,C]$ and continuity
of $d_*$ now give \eqref{eq:sphere-multiplier}.

To deduce \eqref{eq:oscillatory-dtn}, put $f_R=\alpha e^{\ii R\psi}$
and $\lambda_\psi=|\nabla_{\Sp^2}\psi|^2$. For $b\in C^\infty(\Sp^2)$ we have
\[
 e^{-\ii R\psi} L_R(e^{\ii R\psi}b)
   = \lambda_\psi b-\frac{\ii}{R}\big(2\nabla_{\Sp^2}\psi\cdot\nabla_{\Sp^2} b+b\Delta_{\Sp^2}\psi\big)
        -\frac{\Delta_{\Sp^2} b}{R^2}.
\]
For each fixed integer $j\ge0$, iteration gives
\begin{equation}\label{eq:angular-powers}
 L_R^j f_R=e^{\ii R\psi}(\lambda_\psi^j\alpha+O_j(R^{-1}))
\end{equation}
uniformly in angle, since only finitely many derivatives are used.
Let $P_>$ be the orthogonal projection onto $\lambda_n>2$. For
fixed $j,l\ge0$,
\[
 \|P_> L_R^j f_R\|_2\le 2^{-l}\|L_R^{j+l} f_R\|_2 .
\]
By \eqref{eq:angular-powers} and $0\le\lambda_\psi\le1$,
\[
 \limsup_{R\to\infty}\sup_{\alpha,\psi}\|P_> L_R^j f_R\|_2
 \le 2^{-l}\sup_\alpha\|\alpha\|_2 .
\]
Taking $R\to\infty$ at fixed $j,l$ and then $l\to\infty$
shows that the tail vanishes for every fixed power. By
\eqref{eq:hankel-log}, $|l_n(R)|\le C(1+\lambda_n)$ for $R\ge1$.
The cases $j=0,1$ therefore give
$\|P_>\Lambda_R f_R\|_2\to0$ as well.

Choose a complex polynomial $P$ approximating $d_*$ within $\epsilon$
on $[0,2]$. By \eqref{eq:sphere-multiplier}, $\|(1-P_>)(\Lambda_R
f_R-P(L_R)f_R)\|_2\le(\epsilon+o(1))\|f_R\|_2$. For this fixed polynomial,
both $P_>\Lambda_R f_R$ and $P_>P(L_R)f_R$ tend to zero in $L^2$.
Finally, by \eqref{eq:angular-powers},
\[
 P(L_R)f_R=e^{\ii R\psi}P(\lambda_\psi)\alpha+o_{L^2}(1).
\]
Replacing $P(\lambda_\psi)$ by $d_*(\lambda_\psi)$ costs at most
$\epsilon\|\alpha\|_2$ in $L^2$. Letting $\epsilon\downarrow0$ proves
\eqref{eq:oscillatory-dtn}, uniformly for the families in the lemma.
\end{proof}

For $\mathcal T S_0(p)$ a direct estimate in \eqref{eq:layer}
gives only $O(R)$. The $o(1)$ error in \eqref{eq:oscillatory-dtn} would contribute
$o(R)$, an estimate that does not imply a uniform bound.
We use cancellation between successive degrees in the spherical
expansion.

\begin{lemma}\label{lem:background-ball}
For each fixed $B>0$,
\[
 \sup_{R\ge R_B}\|\mathcal T S_0(p)\|_{\mathcal A_B}<\infty
\]
for some $R_B$. Along a sequence of radii tending to infinity
$\mathcal T(p+S_0(p))$ converges in $\mathcal A_B$.
\end{lemma}

\begin{proof}
For $z\in[-B,B]$, the point $z\mathbf e_3$ has radius $4R-z$ and polar
cosine $-1$ in spherical coordinates about $\mathbf z_R$. Expansion
\eqref{eq:plane-expansion} and the outgoing radial solution give
\begin{equation}\label{eq:background-series}
 (\mathcal T S_0(p))(z)=-e^{4\ii R}
 \sum_{n\ge0}(2n+1)(-\ii)^n
  \frac{j_n(R)}{h_n(R)}h_n(4R-z).
\end{equation}
The factor $(-\ii)^n$ comes from $\ii^nP_n(-1)$. We estimate
the tail $n>2R$ absolutely and use summation by parts on the
remaining degrees. Both estimates require continuation from
real $z$ to $|z|\le B$. Put
\[
 \psi_n(z)=\frac{h_n(4R-z)}{h_n(4R)},\qquad t_n=1+n/R .
\]
The radial equation in \eqref{eq:spherical-wronskian} gives
\[
 \frac{\mathrm d}{\mathrm d z}
 \begin{pmatrix}\psi_n\\ \psi_n'/t_n\end{pmatrix}
 =
 \begin{pmatrix}
 0&t_n\\
 (n(n+1)/(4R-z)^2-1)/t_n&2/(4R-z)
 \end{pmatrix}
 \begin{pmatrix}\psi_n\\ \psi_n'/t_n\end{pmatrix}.
\]
The initial vector is $(1,-l_n(4R)/t_n)$, uniformly bounded by
\eqref{eq:hankel-log}. The coefficient matrix has norm at most
$C t_n$ for $R>B+1$. Integrating along the segment from $0$ to $z$
and applying Gronwall's inequality gives
\begin{equation}\label{eq:complex-ratio}
 \|\psi_n\|_{\mathcal A_B}\le C e^{C_B t_n}.
\end{equation}

For the tail we use the bound for $J_{n+1/2}$ in \cite{om},
which gives
\[
 |j_n(R)|=\sqrt{\frac{\pi}{2R}}\,|J_{n+1/2}(R)|
 \le\frac{R^n}{(2n+1)!!}\le\left(\frac{eR}{2n}\right)^n
 \qquad(n\ge1),
\]
where $(2n+1)!!\ge 2^n n!\ge (2n/e)^n$. By \eqref{eq:hankel-product}
the ratio $|h_n(4R)/h_n(R)|$ is at most $1/4$. For $n>2R$ it follows
from \eqref{eq:complex-ratio} that the norm of each summand in
\eqref{eq:background-series} is bounded by
$C_B(2n+1)((e/4)e^{C_B/R})^n$. The base tends to $e/4<1$.
Hence the sum over $n>2R$ tends uniformly to zero. For each
sufficiently large $R$ the series defines the continuation to
$|z|\le B$, since it converges uniformly there and agrees with the
scattered field on the real interval.

For the remaining $N_R+1$ terms, $N_R=\lfloor2R\rfloor$,
we estimate the variation of the amplitudes before summing by
parts. For a sequence $b_n$ on an integer interval $[l,m]$ write
\[
 \|b\|_{\mathrm v}=\max_{l\le n\le m}\|b_n\|
                 +\sum_{n=l}^{m-1}\|b_{n+1}-b_n\|.
\]
Here $\|\cdot\|$ denotes either absolute value or the norm of
$\mathcal A_B$. We use the product rule for differences and the
fact that Lipschitz maps preserve bounded variation.

At $x=4R$ the quantities
$A_n(x)$ and $A_n^\sharp(x)$ increase with $n$, by the factorial products
in \eqref{eq:hankel-product}. They are bounded independently of $R$,
since $n(n+1)/x^2\le1/3$ for large $R$ and \eqref{eq:hankel-ratio}
with $R$ replaced by $x$ gives geometric domination. It follows from
\eqref{eq:hankel-log} that $l_n(4R)$ has uniformly bounded variation.

The same holds for $\psi_n$ as a sequence in $\mathcal A_B$.
Indeed the coefficient matrices above are uniformly bounded on the
disk for $n\le N_R$. Their successive differences are $O_B(1/R)$
because $t_{n+1}-t_n=1/R$, $t_n\ge1$, and the change of $n(n+1)$ is
$2(n+1)$. Let $\mathbf Y_n(z)$ denote the vector with components $\psi_n(z)$ and
$\psi_n'(z)/t_n$. The Gronwall argument leading to
\eqref{eq:complex-ratio} bounds both components by $C e^{C_B t_n}$ on
$|z|\le B$. Subtracting
the integral equations along the segment from $0$ to $z$ gives, for
$0\le s\le1$,
\begin{align*}
 |\mathbf Y_{n+1}(sz)-\mathbf Y_n(sz)|
 &\le C_B\left(|l_{n+1}(4R)-l_n(4R)|+R^{-1}\right)\\
 &\quad+C_B\int_0^s |\mathbf Y_{n+1}(tz)-\mathbf Y_n(tz)|\dd t.
\end{align*}
Gronwall's inequality now yields
\[
 \|\psi_{n+1}-\psi_n\|_{\mathcal A_B}
 \le C_B\big(|l_{n+1}(4R)-l_n(4R)|+1/R\big).
\]
Summing in $n$ proves the asserted variation bound.

To separate the two oscillations in \eqref{eq:background-series},
write
\[
 \frac{j_n(R)}{h_n(R)}
   =\frac12\left(1+\frac{\overline{h_n(R)}}{h_n(R)}\right).
\]
The two terms have a common amplitude
\begin{equation}\label{eq:abel-size}
 b_n(z)\coloneqq \frac{2n+1}{4R}\sqrt{A_n(4R)}\,\psi_n(z),\qquad
 \|b\|_{\mathrm v}\le C_B .
\end{equation}
Indeed $|h_n(4R)|=\sqrt{A_n(4R)}/(4R)$, and $(2n+1)/(4R)$
is bounded and increasing on this interval. The part of
\eqref{eq:background-series} with $n\le N_R$ is
$-\tfrac12 e^{4\ii R}\sum_{n=0}^{N_R}b_n(\chi_{1,n}+\chi_{2,n})$,
where the factors of modulus one are
\[
 \chi_{1,n}=(-\ii)^n h_n(4R)/|h_n(4R)|,\qquad
 \chi_{2,n}=\chi_{1,n}\,\overline{h_n(R)}/h_n(R).
\]

To sum by parts, we need the phase increments of $\chi_{1,n}$ and
$\chi_{2,n}$. The derivative recurrence for spherical Hankel functions
\cite{om} and \eqref{eq:hankel-log} give
\[
 \frac{h_{n+1}(x)}{h_n(x)}
  =\frac n x-l_n(x)=\frac{n+1+m_n(x)}x-\frac{\ii}{A_n(x)} .
\]
Its argument is $-\pi/2+\delta_n(x)$ with
\[
 \delta_n(x)=\arctan u_n(x),\qquad
 u_n(x)=\frac{(n+1)A_n(x)+A_n^\sharp(x)}{x}.
\]
Thus $\chi_{j,n+1}=e^{\ii\gamma_{j,n}}\chi_{j,n}$, with
\begin{equation}\label{eq:abel-increments}
 \gamma_{1,n}=-\pi+\delta_n(4R),\qquad
 \gamma_{2,n}=\delta_n(4R)-2\delta_n(R).
\end{equation}
In the sum defining $u_n(x)$ the terms increase with $n$ and
decrease with $x$. Thus $\delta_n(x)\in(0,\pi/2)$ has the same
monotonicity, and both phase increments have uniformly bounded
variation. The first lies in $(-\pi,-\pi/2)$. The second belongs
to $(-\pi,0)$ and satisfies
$|\gamma_{2,n}|\ge\delta_n(R)\ge\arctan((n+1)/R)$.

For a phase $\chi$ with increments $\gamma$, set
$c_n^*=b_n/(e^{\ii\gamma_n}-1)$. On an integer interval $[l,m]$,
\begin{equation}\label{eq:abel-bound}
 \sum_{n=l}^m b_n\chi_n
 = c_m^*\chi_{m+1}-c_l^*\chi_l+
            \sum_{n=l+1}^m(c_{n-1}^*-c_n^*)\chi_n .
\end{equation}
The norm of the sum is at most $2\|c^*\|_{\mathrm v}$. For $\chi_{1,n}$
the denominator stays uniformly away from zero on $0\le n\le N_R$, as it
does for $\chi_{2,n}$ on $R/2<n\le N_R$. The bounded variation of the increments and
\eqref{eq:abel-size} thus give a uniform bound.

For the second phase on $0\le n\le R/2$, the denominator
tends to zero at each fixed $n$. The amplitude contains the
same small factor $p_n=(n+1)/R$. Indeed,
\[
 \frac{b_n}{p_n}=\frac{2n+1}{4(n+1)}\sqrt{A_n(4R)}\,\psi_n
\]
has bounded variation by the estimates above. For $x=R$ and $4R$
the ratio bound $n(n+1)/x^2\le1/3$ holds in this range for large $R$.
Thus $A_n(x),A_n^\sharp(x)$ are bounded increasing sequences and
\[
 \frac{u_n(x)}{p_n}=\frac R x
   \left(A_n(x)+\frac{A_n^\sharp(x)}{n+1}\right)
\]
has bounded variation. The function $\arctan(t)/t$ extends
smoothly through zero, so $\delta_n(x)/p_n$ has bounded
variation on this range. The same holds for $\gamma_{2,n}/p_n$,
whose modulus is at least $\arctan(p_n)/p_n$ and hence bounded
away from zero since $0<p_n\le1$ for $0\le n\le R/2$ and large $R$.
Since $(e^{\ii t}-1)/t$ extends to a smooth
nonvanishing function on $[-\pi,0]$, the quotient
\[
 \frac{b_n}{e^{\ii\gamma_{2,n}}-1}
  =\frac{b_n}{p_n}\,
     \frac{p_n}{\gamma_{2,n}}\,
     \frac{\gamma_{2,n}}{e^{\ii\gamma_{2,n}}-1}
\]
has uniformly bounded variation in $\mathcal A_B$.
Equation \eqref{eq:abel-bound} now gives a uniform bound also on this
last interval, including $n=0$. Adding the tail proves the first
assertion.

For the second assertion, Cauchy's estimate on $|z|\le B+1$ bounds the
derivatives uniformly on $|z|\le B$. By Arzel\`a--Ascoli there is a
sequence of radii tending to infinity along which $\mathcal T S_0(p)$
converges uniformly on the smaller disk. The limit is holomorphic in the
interior, so adding $e^{\ii z}$ gives convergence of $\mathcal
T(p+S_0(p))$ in $\mathcal A_B$ along the same sequence.
\end{proof}

\subsection{Control of the axial trace by a radial deformation}
\label{sec:axial-control}

\begin{figure}[!htb]
\centering
\begin{tikzpicture}[x=1.95cm,y=1.95cm,>=Stealth,font=\small]
\definecolor{edge}{RGB}{30,61,94}
\definecolor{wave}{RGB}{0,94,91}
\definecolor{soft}{RGB}{218,231,243}
\coordinate (A) at (0,0);
\coordinate (C) at (4,0);
\coordinate (Y) at (3.2,-.6);
\coordinate (T) at (3.75,.96824584);
\draw[edge,fill=soft,line width=.7pt] (C) circle[radius=1];
\draw[edge!65,densely dashed,->] (A)--(5.35,0) node[right,edge] {$\mathbf e_3$};
\draw[edge!65,densely dashed] (4,-1)--(4,1);
\draw[edge!85,dashed,line width=.6pt] (A)--(T);
\draw[edge!85,dashed,line width=.6pt] (C)--(T);
\draw[wave,line width=1.7pt] (T) arc[start angle=104.477512,
  end angle=255.522488,radius=1];
\draw[edge,->,line width=.85pt] (0,-.6)--(Y)
  node[midway,below=2pt] {incident phase $y_3$};
\draw[wave,->,line width=.85pt] (Y)--(A);
\node[wave,rotate=-10.62] at (2.19,-.245) {$|\mathbf y|=R\Psi$};
\draw[edge,->,line width=.7pt] (C)--(Y);
\node[edge] at (3.69,-.51) {$R\omega$};
\node[edge] at (4.45,.39) {$M_0$};
\fill[edge] (A) circle (1.35pt) node[left=2pt] {$0$};
\fill[edge] (C) circle (1.35pt) node[above right=1pt] {$\mathbf z_R$};
\fill[edge] (Y) circle (1.4pt) node[below left=1pt] {$\mathbf y$};
\fill[wave] (T) circle (1.35pt) node[above left=1pt] {$q=0$};
\fill[wave] (3.75,-.96824584) circle (1.35pt);
\end{tikzpicture}
\caption{Meridian section of the reference ball $M_0$. The thick arc
marks the cap $x<-1/4$. At $q=0$ the ray from the origin is
tangent to the sphere.}
\label{fig:cap}
\end{figure}
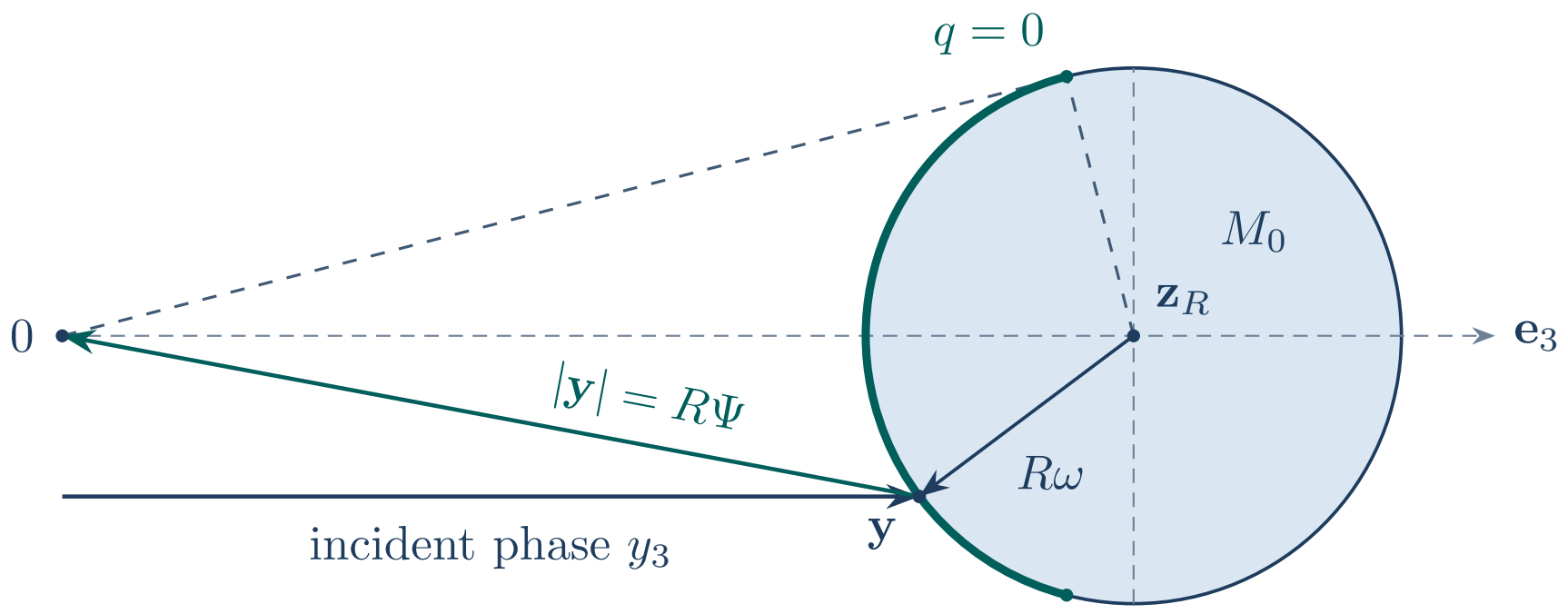

The change in the reflected field depends on the normal
derivatives of three total fields on the reference sphere. We
take arbitrary fixed radii $b_0,B>0$ in \eqref{eq:spatial-radiation}
and $\mathcal A_B$. For $\omega\in\Sp^2$ put $x=\omega_3$ and set
\begin{equation}\label{eq:ball-phase}
 \begin{aligned}
 \Psi(x)&=\sqrt{17+8x}, &q(x)&=\frac{1+4x}{\Psi(x)},\\
 \phi(x)&=4+x+\Psi(x), &\tau(x)&=-\frac{4+x}{\Psi(x)} .
 \end{aligned}
\end{equation}
On the sphere $\mathbf y=\mathbf z_R+R\omega$ we have $|\mathbf y|=R\Psi$ and
$\hat{\mathbf y}=\mathbf y/|\mathbf y|=(4\mathbf e_3+\omega)/\Psi$. Thus $q=\omega\cdot\hat{\mathbf y}$
and $\tau=-\mathbf e_3\cdot\hat{\mathbf y}$. The phase $R\phi=y_3+|\mathbf y|$ adds the
incident phase to the distance back to the origin, as illustrated
in \cref{fig:cap}. For $a\in\R$ write $a_-=\min(a,0)$.

Besides $p$, we use the point source $\Phi_z(\mathbf y)=\Phi(\mathbf y-z\mathbf e_3)$
for $|z|\le B$ and the outgoing field $W_w$ in
\eqref{eq:spatial-radiation} for $w\in\mathcal W$. For real $z$ the point source
will let us evaluate the change in the scattered field at
$z\mathbf e_3$ by Green's identity. For complex
$z$ we take the square root of $(\mathbf y-z\mathbf e_3)\cdot(\mathbf y-z\mathbf e_3)$ with
positive real part, using the bilinear dot product. This branch
is well defined near $\overline M_0$ for large $R$, since the
real axial separation from the ball is at least $3R-B$ and
the imaginary part of the source has length at most $B$.
The far-field pattern of $W_w$ is
\begin{equation}\label{eq:spatial-amplitude}
 W_w^\infty(\hat{\mathbf x})=\frac{1}{4\pi}\int_{\partial B_{b_0}}
 e^{-\ii\hat{\mathbf x}\cdot \mathbf y}\big(-\ii\hat{\mathbf x}\cdot\nu_{\mathbf y}\, w_0(\mathbf y/b_0)
                             -w_1(\mathbf y/b_0)\big)\dd S_{\mathbf y},\quad
 \hat{\mathbf x}\in\Sp^2 .
\end{equation}
Differentiation under the integral gives
$\|W_w^\infty\|_{C^j(\Sp^2)}\le C_{j,b_0}\|w\|_{\mathcal W}$ for every $j\ge0$.
We evaluate $g_0(V)$ at $\mathbf z_R+R\omega$ and regard it as a function
of $\omega$. The hemisphere $x<0$ faces the incoming plane wave, while the
cap $q<0$ faces the origin.

\begin{lemma}\label{lem:spatial-pressure}
Uniformly for $|z|\le B$ and $\|w\|_{\mathcal W}\le1$, as $R\to\infty$,
\begin{align}
 g_0(p)&=2\ii x_- e^{\ii R(4+x)}+o_{L^2}(1),\label{eq:primary-pressure}\\
 Rg_0(\Phi_z)&=2\ii q_- e^{\ii R\Psi}
              \frac{e^{\ii\tau z}}{4\pi\Psi}+o_{L^2}(1),\label{eq:point-pressure}\\
 Rg_0(W_w)&=2\ii q_- e^{\ii R\Psi}
              \frac{W_w^\infty(\hat{\mathbf y})}{\Psi}+o_{L^2}(1).
              \label{eq:secondary-pressure}
\end{align}
In particular
\begin{equation}\label{eq:ball-return}
 \sup_{\|w\|_{\mathcal W}\le1}
       \|\mathcal T S_0(W_w)\|_{\mathcal A_B}\longrightarrow0 .
\end{equation}
\end{lemma}

\begin{proof}
Since $S_0(V)$ has trace $-V$ on $\partial M_0$, we have
$g_0(V)=\partial_r V-\Lambda_R V$, with $V$ and $\partial_r V$
on the right evaluated at $\mathbf z_R+R\omega$. For $p$ the phase $4+x$
has squared tangential gradient $1-x^2$ and $\partial_r p=\ii x p$.
Thus \eqref{eq:oscillatory-dtn} gives
$g_0(p)=\ii(x-|x|)p+o_{L^2}(1)=2\ii x_-p+o_{L^2}(1)$.

For a bounded real source $\mathbf y'$ or $\mathbf y'=z\mathbf e_3$, the complex distance
at $\mathbf y=\mathbf z_R+R\omega$ has expansion
\[
 \sqrt{(\mathbf y-\mathbf y')\cdot(\mathbf y-\mathbf y')}=R\Psi-\hat{\mathbf y}\cdot \mathbf y'+O(R^{-1}).
\]
The remainder and its derivatives of every fixed order in $\omega$
and $\mathbf y'$ obey this bound uniformly on the given compact source sets.
Indeed the root is $R$ times the square root of
$\Psi^2-2(4\mathbf e_3+\omega)\cdot \mathbf y'/R+\mathbf y'\cdot \mathbf y'/R^2$, and $\Psi\ge3$.
The radial derivative of the distance is $q+O(R^{-1})$ with the
same angular estimates. Thus, for $V=\Phi_z$ or $V=W_w$,
\begin{align*}
 R V &= e^{\ii R\Psi}\big(\alpha_V+O(R^{-1})\big),\\
 R\partial_r V &= e^{\ii R\Psi}\big(\ii q\alpha_V+O(R^{-1})\big),\\
 \alpha_{\Phi_z}&=\frac{e^{\ii\tau z}}{4\pi\Psi},\qquad
 \alpha_{W_w}=\frac{W_w^\infty(\hat{\mathbf y})}{\Psi}.
\end{align*}
Indeed, for the double layer in \eqref{eq:spatial-radiation},
differentiation of $e^{-\ii\hat{\mathbf y}\cdot \mathbf y'}$ in the source normal
contributes the factor $-\ii\hat{\mathbf y}\cdot\nu_{\mathbf y'}$ in
\eqref{eq:spatial-amplitude}. Once we factor out $e^{\ii R\Psi}$, the
remainders in the expansions of $RV$ and $R\partial_r V$ are $O(R^{-1})$
in each fixed $C^j$ norm.
Thus \cref{lem:sphere-dtn} applies to the entire amplitude of
$RV$, including the remainder, uniformly in $z$ and $w$.
Since
\[
 |\nabla_{\Sp^2}\Psi|^2=\frac{16(1-x^2)}{\Psi^2}=1-q^2 ,
\]
the leading normal factor after subtraction is
$\ii(q-|q|)=2\ii q_-$. This gives \eqref{eq:point-pressure}
and \eqref{eq:secondary-pressure}.

By \eqref{eq:layer} and analytic continuation in $z$,
\[
 (\mathcal T S_0(W_w))(z)
       =-\int_{\Sp^2}(R\Phi_z(\mathbf y))(R g_0(W_w)(\omega))\dd\omega .
\]
The expansion of $R\Phi_z$ and \eqref{eq:secondary-pressure} give,
by Cauchy--Schwarz,
\[
 (\mathcal T S_0(W_w))(z)
 =-\frac{\ii}{2\pi}\int_{\Sp^2} e^{2\ii R\Psi(x)}
     \frac{q_-(x)e^{\ii\tau(x)z}W_w^\infty(\hat{\mathbf y})}{\Psi(x)^2}
        \dd\omega +o(1),
\]
with a uniform error. Write $\dd\omega=\dd x\,\dd\varphi$,
where $\varphi$ is the azimuth. The amplitude is bounded and
vanishes for $x\ge-1/4$. On $(-1,-1/4)$ its $x$ derivative is
bounded by $C(1+(1-x^2)^{-1/2})$ since
$|\partial_x\omega|=(1-x^2)^{-1/2}$ and the first derivatives
of $W_w^\infty$ are uniformly bounded. This bound is integrable at
$-1$, and $\Psi'=4/\Psi\ge4/5$. Integration by parts in $x$
therefore gives $O(R^{-1})$ for the leading integral, uniformly
for $|z|\le B$ and $\|w\|_{\mathcal W}\le1$. Together with the
$o(1)$ remainder this proves \eqref{eq:ball-return}.
\end{proof}

We choose the radial displacement to cancel the phase
$e^{\ii R\phi(x)}$ in the product of \eqref{eq:primary-pressure}
and \eqref{eq:point-pressure}. Let $A$ vary over a bounded subset
of a fixed finite-dimensional space of complex-valued real
analytic functions on a neighborhood of $[-1,1]$. Choose
$C_h>1+2\sup_A\|A\|_\infty$ and set
\begin{equation}\label{eq:spatial-graph}
 h(\omega)=\frac{C_h+2\re\{A(x)e^{-\ii R\phi(x)}\}}{R},\qquad
 \mathbf y_h=\mathbf z_R+(R+h(\omega))\omega .
\end{equation}
Let $M_h$ be the domain enclosed by the graph, with exterior
normal $\nu_h$, and put $S_h=S_{M_h}$, $g_h=g_{M_h}$. The offset
$C_h/R$ ensures $\overline M_0\subset M_h$, so the total field
for $M_0$ is defined on the perturbed surface. Differentiation
of the oscillatory factor costs a power of $R$. The geometric
bounds we need are
\begin{equation}\label{eq:graph-geometry}
 0<h\le C/R,\quad |\nabla_{\Sp^2} h|\le C,\quad
 |\nu_h-\omega|\le C/R,\quad
 \dd S_{\mathbf y_h}=R^2(1+O(R^{-2}))\dd\omega .
\end{equation}
These follow by differentiation of \eqref{eq:spatial-graph} and
the identities
\[
 \nu_h=\frac{\omega-\nabla_{\Sp^2}h/(R+h)}
                 {\sqrt{1+|\nabla_{\Sp^2}h|^2/(R+h)^2}},\qquad
 \frac{\dd S_{\mathbf y_h}}{\dd\omega}=(R+h)^2
           \sqrt{1+|\nabla_{\Sp^2}h|^2/(R+h)^2}.
\]
In particular $(\mathbf y_h-\mathbf z_R)\cdot\nu_h\ge R/2$ and
$|\mathbf y_h-\mathbf z_R|\le2R$ for all large $R$.
Thus \eqref{eq:uniform-dtn} holds with a constant independent of
$R$ and $A$. The graph is real analytic also at the poles since
\eqref{eq:spatial-graph} depends analytically on $\omega_3$.

\begin{lemma}\label{lem:graph-pressure}
Pull $g_h(V)$ back by $\mathbf y_h$ and $g_0(V)$ by $\mathbf y_0=\mathbf z_R+R\omega$.
For $V=p,\Phi_z,W_w$ with $|z|\le B$, $\|w\|_{\mathcal W}\le1$,
put $b_p=1$ and $b_{\Phi_z}=b_{W_w}=R^{-1}$. Uniformly in the
families above,
\begin{align}
 \|g_h(V)-g_0(V)\|_2&\le C b_V/R,\label{eq:graph-pressure}\\
 \|(\Phi_z+S_0(\Phi_z))(\mathbf y_h)-h\,g_0(\Phi_z)\|_2
    &\le C R^{-3}.\label{eq:point-graph}
\end{align}
\end{lemma}

\begin{proof}
Let $U^V=V+S_0(V)$ and choose $C$ so that the graph lies in
the collar $R\le r\le R+C/R$. We claim that on the concentric
spheres in this collar,
\begin{equation}\label{eq:collar-bounds}
 \sup_r\left(\|U^V\|_2+\|\partial_r U^V\|_2+
 \|\partial_r^2 U^V\|_2+
 \|R^{-1}\nabla_{\Sp^2}\partial_r U^V\|_2\right)\le C' b_V.
\end{equation}
For the incident part the estimate follows directly for $p$.
For $\Phi_z$ and $W_w$, each fixed Cartesian derivative of
the kernel is $O(R^{-1})$ in the collar, and differentiation
in $\omega$ costs at most a factor $O(R)$.

The trace of $S_0(V)$ on the reference sphere is $-V$. Here the incident
traces satisfy
\[
 \|(1+L_R)V(R,\cdot)\|_2\le C b_V
\]
by \eqref{eq:angular-powers} and the amplitude expansions in the proof of
\cref{lem:spatial-pressure}. On degree $n$ the outgoing
radial multiplier from $R$ to $r$ is
$H_n^R(r)=h_n(r)/h_n(R)$. By \eqref{eq:hankel-log} and
\eqref{eq:spherical-wronskian},
\begin{align*}
 |H_n^R|&\le1,\qquad |(H_n^R)'|\le C(1+\sqrt{\lambda_n}),\\
 |(H_n^R)''|&\le\frac{2}{r}|(H_n^R)'|+
       \left|1-\frac{n(n+1)}{r^2}\right||H_n^R|\le C(1+\lambda_n).
\end{align*}
Also $\sqrt{\lambda_n}|(H_n^R)'|\le C(1+\lambda_n)$. For example,
if $V_n$ is the projection of the trace of $V$ on degree $n$, then
\[
 \|R^{-1}\nabla_{\Sp^2}\partial_r S_0(V)\|_2^2
 =\sum_{n\ge0}\lambda_n|(H_n^R)'|^2\|V_n\|_2^2
 \le C\|(1+L_R)V(R,\cdot)\|_2^2.
\]
The other terms in \eqref{eq:collar-bounds} follow by orthogonality
with the corresponding radial multipliers. The boundary data are
smooth for each fixed $R$, so these polynomial bounds justify the
differentiations.

We pass from concentric spheres to the graph by integrating
along each ray. For any continuous field $F_1$ in the collar,
\[
 \left\|\int_0^{h(\cdot)} F_1(R+t,\cdot)\dd t\right\|_2
 \le\int_0^{C/R}\|F_1(R+t,\cdot)\|_2\dd t
\]
by inserting the indicator of $t<h(\omega)$ before using the integral
triangle inequality. Since $U^V(R)=0$ we obtain
\begin{align*}
 \|U^V(\mathbf y_h)\|_2&\le C b_V/R,\\
 \|(\partial_r U^V)(\mathbf y_h)-g_0(V)\|_2&\le C b_V/R,\\
 \|R^{-1}(\nabla_{\Sp^2}U^V)(\mathbf y_h)\|_2&\le C b_V/R .
\end{align*}
In the third estimate we differentiate in angle at fixed $r$ before
evaluating on the graph. For the trace as a function of $\omega$,
the chain rule gives
\[
 \nabla_{\Sp^2}\big[U^V(\mathbf y_h)\big]
 =(\nabla_{\Sp^2}U^V)(\mathbf y_h)+
    (\partial_r U^V)(\mathbf y_h)\nabla_{\Sp^2}h .
\]
After division by $R$ the second term is $O_{L^2}(b_V/R)$
by \eqref{eq:graph-geometry} and $\|g_0(V)\|_2\le C b_V$.
A second integration along the rays gives
\[
 U^V(\mathbf y_h)-h g_0(V)=
 \int_0^{h(\omega)}(h(\omega)-t)\partial_r^2 U^V(R+t,\omega)\dd t .
\]
The integral has norm at most $C b_V/R^2$. Taking $V=\Phi_z$
gives \eqref{eq:point-graph}.

Since $h>0$, $S_h(V)-S_0(V)$ solves the outgoing exterior
problem for $M_h$ with trace $-U^V(\mathbf y_h)$. The metric on
$\partial M_h$ is $(R+h)^2$ times the round metric plus
$\mathrm d h\otimes\mathrm d h$. Thus a physical tangential
derivative is bounded by $C/R$ times the angular gradient, while
the area element contributes a factor comparable to $R$ to the
$L^2$ norm. For the trace $F=U^V|_{\partial M_h}$ we have
\[
 \|F\|_{L^2(\partial M_h)}
 +\|\nabla_{\partial M_h} F\|_{L^2(\partial M_h)}
 \le C\big(R\|U^V(\mathbf y_h)\|_2+
       \|\nabla_{\Sp^2}[U^V(\mathbf y_h)]\|_2\big)\le C' b_V .
\]
Applying \eqref{eq:uniform-dtn} and dividing by $R$ gives
\[
 \|(\partial_{\nu_h}(S_h(V)-S_0(V)))(\mathbf y_h)\|_2\le C b_V/R .
\]
Finally,
\begin{align*}
 g_h(V)-g_0(V)
 &=(\partial_{\nu_h}(S_h(V)-S_0(V)))(\mathbf y_h)\\
 &\quad+(\nu_h-\omega)\cdot(\nabla U^V)(\mathbf y_h)
 +(\partial_r U^V)(\mathbf y_h)-g_0(V).
\end{align*}
The radial and angular estimates give $\|(\nabla U^V)(\mathbf y_h)\|_2\le C b_V$.
Together with $|\nu_h-\omega|\le C/R$, this proves \eqref{eq:graph-pressure}.
\end{proof}

The two factors $x_-$ and $q_-$ in \eqref{eq:primary-pressure}
and \eqref{eq:point-pressure} are simultaneously nonzero on the cap
$x<-1/4$. This cap determines the integral operator
\begin{equation}\label{eq:axial-map}
 (\mathcal H A)(z)=\int_{-1}^{-1/4}
      \frac{2x(1+4x)}{17+8x}\,A(x)e^{\ii\tau(x)z}\dd x .
\end{equation}
The following theorem shows that a radial displacement of order $R^{-1}$
can approximate any prescribed change in the axial trace of the
reflected plane wave while the return operator tends to zero.

\begin{theorem}\label{prop:axial-control}
Fix $b_0,B>0$. The functions $\mathcal H A$ are dense in $\mathcal A_B$
as $A$ ranges over the finite Gaussian sums
\[
 A(x)=\sum_{j=1}^m c_j e^{-\sigma_j(x-x_j)^2},\qquad
 m\in\N,\quad c_j\in\C,\quad \sigma_j>0,\quad x_j\in\R .
\]

Let $A$ vary over a bounded subset of a fixed finite-dimensional
space of complex-valued real analytic functions on a neighborhood
of $[-1,1]$. For the radial deformations $h$ in \eqref{eq:spatial-graph},
with $C_h$ fixed for the entire family, we have
\begin{align}
 \|\mathcal T(S_h(p)-S_0(p))-\mathcal H A\|_{\mathcal A_B}
   &\longrightarrow0,\label{eq:axial-synthesis}\\
 \sup_{\|w\|_{\mathcal W}\le1}
       \|\mathcal T S_h(W_w)\|_{\mathcal A_B}
   &\longrightarrow0,\label{eq:axial-return}
\end{align}
as $R\to\infty$, uniformly in $A$.

For each sufficiently large fixed $R$, the maps
\[
 A\longmapsto\mathcal T S_h(p),\qquad
 A\longmapsto\bigl[w\mapsto\mathcal T S_h(W_w)\bigr]
\]
are continuous in the $\mathcal A_B$ norm and the operator norm,
respectively.
\end{theorem}

\begin{proof}
We compare the two surfaces by Green's identity. This expresses
the change in the field in terms of the traces estimated in
\cref{lem:graph-pressure}.

For $z\in[-B,B]$, let $G^z=\Phi_z+S_0(\Phi_z)$ be the outgoing Dirichlet
Green function in $\R^3\setminus\overline M_0$ with pole $z\mathbf e_3$. For $V=p,W_w$, set $D^V=S_h(V)-S_0(V)$ and recall
$U^V=V+S_0(V)$. In $\R^3\setminus\overline M_h$, both $D^V$ and
$G^z$ are outgoing, and $(\Delta+1)G^z=-\delta_{z\mathbf e_3}$. On
$\partial M_h$ we have $D^V=-U^V$ and
$\partial_{\nu_h} D^V=g_h(V)-\partial_{\nu_h}U^V$.
Apply the bilinear Green identity in the exterior truncated by a
large sphere. The outer integral tends to zero since both fields
are outgoing. With $\nu_h$ pointing out of $M_h$, we obtain
\begin{align*}
 D^V(z\mathbf e_3)
 &=\int_{\partial M_h}
     \big(D^V\partial_{\nu_h}G^z-G^z\partial_{\nu_h} D^V\big)\dd S\\
 &=-\int_{\partial M_h}G^z g_h(V)\dd S
   +\int_{\partial M_h}
        \big(G^z\partial_{\nu_h} U^V-U^V\partial_{\nu_h}G^z\big)\dd S .
\end{align*}
In $M_h\setminus\overline M_0$ the functions $U^V$ and $G^z$
solve the homogeneous equation and vanish on $\partial M_0$,
so the last integral is zero by Green's identity. Both sides
extend holomorphically to a neighborhood of $|z|\le B$. On the left we use \eqref{eq:layer} for each scattered field.
For $\mathbf y$ on either surface and $|z|\le B$,
\[
 \re\big((\mathbf y-z\mathbf e_3)\cdot(\mathbf y-z\mathbf e_3)\big)
 \ge (3R-C/R-B)^2-B^2>0
\]
for large $R$, so the same branch of the square root applies.
On the right $\Phi_z$ depends holomorphically on $z$ near the
ball, the solution operator for the ball is bounded and linear,
and the integral is bilinear. Hence
\begin{equation}\label{eq:exact-reflector}
 (\mathcal T D^V)(z)=-\int_{\partial M_h} G^z g_h(V)\dd S
 \qquad (|z|\le B).
\end{equation}

Since $G^z$ vanishes on the reference sphere, \eqref{eq:point-graph}
gives $G^z(\mathbf y_h)=h g_0(\Phi_z)+O_{L^2}(R^{-3})$.
By \cref{lem:spatial-pressure,lem:graph-pressure},
$\|h g_0(\Phi_z)\|_2\le C R^{-2}$, $\|g_h(V)\|_2\le C b_V$
and $\|g_h(V)-g_0(V)\|_2\le C b_V/R$ after pullback.
Cauchy--Schwarz and the area factor in \eqref{eq:graph-geometry}
give
\begin{equation}\label{eq:graph-leading}
 (\mathcal T D^V)(z)
 =-R^2\int_{\Sp^2}h\,g_0(\Phi_z)\,g_0(V)\dd\omega
     +O(b_V/R).
\end{equation}
Indeed, the errors from the Green function, normal derivative and
area density are bounded in sum by
\[
 C R^2\big(R^{-3}b_V+R^{-2}b_V/R+R^{-4}b_V\big)\le C' b_V/R .
\]
For $V=W_w$ the integral in \eqref{eq:graph-leading}, including its
factor $R^2$, is $O(R^{-1})$ uniformly on the unit ball of
$\mathcal W$, since $\|g_0(W_w)\|_2=O(R^{-1})$.
Together with \eqref{eq:ball-return} this proves \eqref{eq:axial-return}.

For $V=p$, we substitute \eqref{eq:primary-pressure},
\eqref{eq:point-pressure} and the displacement \eqref{eq:spatial-graph}
into \eqref{eq:graph-leading}. The uniform $o_{L^2}(1)$ errors produce
$o(1)$ after integration since $Rh$ stays bounded. The two factors
$2\ii$ give $-4$ and the azimuthal integral gives $2\pi$. The product
$x_-q_-$ is zero outside $-1\le x\le -1/4$ and equals $x q$
inside this interval. Thus the leading expression is
\[
 \int_{-1}^{-1/4}\frac{2x(1+4x)}{17+8x}\, e^{\ii\tau(x)z}
 \left(C_h e^{\ii R\phi(x)}+A(x)+
                 \overline{A(x)}e^{2\ii R\phi(x)}\right)\dd x .
\]
The offset and the conjugate term from the real displacement
both give oscillatory integrals. Since $\phi'=1+4/\Psi>0$ and
the amplitudes are bounded in $C^1$, one integration by parts
bounds each integral by $C/R$ uniformly on the stated sets.
The middle term is $\mathcal H A$, proving \eqref{eq:axial-synthesis}.

For continuity at fixed $R$, the embeddings in
\eqref{eq:spatial-graph} depend continuously on $A$ in $C^2$.
The combined layer equation is invertible at each embedding
by \cite{ck}, and the kernel estimates
in the proof of \cref{lem:outer-trace} give continuity of the
inverse on $C(\Sp^2)$. The source sphere in
\eqref{eq:spatial-radiation} stays away from the graph, so the
first spatial derivatives of $W_w$ near the graph are bounded
uniformly for $\|w\|_{\mathcal W}\le1$. Hence $W_w(\mathbf y_h)$ depends
continuously on the embedding, uniformly on this unit ball.
The same continuity holds for $p(\mathbf y_h)$. By separation, the
kernels for evaluation on the axial disk and their area factors
vary uniformly on the product of the disk and the unit sphere.
This proves continuity of both maps, the second in operator norm.

For the density assertion let $J=(-1,-1/4)$ and set
$\mu_*(x)=2x(1+4x)/(17+8x)$. Fix $x_0\in J$, so that $\mu_*(x_0)>0$. For
the Gaussians
\[
 A_l(x)=\frac{l}{\sqrt\pi\,\mu_*(x_0)}e^{-l^2(x-x_0)^2}
\]
we have $\mathcal H A_l\to e^{\ii\tau(x_0)z}$ uniformly on $|z|\le B$. This follows by putting $s=l(x-x_0)$, bounding the
tails by a fixed multiple of $e^{-s^2}$ and using uniform
continuity on bounded $s$ intervals. Since $\tau'(x)=-(1+4x)/\Psi(x)^3>0$
on $J$, the closed complex linear span of the images of real Gaussians
under $\mathcal H$ contains $e^{\ii t z}$ for $t$ in an open interval.
As in the proof of \cref{lem:arc-control}, the entire map
$t\mapsto e^{\ii tz}$ takes values in this closed subspace for
every $t\in\C$. Its derivatives at zero give all monomials up
to constant factors. The polynomials are dense in the disk
algebra $\mathcal A_B$, which proves the claim.

For each prescribed tolerance we choose the Gaussian widths
in this approximation before letting $R\to\infty$ in
\eqref{eq:axial-synthesis}.
\end{proof}

\subsection{Exact matching at finite separation}\label{sec:spatial-match}

To apply \cref{lem:finite-match}, we need a single reflector that
approximates the prescribed incident traces at all $N$ centers while
keeping the return operator small. We first combine
\cref{lem:background-ball} and \cref{prop:axial-control} to approximate
an affine family of axial traces on one disk. We then separate the centers
to reduce the interaction between distinct pairs and apply the
approximation on a disk containing all the translated disks.

\begin{lemma}\label{lem:affine-target}
Fix $b',B'>0$ and $H_0,\ldots,H_{m_0}\in\mathcal A_{B'}$. On the
cube $Q$ of \cref{lem:finite-match}, let
\[
 H(v)=H_0+\sum_{l=1}^{m_0}t_l H_l,\qquad
 v=\sum_{l=1}^{m_0}t_l v_l,\quad |t_l|\le1 .
\]
For every $\epsilon'>0$ there is a sequence of radii $R\to\infty$
and, for each $R$ in the sequence, a continuous family of real analytic
radial graphs $h(v)$ as in \eqref{eq:spatial-graph} with
$\sup_{v\in Q}\|h(v)\|_\infty=O(R^{-1})$ and
\begin{equation}\label{eq:affine-target}
 \sup_{v\in Q}\|\mathcal T(p+S_{h(v)}(p))-H(v)\|_{\mathcal A_{B'}}
 <\epsilon' .
\end{equation}
Along the same sequence, \eqref{eq:axial-return} holds uniformly on $Q$
with $b_0,B$ replaced by $b',B'$, respectively. For each such $R$, the
continuity assertions of \cref{prop:axial-control} hold with respect to $v$.
\end{lemma}

\begin{proof}
By \cref{lem:background-ball},
there is a sequence of radii tending to infinity along which $\mathcal
T(p+S_0(p))\to f_\infty$ in $\mathcal A_{B'}$. Since the undeformed field
is independent of $v$, we subtract $f_\infty$ from $H_0$ alone.
By \cref{prop:axial-control} choose finite Gaussian sums
$A_0,\ldots,A_{m_0}$ such that
\begin{align*}
 \|\mathcal H A_0-(H_0-f_\infty)\|_{\mathcal A_{B'}}
     &<\frac{\epsilon'}{3(m_0+1)},\\
 \|\mathcal H A_l-H_l\|_{\mathcal A_{B'}}
     &<\frac{\epsilon'}{3(m_0+1)}\qquad(1\le l\le m_0).
\end{align*}
Use $A(v)(x)=A_0(x)+\sum_l t_l A_l(x)$ in \eqref{eq:spatial-graph} with
$C_h$ fixed for the entire cube. We have
\begin{align*}
 \mathcal T(p+S_{h(v)}(p))-H(v)
 &=\mathcal T(p+S_0(p))-f_\infty\\
 &\quad+\mathcal T(S_{h(v)}(p)-S_0(p))-\mathcal H A(v)\\
 &\quad+f_\infty+\mathcal H A(v)-H(v).
\end{align*}
Since $|t_l|\le1$, the last line has norm less than $\epsilon'/3$.
With the amplitudes and $C_h$ fixed, the first two lines tend to
zero uniformly on $Q$ along the chosen sequence, by the definition
of $f_\infty$ and \eqref{eq:axial-synthesis}, respectively.
Thus \eqref{eq:affine-target} holds after discarding finitely many
radii. Since $A(v)$ depends continuously on $v$ and ranges over a
bounded subset of the span of $A_0,\ldots,A_{m_0}$, the uniform
return estimate and both continuity assertions follow from
\cref{prop:axial-control} with radii $b',B'$.
\end{proof}

We now apply \cref{lem:affine-target} to a sum of translated axial
traces, one for each central pair.

\begin{theorem}\label{prop:spatial-match}
Let $d=3$. For each positive integer $N$ and $L_*>0$ there are
$M,\mathcal B_j,K_j,O_j,I_j$ satisfying the hypotheses of
\cref{lem:assembly}, including the additional hypotheses for $N=1$.
All boundaries are real analytic and
$\dist(\overline M,\overline{\mathcal B}_j)>L_*$ for $1\le j\le N$.
The domains are invariant under rotations about the $x_3$-axis.
\end{theorem}

\begin{proof}
We choose a neighborhood of the reference shell on which the
extra conditions for one pair persist. Recall that $f_*$ is the
axial trace of the incident field in \eqref{eq:shell-wave} and that
$\mathcal J(s,f)$ gives the Cauchy data of $S_{O_s}(I_f)$ on
$\partial B_{b_0}$. For this reference field the scattered
coefficient $b j_6(b)$ is nonzero, so
$\mathcal J(0,f_*)\ne0$. For $p$ alone the two scattered fields
differ in degree one by \eqref{eq:plane-expansion} and
\cref{lem:shell}. They differ on $\partial B_{b_0}$ as well
since $h_1(b_0)\ne0$. By continuity of the combined layer
potentials in the proof of \cref{lem:outer-trace}, we can
restrict $(s,f)$ to a neighborhood on which
\[
 \mathcal J(s,f)\ne0,\qquad
 S_{K_s}(p)|_{\partial B_{b_0}}\ne S_{O_s}(p)|_{\partial B_{b_0}} .
\]
The second inequality implies $u_{K_s}^\infty\ne u_{O_s}^\infty$ by Rellich's
lemma. Shrinking the neighborhood also gives a uniform bound for
the Cauchy data of $S_E(p)$ on $\partial B_{b_0}$ for $E=K_s,O_s$.
Hence by \eqref{eq:spatial-radiation},
\[
 |S_E(p)(\mathbf x)|\le C/|\mathbf x|,\qquad |\mathbf x|\ge2b_0,\quad E=K_s,O_s .
\]

For $N$ pairs use the product of these neighborhoods in
\cref{lem:finite-match}. The resulting $\epsilon>0$ may depend
on $N$ but is independent of the positions of the centers, since
the maps in the lemma use local coordinates. Set
\[
 \zeta_j=(j-1)D,\qquad \mathcal B_j=B_{b_0}(\zeta_j \mathbf e_3)
              \qquad (1\le j\le N).
\]
For $N=1$ the only center is the origin and all sums over
other centers are empty. For several centers the spacing $D$
must make two contributions small.

The first is the field radiated by one pair and incident
directly on another. For $D>4(B+b_0+1)$, $j\ne l$ and
$|z|\le B$ set
\[
 (P_{jl}w)(z)=W_w((\zeta_j-\zeta_l+z)\mathbf e_3).
\]
For $\mathbf y\in\partial B_{b_0}$ write
$t=\zeta_j-\zeta_l+z$, $d_{jl}=|\zeta_j-\zeta_l|\ge D$, and
$\rho_{\mathbf y}^2=(t\mathbf e_3-\mathbf y)\cdot(t\mathbf e_3-\mathbf y)$. Then
\[
 \re(\rho_{\mathbf y}^2)\ge(d_{jl}-B-b_0)^2-B^2\ge c d_{jl}^2,\qquad
 |\im(\rho_{\mathbf y}^2)|\le2(d_{jl}+B+b_0)B.
\]
The square root with positive real part satisfies
$\re\rho_{\mathbf y}\ge c' d_{jl}$ and
$|\im\rho_{\mathbf y}|=|\im(\rho_{\mathbf y}^2)|/(2\re\rho_{\mathbf y})\le C_{B,b_0}$.
Consequently both kernels in \eqref{eq:spatial-radiation} are
$O_{B,b_0}(D^{-1})$, giving
\begin{equation}\label{eq:spatial-cross}
 \|P_{jl}\|_{\mathcal W\to\mathcal A_B}\le C_{B,b_0}/D .
\end{equation}
The second contribution comes from the entire incident waves
centered at the other pairs. Since $|\im t|\le B$ and
$|t|\ge D-B$, the explicit formula for $j_n$ \cite{om} gives
$j_n(t)=O_{n,B}(D^{-1})$ uniformly for $|z|\le B$. Only finitely
many degrees occur in \eqref{eq:shell-wave} and
\eqref{eq:finite-correction}, and the coefficients in $Q$ stay bounded.

Write $v^{(l)}$ for component $l$ of $v\in Q$. For
$\mathbf w=(w^{(1)},\ldots,w^{(N)})\in\mathcal W^N$ define
\[
 (\mathcal R^c\mathbf w)^{(j)}=\sum_{l\ne j}P_{jl}w^{(l)}.
\]
In view of \eqref{eq:spatial-cross}, $\|\mathcal R^c\|\le
(N-1)C_{B,b_0}/D$. Combining this bound with the decay of the translated
incident traces, we can fix $D$ so that $\|\mathcal R^c\|<\epsilon/5$ and
\begin{equation}\label{eq:axial-cross}
 \max_j\sup_{v\in Q}\left\|
 \sum_{l\ne j}(f_*+v^{(l)})(\zeta_j-\zeta_l+\cdot)
                     \right\|_{\mathcal A_B}<\epsilon/5 .
\end{equation}

With $D$ fixed, choose $b'>\max_j |\zeta_j|+2b_0+1$ and
$B'>b'+B+1$. Thus $B_{b'}$ contains all the closed central balls
and $|z|\le B'$ contains the translated disks $|z-\zeta_j|\le B$.
On the larger disk set
\[
 H(v)(z)=\sum_{l=1}^N(f_*+v^{(l)})(z-\zeta_l).
\]
This is an affine family of entire functions. Apply
\cref{lem:affine-target} with radii $b',B'$ and $\epsilon'=\epsilon/5$.
For the resulting graphs put
\[
 \mathcal E(v)^{(j)}=(\mathcal T(p+S_{h(v)}(p)))(\zeta_j+\cdot)
                    -f_*-v^{(j)} .
\]
The $j$th summand of $H(v)(\zeta_j+z)$ is exactly $f_*(z)+v^{(j)}(z)$. Hence
\[
 \|\mathcal E(v)\|
 \le\|\mathcal T(p+S_{h(v)}(p))-H(v)\|_{\mathcal A_{B'}}
 +\max_j\left\|\sum_{l\ne j}
    (f_*+v^{(l)})(\zeta_j-\zeta_l+\cdot)\right\|_{\mathcal A_B}
 <2\epsilon/5
\]
by \eqref{eq:affine-target} and \eqref{eq:axial-cross}.

To estimate the return from the reflector, form the sum
\[
 W_\Sigma(\mathbf x)=\sum_{l=1}^N W_{w^{(l)}}(\mathbf x-\zeta_l \mathbf e_3),\qquad
 \mathbf x\in\R^3\setminus\bigcup_{l=1}^N\overline{B_{b_0}(\zeta_l \mathbf e_3)} .
\]
This sum is outgoing and axisymmetric. Differentiating the
separated kernels in \eqref{eq:spatial-radiation} bounds the
norm of its Cauchy data on $\partial B_{b'}$ by
$C_*\|\mathbf w\|$, where $C_*$ depends on $N,D,b_0,b'$.
Green's formula recovers $W_\Sigma$ in
$\R^3\setminus\overline B_{b'}$ from this single pair of data.
Define
\[
 (\mathcal R(v)\mathbf w)^{(j)}
    =(\mathcal R^c\mathbf w)^{(j)}+(\mathcal T S_{h(v)}(W_\Sigma))(\zeta_j+\cdot).
\]
By \cref{lem:affine-target}, the return estimate \eqref{eq:axial-return} holds uniformly on $Q$ along the same sequence. Restriction
to each translated disk has norm at most one. Composing with the
Cauchy data map just described gives
\[
 \sup_{v\in Q}\|\mathcal R(v)-\mathcal R^c\|\le C_* o(1).
\]
With $N,D,b_0,b'$ fixed, choose $R$ sufficiently large along the sequence
to make this bound less than
$\epsilon/5$. Since
$|\mathbf y|\ge3R-C/R$ on $\overline M_{h(v)}$, we can also require
$\dist(\overline M_{h(v)},\overline B_{b'})>L_*$ and
$|S_E(p)|<1/2$ on $\partial M_{h(v)}$ for both central choices
at the origin, uniformly in $v$. We now have
$\sup_{v\in Q}\|\mathcal R(v)\|<2\epsilon/5$. Both $\mathcal E$
and $\mathcal R$ are continuous by \cref{lem:affine-target},
and their norms sum to less than $\epsilon$ uniformly on $Q$.

Apply \cref{lem:finite-match}. For the resulting $v,\mathbf s,\mathbf f$
take $M=M_{h(v)}$ and
\[
 K_j=\zeta_j \mathbf e_3+K_{s_j},\quad O_j=\zeta_j \mathbf e_3+O_{s_j},\quad
 I_j(\mathbf x)=I_{f_j}(\mathbf x-\zeta_j \mathbf e_3).
\]
At each center the first equation of \eqref{eq:finite-match} gives
$\mathcal F(s_j,f_j)=0$, so \cref{prop:spatial-trace} yields
\eqref{eq:local-agreement} after translation. Set
$w^{(l)}=\mathcal J(s_l,f_l)$ and $W_l(\mathbf x)=W_{w^{(l)}}(\mathbf x-\zeta_l \mathbf e_3)$
outside the corresponding closed ball. The second equation then reads
\[
 f_j(z)=
 \big(\mathcal T(p+S_M(p)+S_M(W_\Sigma))\big)(\zeta_j+z)
 +\sum_{l\ne j} W_l((\zeta_j+z)\mathbf e_3).
\]
For real $z$ near zero, the left side is $I_j((\zeta_j+z)\mathbf e_3)$,
while the incident plane wave on the right is $e^{\ii(\zeta_j+z)}$. The fields $I_j,p,S_M(p),S_M(W_\Sigma)$
and $W_l$ for $l\ne j$ all solve the Helmholtz equation near
$\overline{\mathcal B}_j$ and are invariant under rotations
about the same axis. By the axisymmetric expansion
\eqref{eq:axis-extension}, the equality on the axis extends to a
neighborhood of this interval. Unique continuation now gives
\eqref{eq:assembly} near the whole closed ball.

The central boundaries are analytic and strictly convex by
Section~\ref{sec:spatial-trace}, and \eqref{eq:spatial-graph} gives an
analytic strictly star-shaped reflector. For $N=1$ our choice of
neighborhood and radius gives $W_1\not\equiv0$,
$u_{K_1}^\infty\ne u_{O_1}^\infty$ and
$|S_E(p)|<1/2$ on $\partial M$ for $E=K_1,O_1$.
\end{proof}

\section{Proof of the main results}\label{sec:main-proofs}\leavevmode

\begin{proof}[Proof of Theorem~\ref{cand:two-components}]
We first take $k=1$ and $\hat{\mathbf d}=\hat{\mathbf d}_0$, where
$\hat{\mathbf d}_0=\mathbf e_1$ for $d=2$ and
$\hat{\mathbf d}_0=\mathbf e_3$ for $d=3$. We use
\cref{prop:planar-match} for $d=2$ and \cref{prop:spatial-match}
for $d=3$, with $N=1$ and any $L_*>0$. Write $K=K_1$,
$O=O_1$ and $I=I_1$. In both cases
$K\Subset O\Subset\mathcal B_1$ and
$\overline{\mathcal B}_1\cap\overline M=\varnothing$.
The boundaries of $K,O,M$ are real analytic.
Write $W=S_O(I)$. By \eqref{eq:local-agreement}, $W=S_K(I)$
in $\Omega_O$, so the incident field at $M$ is $p+W$ in either case.
It follows from \cref{lem:assembly} that
the normalized obstacles $\widetilde D_1=M\cup K$ and
$\widetilde D_2=M\cup O$ have the same far-field pattern for $p$.

For the prescribed incident direction choose a rotation
$\mathsf Q\in SO(d)$ with $\mathsf Q\hat{\mathbf d}_0=\hat{\mathbf d}$.
Denote the normalized total fields and far-field patterns by
$\widetilde U_{\widetilde D_j}$ and $\widetilde u^\infty_{\widetilde D_j}$.
For $k>0$ put
\[
 D_j=k^{-1}\mathsf Q\widetilde D_j,\qquad
 U_{D_j}(\mathbf x)=\widetilde U_{\widetilde D_j}(k\mathsf Q^\top\mathbf x).
\]
The transformed field satisfies \eqref{eq:direct} for $D_j$.
Its incident part is $p(k\mathsf Q^\top\mathbf x)=p_{\hat{\mathbf d}}(\mathbf x)$,
and the scattered part is outgoing at wavenumber $k$.
By \eqref{eq:far},
\begin{equation}\label{eq:rescale}
 u_{D_j}^\infty(\hat{\mathbf x})=k^{-(d-1)/2}
 \widetilde u_{\widetilde D_j}^\infty(\mathsf Q^\top\hat{\mathbf x}).
\end{equation}
The similarity $\mathbf x\mapsto k^{-1}\mathsf Q\mathbf x$ preserves
$K\Subset O$, the separation of $\overline M$ from $\overline O$
and real analyticity of the boundaries. Thus the images of
$M,K,O$ give the required pair, which satisfies
\eqref{eq:main-equality} by \eqref{eq:rescale}.
\end{proof}

\begin{proof}[Proof of Corollary~\ref{cor:analytic-components}]
Take $L_*=kD_*$ in the preceding proof. At unit wavenumber,
$\dist(\overline O,\overline M)\ge
\dist(\overline{\mathcal B}_1,\overline M)>kD_*$.
The domains $K,O$ are strictly convex and $M$ is strictly
star-shaped. For $d=3$, all three are invariant under rotations
about the $x_3$-axis. The constructions give $W\not\equiv0$,
$u_K^\infty\ne u_O^\infty$ and $|S_E(p)|<1$ on $\partial M$
for $E=K,O$. Thus \cref{lem:assembly} gives
\eqref{eq:active-components} at unit wavenumber.

Apply $\mathbf x\mapsto k^{-1}\mathsf Q\mathbf x$ to all three
components. This similarity divides distances by $k$, preserves
strict convexity and strict star-shapedness, and takes the axis
of revolution to $\R\hat{\mathbf d}$ when $d=3$. By \eqref{eq:rescale}
it also preserves the inequalities in \eqref{eq:active-components}.
\end{proof}

\begin{proof}[Proof of Corollary~\ref{cor:many-components}]
For $N\ge1$, \cref{prop:planar-match,prop:spatial-match} give
$N$ nested pairs in disjoint balls and a common reflector $M$
for the normalized wave. By \cref{lem:assembly}, the $2^N$ choices
of $(E_1,\ldots,E_N)$ give distinct obstacles with the same far-field
pattern. Each of the $N+1$ components has a real analytic boundary
and is star-shaped, hence
simply connected. By \eqref{eq:rescale}, the similarity
$\mathbf x\mapsto k^{-1}\mathsf Q\mathbf x$ gives the result for
$p_{\hat{\mathbf d}}$ and takes the common axis of revolution
to $\R\hat{\mathbf d}$ for $d=3$.
\end{proof}

\section{Discussion and open questions}\label{sec:questions}

The $2^N$ obstacles in \cref{cor:many-components} need not have
the same volume, but they all share the reflector $M$. In
\cref{cor:analytic-components}, removing $M$ allows the incident
wave to distinguish $K$ from $O$. More generally, if two distinct
obstacles in the class defined in Section~\ref{sec:two-components}
have the same far-field pattern for a single plane wave, must they
share a connected component? For $d=2,3$ we conjecture that a single
plane wave suffices for uniqueness among connected $C^2$ obstacles.

How many incident directions suffice for uniqueness if we allow
several components? Fix $k>0$. For any two distinct obstacles
$D_1,D_2$, let
\[
 E_k(D_1,D_2)=\bigl\{\hat{\mathbf d}\in\Sp^{d-1}:
 u_{D_1}^\infty(\cdot;k,\hat{\mathbf d})
 =u_{D_2}^\infty(\cdot;k,\hat{\mathbf d})\bigr\}.
\]
Schiffer's argument \cite{ck} shows that this set is finite for
each pair. Can it contain two nonparallel directions? With no
bound on the size or number of components, is
\[
 \sup_{D_1\ne D_2}\#E_k(D_1,D_2)=\infty?
\]
Here the directions may depend on the pair. Even if the supremum
is infinite, could a finite set of directions chosen in advance
distinguish every pair of obstacles?

\section*{Statements and Declarations}
\noindent\textbf{Competing interests.} The authors declare no competing interests.

\section*{AI methodology}
We used ChatGPT (OpenAI) in extensive discussions of the technical
details of the construction for $d=2$ and its extension to $d=3$.
For $d=2$ these discussions included the Fourier equations for the
two boundaries and the estimates for the field reflected from a
deformed flat face in Section~\ref{sec:plane}. For $d=3$ they
included the choice of the two resonant modes and the construction
of a right inverse in Section~\ref{sec:shell}, as well as the
estimates on the large sphere and the matching argument in
Section~\ref{sec:sphere-dtn}. ChatGPT also assisted with checking
proofs, locating references and drafting the manuscript. Both
ChatGPT and Gemini (Google) assisted with review and revision. The authors take
responsibility for the results, proofs and references.

\raggedbottom
\phantomsection

\end{document}